\pdfoutput=1
\documentclass[11pt,reqno]{article}
\usepackage{epsfig,amssymb,latexsym,amsmath,pifont,multicol,mathtools,verbatim,amsthm,float,lipsum}
\usepackage{caption} 
\usepackage[utf8]{inputenc}
\usepackage[T1]{fontenc}
\usepackage{comment}
\excludecomment{hide}
\usepackage[varg]{txfonts}
\let\mathbb=\varmathbb

\usepackage[sans]{dsfont}

\usepackage[left=2cm, right=2cm, top=2cm, bottom=2cm]{geometry}

\usepackage[%
cal=euler,
bb=fourier,
scr=zapfc,
]
{mathalfa}

\usepackage[para,online,flushleft]{threeparttable}
\usepackage{multirow}
\usepackage{array}
\usepackage[font=small,labelfont=bf]{caption}
\usepackage{subfigure}
\usepackage{graphicx}
\graphicspath{{plots/}} 
\usepackage{acronym}
\usepackage{latexsym}
\usepackage{paralist}
\usepackage{wasysym}
\usepackage{xspace}
\usepackage{framed}
\usepackage{palatino,pxfonts}
\usepackage{authblk}
\usepackage{enumitem}
\usepackage{pdflscape}
\usepackage[numbers,sort&compress]{natbib}

\usepackage[dvipsnames,svgnames]{xcolor}
\colorlet{MyBlue}{DodgerBlue!75!Black}
\colorlet{MyGreen}{DarkGreen!95!Black}

\usepackage{hyperref}
\hypersetup{
colorlinks=true,
linktocpage=true,
pdfstartview=FitH,
breaklinks=true,
pdfpagemode=UseNone,
pageanchor=true,
pdfpagemode=UseOutlines,
plainpages=false,
bookmarksnumbered,
bookmarksopen=false,
bookmarksopenlevel=1,
hypertexnames=true,
pdfhighlight=/O,
urlcolor=MyBlue!60!black,linkcolor=MyBlue!70!black,citecolor=DarkGreen!70!black, 
pdftitle={},
pdfauthor={},
pdfsubject={},
pdfkeywords={},
pdfcreator={pdfLaTeX},
pdfproducer={LaTeX with hyperref}
}

\numberwithin{equation}{section}  
\usepackage[sort&compress,capitalize,nameinlink]{cleveref}
\crefname{example}{Ex.}{Exs.}

\crefrangeformat{equation}{\upshape(#3#1#4)\textendash(#5#2#6)}

\usepackage{mathtools}
\usepackage[para,online,flushleft]{threeparttable}
\usepackage{multirow}

\usepackage{physics}
\usepackage{float}
\newcommand{\eps}{\varepsilon}
\DeclareMathOperator*{\argmin}{argmin}

\DeclareMathOperator{\cl}{cl}

\DeclareMathOperator{\zer}{zer}

\DeclareMathOperator{\indicator}{\iota}

\DeclareMathOperator{\dist}{dist}
\DeclareMathOperator{\dif}{d\!}

\DeclareMathOperator{\dom}{dom}

\DeclareMathOperator{\gr}{graph}

\DeclareMathOperator{\range}{range}

\DeclareMathOperator{\supp}{\mathtt{s}}

\DeclareMathOperator{\Id}{Id}

\newcommand{\ca}{\mathtt{a}}

\DeclareMathOperator{\prox}{\textsf{prox}}

\renewcommand{\emptyset}{\varnothing}
\newcommand{\eqdef}{\triangleq}

\newcommand{\scrA}{\mathcal{A}}
\newcommand{\scrB}{\mathcal{B}}
\newcommand{\scrC}{\mathcal{C}}

\newcommand{\scrE}{\mathcal{E}}
\newcommand{\scrF}{\mathcal{F}}

\newcommand{\scrH}{\mathcal{H}}

\newcommand{\scrK}{\mathcal{K}}

\newcommand{\scrS}{\mathcal{S}}

\newcommand{\scrU}{\mathcal{U}}

\newcommand{\scrX}{\mathcal{X}}

\newcommand{\setK}{\mathsf{K}}

\renewcommand{\Pr}{\mathbb{P}}
\newcommand{\Ex}{\mathbb{E}}

\newcommand{\filterF}{{\mathbb{F}}}

\newcommand{\Uniform}{\mathsf{U}}

\newcommand{\0}{\mathbf{0}}
\newcommand{\1}{\mathbf{1}}

\newcommand{\R}{\mathbb{R}}

\newcommand{\N}{\mathbb{N}}

\DeclareMathOperator{\NC}{\mathsf{NC}}
\DeclareMathOperator{\TC}{\mathsf{TC}}

\newcommand{\distance}{\textsf{d}}
\newcommand{\ball}{\mathbb{B}}

\newcommand{\opA}{\mathsf{A}}

\newcommand{\opM}{\mathsf{M}}

\newcommand{\opF}{{\mathsf{F}}}
\newcommand{\opV}{{\mathsf{V}}}

\DeclareMathOperator{\HVI}{HVI}

\newcommand{\HMPVR}{\ensuremath{\mathtt{HMP\text{-}VR}}\xspace}

\DeclareMathOperator{\gap}{\mathsf{Gap}}

\usepackage[boxruled]{algorithm2e}
\theoremstyle{plain}
\newtheorem{theorem}{Theorem}
\newtheorem{corollary}[theorem]{Corollary}
\newtheorem*{corollary*}{Corollary}
\newtheorem{lemma}[theorem]{Lemma}
\newtheorem{proposition}[theorem]{Proposition}

\theoremstyle{definition}
\newtheorem{definition}[theorem]{Definition}
\newtheorem*{definition*}{Definition}
\newtheorem*{problem*}{Problem}
\newtheorem{assumption}{Assumption}
\let\amsthmproof\proof
\let\endamsthmproof\endproof
\RenewDocumentEnvironment{proof}{m o}
  {\IfNoValueTF{#2}{\amsthmproof[\proofname]}{\amsthmproof[#2]}}
  {\endamsthmproof}

\theoremstyle{remark}
\newtheorem{remark}{Remark}
\newtheorem*{remark*}{Remark}
\newtheorem*{notation*}{Notational remark}
\newtheorem{example}{Example}

\numberwithin{theorem}{section}
\numberwithin{remark}{section}
\numberwithin{example}{section}

\DeclarePairedDelimiter{\inner}{\langle}{\rangle}

\title{Stochastic variance reduced extragradient methods for solving hierarchical variational inequalities}
\date{\today}

\author[1]{\small Pavel Dvurechensky}
\author[2,4]{\small Johannes Carl Schnebel}
\author[3]{\small Shimrit Shtern}
\author[4]{\small Mathias Staudigl}

\affil[1]{\footnotesize Weierstrass Institute for Applied Analysis and Stochastics, Mohrenstr. 39, 10117 Berlin, Germany\\
(\href{mailto:Pavel.Dvurechensky@wias-berlin.de}{Pavel.Dvurechensky@wias-berlin.de})}
\affil[2]{\footnotesize Mannheim University, Department of Mathematics, B6 26, 68159 Mannheim, Germany\\
(\href{mailto:johannes-carl.schnebel@uni-mannheim.de}{johannes-carl.schnebel@uni-mannheim.de})}
\affil[3]{\footnotesize Faculty of Data and Decision Sciences, Technion - Israel Institute of Technology, Haifa, Israel\\
(\href{mailto:shimrits@technion.ac.il}{shimrits@technion.ac.il})}
\affil[4]{\footnotesize Department of Business Analytics and Decisions Sciences, WU Vienna, Welthandelsplatz 1, 1020 Vienna, Austria \\
(\href{mailto:mathias.staudigl@wu.ac.at}{mathias.staudigl@wu.ac.at})}

\begin{document}

\maketitle

\begin{abstract}
We study Hierarchical variational inequalities (HVIs) in which the operators at both levels admit finite-sum representations and introduce \HMPVR, a variance-reduced hierarchical Mirror-Prox method in general Bregman geometry. By combining Tikhonov regularization with variance reduction, \HMPVR exploits the finite-sum structure while accommodating composite nonsmooth terms. Its analysis is complicated by the fact that the iterates need not belong to the unknown lower-level solution set. Under a geometric condition on this set, we establish almost-sure boundedness of the iterates and derive simultaneous convergence guarantees for lower-level feasibility and upper-level optimality. Assuming that the lower-level solution set is weak sharp with sharpness exponent $\rho\in[1,2)$, \HMPVR achieves a sample complexity of $O\!\left(\sqrt{|\mathcal A|}\,\varepsilon^{-2}\right)$ for both levels, where \(|\mathcal A|\) is the number of finite-sum components, improving the dependence on \(|\mathcal A|\) over existing deterministic hierarchical methods. Our analysis also settles the complexity question for weak sharpness constant $\rho\geq 2$, closing a gap in the current state-of-the-art. Numerical experiments on equilibrium-selection problems demonstrate the benefits of variance reduction and Bregman geometry.

\end{abstract}
\tableofcontents

\section{Introduction}
\label{sec:Intro} 
%

Hierarchical optimization is an increasingly active research area with many applications in machine learning (ML), see, e.g.,  \cite{franceschi18a,ji21c,vicol22a,bao21neurips,chen24a}. At the same time, the algorithmic solution of hierarchical variational inequalities (HVIs) is a much less studied field, despite its applications going far beyond ML, including optimal control and mechanics \citep{Barbu84}, network/traffic and economic equilibrium modeling \citep{FacPan03,outrata04epec}, and game-theoretic equilibrium selection \citep{samadiYousefian23,matsuo25}. Despite these significant applications, there are not many studies on effective numerical schemes for solving hierarchical equilibrium problems. In this paper, we develop the first systematic analysis of HVI's in the setting of variational inequalities displaying a finite sum-structure. This setting is particularly targeted to address large-scale applications in machine learning. 
\subsection{Problem statement}
Let \(\scrX\) be a finite-dimensional real vector space equipped with a norm \(\norm{\cdot}\). Let \(\scrX^*\) denote its dual space, with duality pairing \(\inner{\cdot,\cdot}:\scrX^*\times\scrX\to\mathbb R\) and the corresponding dual norm $\norm{v}_{\ast}\eqdef\sup\{\inner{v,x}\vert\; \norm{x}\leq 1\}$. We solve the following hierarchical variational inequality problem
\begin{equation}\label{eq:P}\tag{P}
\begin{aligned}
&\text{Find }x^{\ast}\in\scrS_{2}\text{ such that}\\
&\inner{\opF_{1}(x^{\ast}),x-x^{\ast}}+g_{1}(x)-g_{1}(x^{\ast})\geq0\qquad\forall x\in\scrS_{2}\eqdef\zer(\opF_{2}+\partial g_{2}),
\end{aligned}
\end{equation}
where $\zer(\opF_{2}+\partial g_{2})\eqdef\{x\in\scrX\vert 0 \in \opF_{2}(x)+\partial g_{2}(x)\}$.  
\begin{assumption}[Standing Assumption]
\label{ass:standing} 
\begin{itemize}
\item[(i)] The solution set $\scrS_{1}$ of \eqref{eq:P} is nonempty. In particular, $\scrS_{2}\eqdef \zer(\opF_{2}+\partial g_{2})\neq\emptyset$.
\item[(ii)] The functions $g_{i}:\scrX\to(-\infty,\infty], i=1,2$ are proper, convex and lower semi-continuous.
\item[(iii)] The operators $\opF_{i}:\scrX\to\scrX^{*},i=1,2,$ are monotone and continuous.
\item[(iv)] The operators $\opF_{i},\; i=1,2,$ admit a finite sum representation $\opF_{i}=\sum_{\ca\in\scrA}\opF_{i}^{\ca}$, where $\scrA$ is a finite index set, and $\opF_{i}^{\ca}:\scrX\to\scrX^{*}$ are given mappings.
\end{itemize}
\end{assumption}
Note that Assumption \ref{ass:standing} implies that $\scrS_{2}$ is a non-empty, closed, and convex set \citep{BauCom16}.

The hierarchical equilibrium problem \eqref{eq:P} describes a general template for many substantial applications recently studied in the literature. It includes, the simple bilevel optimization problem \cite{Solodov:2007aa,SabSht17}, various equilibrium selection problems \cite{samadi_improved_2025}, as well hierarchical game problems \cite{lampariello2022solution} as special cases. 
\subsection{The proposed method}
In our approach, we show that the Tikhonov regularization paradigm (see, e.g., \cite{Solodov:2007aa}) can be efficiently combined with variance reduction techniques to obtain favourable complexity guarantees for the challenging class of problems \eqref{eq:P}. Let $(\beta_{s})_{s\geq 0}$ be a decreasing sequence of positive numbers with $\beta_{s}\to0$ as $s\to\infty$. To combine the upper-level and lower-level variational inequality, we study the family of operators $(\opV_{s})_{s\geq 0}:\scrX\to\scrX^{*}$ and convex functions $(G_{s})_{s\geq 0}:\scrX\to(-\infty,\infty]$, defined as 
\begin{equation}\label{eq:dataDiagonal}
    \opV_{s}\eqdef\beta_{s}\opF_{1}+\opF_{2}\quad\text{ and } \quad G_{s}\eqdef\beta_{s}g_{1}+g_{2}. 
\end{equation}
Our is to design a numerical splitting technique together with a regularizing sequence $(\beta_{s})_{s\geq 0}$ so that the resulting trajectory of our algorithm solves problem \eqref{eq:P} approximately, and quantify rates of convergence and sample complexity on a single algorithmic sequence in terms of merit functions for the upper- and lower-level problem, respectively.  To that end we develop a \emph{hierarchical mirror-prox algorithm with variance reduction} ($\HMPVR$). $\HMPVR$ is, to the best of our knowledge, the first variance reduction algorithm which provably exhibits improved complexity guarantees for resolving the hierarchical equilibrium problem \eqref{eq:P}, assuming that the operators admit a finite-sum representation. In particular, we demonstrate that in finite-sum setting $\HMPVR$ leads to better complexity bounds compared to the full-batch deterministic methods  \citep{samadiYousefian23,samadi_improved_2025,dvurechensky2025extragradient} and general-purpose stochastic methods \citep{khalafi2025regularized}.

$\HMPVR$ defines three random sequences $(x^s_{k},y^s_{k},w^s)$ via a double loop scheme characterized by epochs $s=0,1,\ldots$, and inner loop iterations $k=0,1,\ldots,K-1$, where $K$ is a fixed integer. The outer loop is characterized by step sizes $\tau_{s}$ and regularization parameters $\beta_{s}$. The main iterative steps of $\HMPVR$ consist of an averaged Bregman proximal gradient step involving the full batch
\begin{equation}\label{eq:mpupd1}
y_{k+1}^s = \argmin_{z\in\scrX}\Bigl\{\tau_sG_s(z)+\tau_s\inner{\opV_{s}(w^s),z}+\alpha D(z,x_{k}^s)+(1-\alpha)D(z,\bar w^s)\Bigr\}.
\end{equation}
The distance-like function $D(x,y)$ is a Bregman divergence on the set $\scrX$ (cf. Section \ref{sec:Algorithm}). This update followed by a computationally cheaper SVRG like-step
\begin{equation}\label{eq:mpupd2}
x_{k+1}^s = \argmin_{z\in\scrX}\Bigl\{\tau_sG_s(z)+\tau_s\inner{\opA_{k+1}^s,z}+\alpha D(z,x^s_{k})+(1-\alpha)D(z,\bar w^s)\Bigr\},
\end{equation} 
\begin{equation}\label{eq:A-Breg}
  \text{where }  \opA_{k+1}^s = \opV_{s}(w^s)+\opV^{\xi_{k}^s}_{s}(y_{k+1}^s)-\opV^{\xi_{k}^s}_{s}(w^s) 
\end{equation}
is the stochastic oracle feedback. The updating mechanism for the sequence $(w^{s})$ is described in Section \ref{sec:Algorithm}.

\subsection{Related Works}
VIs provide a versatile mathematical model for numerically approaching important classes of equilibrium problems in game theory, control, and learning theory. A very popular choice for solving VIs has been the extragradient method (EG) \citep{korpelevich76}. For single-level VIs with Lipschitz operator, the standard convergence results for these algorithms display complexity $O(\eps^{-1})$ for monotone problems, and linear rates of convergence for strongly monotone problems. Complexity statements are usually made in terms of ergodic averages and gap functions. Generalizations to stochastic problems on general probability spaces have been proposed in \cite{juditskyNemirovskiTauvel11,kotsalisLanLi20}. The complexity of such problems contains an extra term $O(\eps^{-2})$ in the monotone setting,  and $O(\eps^{-1})$ in the strongly monotone setting due to the variance of stochastic realizations of the operator, and this can not be improved without changing the problem class. When the operator displays a finite-sum structure, variance reduction methods allow to improve the rates back to $O(\eps^{-1})$ for monotone problems and linear rates in the strongly monotone setting \citep{balamurugan2016stochastic,iusemJofreOliveiraThompson17,cuiShanbhag19,alacaoglu2022stochastic,pmlr-v151-gorbunov22b,ZhangHaskell22,HuangSIOPT26}. For further references, we refer to a recent survey \cite{beznosikov2023smooth}. 

Despite the immense activities to improve our understanding on the theoretical and numerical issues around stochastic bilevel optimization (see, e.g., recent survey \cite{beckLjubicSchmidt23}), we are aware of only a few papers on numerical methods for solving hierachical VIs \citep{van2021regularization,ThongNumerical20,lampariello2022solution}. Among those, only the latter reports $O(\varepsilon^{-4})$ iteration complexity. Recently, \cite{samadi_improved_2025,alves2025inertial,dvurechensky2025extragradient} have addressed deterministic hierarchical VIs and proposed generalizations of EG for this setting with the rates $O(1/k^{\delta})$ (lower level) and $O(1/k^{1-\delta})$ (upper level), where $\delta \in (0,1)$ and $k$ is the iteration count. These methods become prohibitive in the finite-sum setting since each iteration requires evaluating a large sum of vectors to find the step direction.  \cite{khalafi2025regularized} address the full stochastic setting where the operators are given in terms of mathematical expectations. They obtain worse complexities due to the variance in the stochastic oracle, and their algorithm is limited to the case $g_1\equiv0$ and $g_2$ being the indicator function of a compact convex set. Moreover, all these methods are designed for the Euclidean setting and are not able to take advantage of more general Bregman geometries. 

\subsection{Contributions}
Our main contributions are as follows.
\begin{itemize}
\item \emph{Algorithmic contribution:} We propose \HMPVR (Section~\ref{sec:Algorithm}), to the best of our knowledge the first method for hierarchical VIs that combines variance reduction for finite-sum operators with Tikhonov regularization, general Bregman geometry, and composite nonsmooth terms $g_1,g_2$ on both levels. The full operator is evaluated once per epoch; each inner iteration uses only two evaluations of a single summand.

\item \emph{Almost sure boundedness:} Since the iterates need not belong to the unknown set $\scrS_2$, the standard analysis of Mirror Prox does not apply. Under the Attouch--Czarnecki condition (Assumption~\ref{ass:ACcondition}), we show that the expected energy is uniformly bounded and that the iterates have almost surely bounded sample paths (Proposition~\ref{prop:asymptoticenergy}), without assuming bounded domains.

\item \emph{Simultaneous guarantees on both levels:} For a single ergodic average, Theorem~\ref{thm:gaps} bounds the expected lower-level feasibility gap and the expected upper-level optimality gap simultaneously. Under weak sharpness, the bound on the optimality gap is two-sided, which also controls its absolute value.

\item \emph{Sample complexity:} If $\scrS_2$ is $(\kappa,\rho)$-weakly sharp with $\rho\in[1,2)$, \HMPVR reaches accuracy $\eps$ on both levels with $O\big(|\scrA|+\sqrt{|\scrA|}\,\eps^{-2}\big)$ oracle calls (Corollary~\ref{cor:samplecomplexity}). This improves on the $O(|\scrA|\,\eps^{-2})$ of deterministic methods \citep{samadi_improved_2025,alves2025inertial,dvurechensky2025extragradient}, and on the $O(\eps^{-4})$ of the fully stochastic method of \cite{khalafi2025regularized} whenever $|\scrA|\le\eps^{-4}$; the latter also requires $g_1\equiv0$ and a compact feasible set. For $\rho\geq2$, the bound becomes $O\big(|\scrA|+\sqrt{|\scrA|}\,\eps^{-\rho}\ln^{\rho}(1/\eps)\big)$.

\item \emph{Numerical Experiments:} On equilibrium-selection problems in matrix games, \HMPVR outperforms its deterministic counterparts and R-OpEx, and the flexibility provided by the general Bregman formulation exhibits a further improvement (Section~\ref{sec:numerics}).
\end{itemize}

\section{The Model setting}
\label{sec:model}
%

\subsection{Notation}
For $x \in \scrX$ and $r>0$, $\ball(x,r)$ denotes the ball of radius $r$ around $x$ defined by the norm declared on $\scrX$. The domain of a function $G:\scrX\to\R\cup\{+\infty\}\eqdef(-\infty,\infty]$ is defined as $\dom(G)\eqdef\{x\in\scrX\vert G(x)<+\infty\}$. The class of proper, convex, and lower semi-continuous functions $g:\scrX\to(-\infty,\infty]$ is denoted by $\Gamma_{0}(\scrX)$. The proximal operator of $G$ is defined as $\prox_{G}(u)\eqdef\argmin_{z\in\scrX}\{G(z)+\frac{1}{2}\norm{z-u}^{2}\}.$ 
For a closed convex set $\scrC\subset\scrX$, the metric projection is $P_{\scrC}(x)\eqdef\prox_{\indicator_{\scrC}}(x)$, where the convex indicator function $\indicator_{\scrC}:\scrX\to(-\infty,\infty]$ is defined by $\indicator_{\scrC}(x)=0$ if $x\in\scrC$, and $\indicator_{\scrC}(x)=+\infty$ else. We also denote  $\dist(x,\scrC)\eqdef\norm{x-P_{\scrC}(x)}$. 
The polar cone attached to a set $\scrC\subset\scrX$ 
is $\scrC^{\circ}\eqdef\{p\in\scrX^{*}\vert \inner{p,x}\leq 0 \quad \forall x\in\scrC\}$. 
The normal cone at point $x\in \scrC$ is defined as $\NC_{\scrC}(x)\eqdef\{p\in\scrX^{*}\vert \inner{p,z'-x}\leq 0\quad\forall z'\in\scrC\}$. The Fenchel conjugate of $f\in\Gamma_{0}(\scrX)$ is $f^{\ast}(y)\eqdef\sup_{x\in\dom(f)}\{\inner{y,x}-f(x)\}.$ 
Specifically,  given a closed convex set $\scrC\subset\scrX$, the Fenchel conjugate of $\indicator_\scrC$ is 
the support function of set $\scrC$ defined as $\supp(p|\scrC)\eqdef\sup_{z\in\scrC}\inner{p,z}.$ Note that 
$\inner{p,z}=\supp(p|\scrC)$ for all $p\in\NC_{\scrC}(z).$

\subsection{Model Assumptions}
We require the following mild qualification condition on the data. 
\begin{assumption}[Constraint qualification]
\label{ass:CQ}
The solution set $\scrS_{1}$ of \eqref{eq:P} satisfies
$
\scrS_{1}=\zer(\opF_{1}+\partial g_{1}+\NC_{\scrS_{2}}).
$
\end{assumption}
Assumption \ref{ass:CQ} is reminiscent of the optimization setting studied in \cite{boct2025accelerating}. It is motivated by conditions ensuring a non-smooth sum rule of the form
$\partial_{x}\left(\inner{\opF_{1}(\bar{x}),\Id_{\scrX}(\bullet)-\bar{x}}+g_{1}(\bullet)-g_{1}(\bar{x})+\indicator_{\scrS_{2}}(\bullet)\right)(\bar{x})=\opF_{1}(\bar{x})+\partial g_{1}(\bar{x})+\NC_{\scrS_{2}}(\bar{x})$.
Common assumptions ensuring this property can be found in \cite[Corollary 16.48]{BauCom16}. It implies that for any $x^*\in\scrS_1$, there exists
$p^*\in\NC_{\scrS_2}(x^*)$ with $-F_1(x^*)-p^*\in\partial g_1(x^*)$. We call any such $p^*$ a \emph{multiplier} associated with $x^*$.

Our analysis requires access to a stochastic oracle for the operator $\opV_{s}$ in \eqref{eq:dataDiagonal}, which is Lipschitz continuous in mean in the inputs with respect to distributions over the random index $\xi$ which can exhibit spatial dependence. This is a quite flexible definition, which is very important to design efficient variance reduced estimators in the important application to matrix games \citep{carmon2019variance,alacaoglu2022stochastic}.
\begin{assumption}
\label{ass:Oracle_Bregman}
For all $s\geq 0$, we have access to a stochastic oracle $\opV^{\xi}_{s}$ such that for all $x,y\in \dom(g_{1})\cap\dom(g_{2})$ there exists a distribution $Q_{x,y}$ for which $\opV_{s}(x)-\opV_{s}(y)=\Ex_{\xi\sim Q_{x,y}}[\opV_{s}^{\xi}(x)-\opV_{s}^{\xi}(y)]$ and $\Ex_{\xi\sim Q_{x,y}}[||\opV^{\xi}_{s}(x)-\opV_{s}^{\xi}(y)||^{2}_{*}]\leq L^{2}_{s}\norm{x-y}^{2}$ for some $L_s>0$ satisfying $\sup_{s\geq 0}L_{s}\leq L_{0}.$
\end{assumption}

\begin{example}
\label{ex:sampling_prob}
A sufficient condition for the above assumption is as follows.
By the finite-sum assumption, we have
$\opV_{s}
 = \beta_{s}\opF_{1}+\opF_{2}
 = \sum_{\ca\in\scrA}
   (\beta_{s}\opF_{1}^{\ca}+\opF_{2}^{\ca})
 \eqdef \sum_{\ca\in\scrA}\opV^{\ca}_{s}$.
A natural definition of the stochastic oracle is then 
$\opV^{\xi}_{s}
 = \abs{\scrA}\sum_{a\in\scrA}
   \opV^{a}_{s}\mathbf{1}_{\xi=a}$,
where $\xi:\Omega\to\scrA$ is uniformly distributed with law
$Q_{\ca}\eqdef\Pr(\xi=a)=\frac{1}{\abs{\scrA}}$.
Clearly, $\opV_{s}=\Ex_{\xi\sim Q}[\opV_{s}^{\xi}]$. Assuming that, for $i=1,2$, there exists $L_i>0$ such that
    $\frac{1}{\lvert\scrA\rvert}
    \sum_{\ca\in\scrA}
    \bigl\|F_i^\ca(x)-F_i^\ca(y)\bigr\|_*^2
    \leq L_i^2\|x-y\|^2$,  
we have $   \Ex_{\xi}\bigl\|V_s^\xi(x)-V_s^\xi(y)\bigr\|_*^2\leq 2\lvert\scrA\rvert^2(\beta_s^2 L_1^2+L_2)\norm{x-y}^2.$
Hence, Assumption~\ref{ass:Oracle_Bregman} holds with
$L_s     =     \sqrt{2}\,\lvert\scrA\rvert
    \sqrt{\beta_s^2L_1^2+L_2^2}$.
Since $\beta_s$ is decreasing, we have that $\sup_{s\geq 0}L_{s}\leq \sqrt{2}\,\lvert\scrA\rvert
    \sqrt{\beta_0^2L_1^2+L_2^2}.$
\end{example}

\subsection{Geometric Setting}
We work in a specific geometric setting for the lower level solution set $\scrS_{2}$. Its definition relies on the bifunction
$H^{(\opF,g)}(x,y)\eqdef\inner{\opF(y),x-y}+g(x)-g(y),$ and the mapping 
\begin{equation}\label{eq:phimaintext}
\varphi^{(\opF_{2},g_{2})}(x,u)\eqdef \sup_{y\in\dom(g_{2})} \{H^{(\opF_{2},g_{2})}(x,y)+\inner{y,u}\}\quad (x,u)\in \scrX\times\scrX^{*}.
\end{equation}
This function encodes dual properties of the variational inequality. Indeed, if the operator $\opF_{2}$ is monotone, one can easily see that $H^{(\opF_{2},g_{2}}(x,y)\leq-H^{(\opF_{2},g_{2})}(y,x)$. When combined with \eqref{eq:phimaintext}, we see 
\begin{equation}\label{eq:dualphimaintext}
\begin{aligned}
\varphi^{(\opF_{2},g_{2})}(x,u)&\leq\sup_{y\in\dom(g_{2})}\{\inner{y,u}-H^{(\opF_{2},g_{2})}(y,x)\}=\left(H^{(\opF_{2},g_{2})}(\bullet,x)\right)^{\ast}(u).
\end{aligned}
\end{equation}
 The following summability condition is a variation of the condition presented in \cite{Attouch:2010aa}, and adapted to the deterministic HVI setting in \cite{dvurechensky2025extragradient} and \cite{bot2026regularized}.
 Its compact formulation involves the scalar function $h_{x^{*},p^{*}}:[0,\infty)\to[0,\infty]$, defined as 
 \begin{equation}\label{eq:def_h}
h_{x^{*},p^{*}}(t)\eqdef \varphi^{(\opF_{2},g_{2})}(x^*, tp^{*})-\supp(t p^{*}\vert\scrS_{2}). 
\end{equation}
\begin{lemma}
    Let $x^{*}\in\scrS_{1}$ and $p^{*}\in\NC_{\scrS_{2}}(x^{*})$ an associated multiplier. The function $t\mapsto h_{x^{*},p^{*}}(t)$ defined in \eqref{eq:def_h} has the folloowing properties:
    \begin{itemize}
        \item[(i)] $h_{x^{*},p^{*}}(t)\geq 0$ for every $t\geq 0$ and $h_{x^{*},p^{*}}(0)=0$.
        \item[(ii)] $t\mapsto h_{x^{*},p^{*}}(t)$ is convex and monotonically increasing on $[0,\infty)$.
    \end{itemize}
\end{lemma}
\begin{proof}{Proof}
The proof is very similar to Lemma 2.4 of \cite{bot2026regularized}. 

(i) Since $\supp(t p^{*}\vert \scrS_{2})=t\inner{x^{*},p^{*}}$, we easily see
\[    
h_{x^{*},p^{*}}(t)\geq\sup_{y\in\zer(\opF_{2}+\partial g_{2})}\{H^{(\opF_{2},g_{2})}(x^{*},y)+\inner{y,tp^{*}}\}-\supp(tp^{*}\vert \scrS_{2})\geq t\inner{x^{*},p^{*}}-t\inner{x^{*},p^{*}}=0.
\]
In particular, 
$$
h_{x^{*},p^{*}}(0)=\sup_{y} H^{(\opF_{2},g_{2})}(x^{*},y)=\sup_{y}\left(-(\inner{\opF_{2}(y),y-x^{*}}+g_{2}(y)-g_{2}(x^{*}))\right).
$$
Since $\opF_{2}$ is monotone and $x^{*}$ a solution to the bilevel problem, we readily see $\inner{\opF_{2}(y),y-x^{*}}+g_{2}(y)-g_{2}(x^{*})\leq 0$ for all $y\in\dom(g_{2}).$ The claim follows.

(ii) Since, $h_{x^{*},p^{*}}(t)=\sup_{y}\{H^{(\opF_{2},g_{2})}(x^{*},y)+t\inner{y-x^{*},p}\},$ we see that $t\mapsto h_{x^{*},p^{*}}(t)$ is the supremum of affine functions, hence convex. Take $0\leq t_{1}<t_{2}$. Using the convexity, together with $h_{x^{*},p^{*}}(0)=0$ gives 
$$
h_{x^{*},p^{*}}(t_{1})=h_{x^{*},p^{*}}\left((1-\frac{t_{1}}{t_{2}})0+\frac{t_{1}}{t_{2}}t_{2}\right)\leq (1-\frac{t_{1}}{t_{2}})h_{x^{*},p^{*}}(0)+\frac{t_{1}}{t_{2}}h_{x^{*},p^{*}}(t_{2})\leq h_{x^{*},p^{*}}(t_{2}).
$$
\end{proof}
In order to prove convergence guarantees for method \HMPVR, we will make the following integrability assumption on the lower level problem. It has been introduced in \cite{Attouch:2010aa} by Attouch-Czarnecki, and later on adapted to the hierarchical VI setting in \cite{dvurechensky2025extragradient}. 
\begin{assumption}\label{ass:ACcondition}[\textbf{Attouch-Czarnecki condition}]
For every solution $x^{*}\in\scrS_{1}$ and every $p^{*}\in\textnormal{Range}(\NC_{\scrS_{2}})$, there exists $s_0\in\N_0$ such that
the step sizes $(\tau_{s})_{s\geq 0}$ and the regularization parameters $(\beta_{s})_{s\geq 0}$ satisfy
$\sum_{s=s_0}^{\infty}\tau_{s}h_{x^{*},p^{*}}(\beta_{s})<\infty.$
\end{assumption}
We emphasize that Assumption \ref{ass:ACcondition} does not require that $s_{0}$ is a universal number. The summation index $s_{0}$ can depend on the multiplier $p^{*}$ associated with the focal solution $x^{*}$.
A transparent model assumption under which the Attouch-Czarnecki condition holds is \emph{weak sharpness}. This geometric condition on the lower level solution set has been frequently used in hierarchical optimization \citep{Cabot2005,chen2024penalty,boct2025accelerating}, and hierarchical equilibrium problems alike \citep{samadi_improved_2025,dvurechensky2025extragradient}. 
\begin{definition}[Weak Sharpness]
\label{def:WSMain} 
Let $\scrS$ be the solution set of the variational inequality with data $(\opF,g)$. We say $\scrS$ is $(\kappa,\rho)$-weak sharp with $\kappa>0$ and $\rho\geq 1$ if for all $x^{\ast}\in\scrS$ and for all $x\in\dom(g)$ we have 
$H^{(\opF,g)}(x,x^{\ast})\geq\kappa\rho^{-1}\dist(x,\scrS)^{\rho}.$
\end{definition}
\begin{remark}
\label{rem:Tikhonov}
Assumption \ref{ass:ACcondition} and weak sharpness are well aligned with each other. Assume that $\scrS_{2}=\zer(\opF_{2}+\partial g_{2})$ is $(\kappa,\rho)$-weakly sharp, with $\kappa>0$ and $\rho\geq 1$. For all $x\in\dom(g_{2})$ and for all $x^{*}\in\scrS_{2}$. For fixed $x^{*}\in\scrS_{2}$ is fixed, we obtain a point-wise comparison of convex functions $H(x)\geq N(x)$, where $H(x)\equiv H^{(\opF_{2},g_{2})}(x,x^{*})$ and $N(x)\equiv\frac{\kappa}{\rho}\dist(x,\scrS_{2})^{\rho}$. Passing to the Fenchel-conjugate, it follows $H^{*}(y)\leq N^{*}(y)$. A simple computation shows 
$$N^{*}(y)=\supp(y\vert\scrS_{2})+\begin{cases}\kappa^{1-\rho^{*}}\frac{1}{\rho^{*}}\norm{y}_{*}^{\rho^{*}}& \text{if } \rho>1\\
\iota_{\scrB_{\norm{\cdot}_*}(0,\kappa)} & \text{if }\rho=1
\end{cases}$$
where $\rho^{*}=\frac{\rho}{\rho-1}$ and $\scrB_{\norm{\cdot}_*}(0,\kappa)$ is a ball in the dual norm centered at $0$ with radius $\kappa$.
Setting $y=\beta_{s}p^{*}$, eq. \eqref{eq:def_h} yields $h_{x^{*},p^{*}}(\beta_{s}p^{*})\leq N^{\ast}(\beta_{s}p^{\ast})-\supp(\beta_{s}p^{\ast}\vert\scrS_{2}).$
If $\rho>1$, then Assumption~\ref{ass:ACcondition} holds with $s_0=0$ whenever $\sum_{s=1}^{\infty}\tau_{s}\beta^{\rho^{*}}_{s}<\infty$. If $\rho=1$, then the assumption holds whenever there exists $s_0$ such that $\beta_s\norm{p^*}_*\leq \kappa$ for $s\geq s_0$. This trivially holds when $\beta_s$ is a decreasing sequence approaching $0$.
\end{remark}

\begin{remark}
Weak sharpness is a stronger condition than the Attouch-Czarnecki condition. Appendix \ref{app:AC} constructs a family of operators in $\R^{3}$ for which the solution set is not weak sharp for an $\rho$, but the Assumption \ref{ass:ACcondition} still holds true.
\end{remark}

\section{Hierarchical Mirror Prox with Variance reduction} 
\label{sec:Algorithm} 
%

Stochastic Mirror Prox \citep{juditskyNemirovskiTauvel11}, and its variance-reduced version \citep{alacaoglu2022stochastic}, are known for solving single-level VI's with general Bregman divergences. Due to the hierarchical nature of problem \eqref{eq:P}, the standard analysis for this method does not immediately translate to our setting. Particularly, the analysis for single-level VI's relies on the fact that the iterates stay feasible, which is not the case in our setting since they are not guaranteed to belong to $\scrS_2$ as this set is a-priori unknown. Moreover, the challenging task is to derive convergence rates separately in terms of feasibility and optimality gaps (cf. Definition \ref{def:gaps}). In order to tackle these difficulties, some new proof ideas have to be developed. 

To set the stage, we begin with some standard definitions from the literature on Bregman-methods (cf. \cite{FOMSurvey,teboulle2018simplified}). 
\begin{definition}
    Let $\scrC\subseteq\scrX$ be a nonempty convex and open subset. A function $\distance:\scrX\to(-\infty,\infty]$ is called a \emph{distance generating kernel} with respect to $\scrC$, denoted by $\distance\in\setK(\scrC)$, if
    \begin{itemize}
        \item[(a)] $\distance$ is proper, lower semi-continuous, $\dom(\distance)\subseteq\cl(\scrC)$ and $\dom(\partial\distance)=\scrC$;
        \item[(b)] $\distance$ is continuously differentiable on $\scrC$; 
        \item[(c)] $\distance$ is 1-strongly convex on $\dom(\distance).$
        \end{itemize}
\end{definition}

We impose a compatibility assumption between the domain of the non-smooth composite functions in \eqref{eq:P} and the distance generating kernel. It is essentially imposed to make the iterates of the algorithm well-defined.
\begin{assumption}\label{ass:BregmanCompatible}
  It holds that $\scrX_{g}\eqdef \dom(g_{1})\cap\dom(g_{2})\subseteq\dom(\distance).$
\end{assumption}
Given $\distance\in\setK(\scrC)$, the \emph{Bregman divergence} for a pair $(x,z)\in\dom(\distance)\times\dom(\partial\distance)$ is defined as
$D(x,z)\eqdef \distance(x)-\distance(z)-\inner{\nabla\distance(z),x-z}$.  For a compact set $\scrU \subset \dom(\distance)$, we define its prox diameter via $D_{\scrU}^2
\eqdef \sup_{x,y\in\scrU}D(x,y)<\infty $. 

\begin{algorithm}[t]
\SetAlgoLined
\KwData{$(\tau_{s})_{s\geq 0},\alpha\in(0,1)$, $K>0$, $(\beta_{s})_{s\geq 0}$}
\SetKwInOut{Init}{Initialization}
\Init{$x_j^{-1} = x_0^0 = w^0=\bar{w}^{0}$ for all $j \in [K]$ with $w^{0}\in\scrX_{g}\cap\dom(\partial\distance).$} 

\For{$s = 0,1,\ldots$}{
\For{$k=0,1,\ldots ,K-1$}{
%
Compute $y_{k+1}^s$ by \eqref{eq:mpupd1}\;

Fix distribution $Q_{y_{k+1}^s,w^s}$ and sample $\xi_k^s$ according to it\;
Query the stochastic oracle \eqref{eq:A-Breg} to retrieve $\opA_{k+1}^s$\;
Compute $x_{k+1}^{s}$ by \eqref{eq:mpupd2}.

}
Set $w^{s+1}=\frac1K\sum_{k=1}^K x_k^s, x_0^{s+1}=x_K^s$, and $\nabla\distance(\bar w^{s+1})=\frac1K\sum_{k=1}^K\nabla\distance(x_k^s)$.
}
\caption{Hierarchical Mirror Prox with Variance Reduction ($\HMPVR$)}
\label{alg:MirrorProx}
\end{algorithm}
Note that the full batch estimator $V_s (w^s)$ is calculated in the outer loop and stored to be accessed in the inner loop. Thus, each inner loop only requires two evaluations of the stochastic oracle $V_s^{\xi^s_k}(\cdot)$. The well-definedness of Algorithm \ref{alg:MirrorProx} is demonstrated in Appendix \ref{app:welldefined}.

\section{Complexity Analysis}
\label{sec:complexity}
%

\subsection{Gap functions and first energetic bounds} 

Gap functions are a common tool to measure the suboptimality of a given test point when solving a VI. For single-level VIs, a popular gap function is Auslender's dual gap \citep{auslender1976optimisation}, defined as $\Theta(x\vert\opF,g,\scrU)\eqdef\sup_{y\in\scrU}H^{(\opF,g)}(x,y)$. Here $\scrU\subset\scrX$ is a compact subset, which makes the gap function well defined even in cases where $\dom(g)$ is unbounded \citep{solodov2003merit,NesDual07}. Since our aim is to solve hierarchical VIs, we have to consider two gap functions, one for the upper level and one for the lower level. The appropriate definition of such hierarchical gap functions is as follows: 
\begin{definition}\label{def:gaps}
Given a compact set $\scrC \subset \scrX$, we define the \emph{feasibility gap} and \emph{optimality gap} for \eqref{eq:P} as 
$\Theta_{\rm Feas}(x\vert\scrC)=\sup_{y\in\scrC} H^{(\opF_{2},g_{2})}(x,y)$, and $\Theta_{\rm Opt}(x\vert\scrC\cap\scrS_{2})=\sup_{y\in\scrC\cap\scrS_{2}} H^{(\opF_{1},g_{1})}(x,y).$
\end{definition}
Note that when $\opF_{2}$ is continuous and monotone and $\scrC$ includes the solution set $\scrS_{2}$, then $\Theta_{\rm Feas}(x\vert\scrC)=0$ if and only if $x\in\scrS_{2}$ \cite{NesDual07,dvurechensky2025extragradient}. Also, if $x\in\scrC$ then $\Theta_{\rm Feas}(x\vert\scrC)\geq 0$. Hence, by choosing a sufficiently large comparator set $\scrC$, containing the iterates of the algorithm after a sufficiently long runtime, we can ensure that the feasibility gap is nonnegative. However, if $x\notin\scrC$, non-negativity may not hold. Since generally $x$ may not be in $\scrS_2\cap C$, the optimality gap is an a-priori signless quantity. In the context of solving hierarchical equilibrium problems, it is thus important to establish lower and upper bounds on the optimality gap. The recent literature on hierarchical optimization worked out various geometric conditions which allows one to sign the gap functions. 

Combining weak sharpness with the optimality measures $\Theta_{\rm Opt}$ and $\Theta_{\rm Feas}$, we can use the following results from \cite{dvurechensky2025extragradient} to establish lower bounds on the gap functions.

\begin{lemma}\label{lem:LB}
Consider problem \eqref{eq:P}. Let Assumption \ref{ass:standing} and \ref{ass:CQ} hold. Let $\scrU_1\subseteq\dom(g_{1})$ be a nonempty compact set with $\scrU_1\cap\scrS_{1}\neq\emptyset$. Then, there exists a constant $B_{\scrU_1}>0$ s.t.
\begin{equation}\label{eq:LB1}
\Theta_{\rm Opt}(x\vert\scrU_1\cap\scrS_1)\geq-B_{\scrU_1}\dist(x,\scrS_{2}) \quad\forall x\in\scrX.
\end{equation}
Suppose $\scrS_{2}$ is $(\kappa,\rho)$-weakly sharp. Then for all nonempty and compact subsets $\scrU_2\subseteq\dom(g_{2})$ with $\scrU_{2}\cap\scrS_{2}\neq\emptyset$, and all $x\in\dom(g_{2})$, we have 
\begin{equation}\label{eq:WS}
\dist(x,\scrS_{2})\leq\left[\rho\kappa^{-1}\Theta_{\rm Feas}(x\vert \scrU_2\cap \scrS_2)\right]^{1/\rho}.
\end{equation}
\end{lemma}
To work out the evolution of the sample paths generated by $\HMPVR$, we have to keep track of two indices, measuring the outer and the inner loop iterations.
To keep track of this information structure, we define the filtration
\[
\scrH_{s,k}\eqdef\sigma\bigl(w^0,\bar w^0,(\xi^t_j)_{0\leq t<s,\,0\leq j\leq K-1},(\xi^s_j)_{0\leq j\leq k-1}\bigr),\; \scrF_{s}\eqdef \scrH_{s,0},
\]
for $s\geq0$ and $0\leq k\leq K$, so that $\scrH_{s,K}=\scrH_{s+1,0}$. Note that $y^{s}_{k+1}$ and $w^s$ are measurable with respect to $\scrH_{s,k}$, but $x^{s}_{k+1}$ is measurable with respect to $\scrH_{s,k+1}$.\\
The first important step in the complexity analysis of the scheme is a one-step energy inequality on the sample path. The main energy terms appearing in this inequality are 
\begin{equation}
\label{eq:E-Breg}
\begin{split}
\scrE^{0}(x)&\eqdef(\alpha+(1-\alpha)K)D(x,x_0^0),\text{ and }\\
\scrE^{s}(x)&\eqdef\alpha D(x,x_0^{s})+(1-\alpha) \sum_{j=1}^{K}D(x,x_j^{s-1}).  
\end{split}
\end{equation}
for all $x\in\dom(\distance)$ and $s\geq 1$. To capture the stochastic errors arising in the iteration, we introduce the function sequences 
\begin{eqnarray}\label{eq:Psi-Breg}
&\Psi_k^s(x)\eqdef\inner{\opV_s(y_{k+1}^s),y_{k+1}^s-x}+G_s(y_{k+1}^s)-G_s(x),\\
&M_1(x,s,k)\eqdef\inner{\opA_{k+1}^s-\opV_s(y_{k+1}^s),x-y_{k+1}^s},\label{eq:M1}\\
&M_2(s,k)\eqdef\tau_s\bigl\langle\opV_s^{\xi_k^s}(y_{k+1}^s)-\opV_s^{\xi_k^s}(w^s),y_{k+1}^s-x_{k+1}^s\bigr\rangle-\frac12\norm{x_{k+1}^s-y_{k+1}^s}^2-\frac{1-\alpha}{2}\norm{y_{k+1}^s-w^s}^2.\label{eq:M2}
\end{eqnarray}
Note that 
\begin{equation}\label{eq:psi_H}
    \Psi_{k}^{s}(x)=-\beta_{s}H^{(\opF_{1},g_{1})}(x,y_{k+1}^{s})-H^{(\opF_{2},g_{2})}(x,y_{k+1}^{s}).
\end{equation}
In terms of these expressions, we report the following basic energetic bounds. 
\begin{lemma}\label{lem:Breg-Energy}
Let Assumptions \ref{ass:standing}, \ref{ass:CQ} and \ref{ass:BregmanCompatible} hold. Consider Algorithm \ref{alg:MirrorProx}, run with $\tau_{s}>0$. Then, for all $x\in \scrX_g$, $s\ge0$ and $0\le k\le K-1$,
\begin{equation}\label{eq:togetherbound}
\tau_s\Psi^s_k(x)+D(x,x^s_{k+1})
\le\alpha D(x,x^s_k)+\frac{1-\alpha}{K}\sum_{j=1}^KD(x,x^{s-1}_j)
+\tau_sM_1(x,s,k)+M_2(s,k),
\end{equation}
and, summing over $k$,
\begin{equation}\label{eq:togetherbound_1}
\sum_{k=0}^{K-1}\tau_s\Psi_k^s(x)+\scrE^{s+1}(x)\leq\scrE^s(x)+\sum_{k=0}^{K-1}\tau_s M_1(x,s,k)+\sum_{k=0}^{K-1}M_2(s,k) \quad \forall x\in\scrX_{g}.
\end{equation}
\end{lemma}
\begin{proof}{Proof.}
We start by applying Lemma~\ref{lem:bregmanproxineq} to the update step \eqref{eq:mpupd1} with $x = x_{k+1}^s$ 
\begin{equation}\label{eq:proxyupd}
   \begin{aligned}
        \tau_s &\left(G_s(x_{k+1}^s) - G_s (y^s_{k+1}) + \inner{\opV_{s}(w^s), x_{k+1}^s- y^s_{k+1}}\right) \\
        &\geq  D(x_{k+1}^s,y_{k+1}^s) + \alpha \left(D(y_{k+1}^s,x_k^s) - D(x_{k+1}^s,x_k^s)\right)+(1-\alpha) \left(D(y_{k+1}^s, \bar{w}^s) - D(x_{k+1}^s,\bar{w}^s)\right).
   \end{aligned}
\end{equation}
Similar for the update step \eqref{eq:mpupd2} with general $ x \in \scrX$:
\begin{equation}\label{eq:proxxupd}
   \begin{aligned}
        \tau_s\left(G_s(x) - G_s(x_{k+1}^s) + \inner{\opA_{k+1}^s, x-x_{k+1}^s }\right) &\geq  D(x,x_{k+1}^s) + \alpha \left(D(x_{k+1}^s,x_k^s) - D(x,x_k^s)\right)\\
        & \quad +(1-\alpha) \left(D(x_{k+1}^s, \bar{w}^s) - D(x,\bar{w}^s)\right).
   \end{aligned}
\end{equation}
Adding \eqref{eq:proxxupd} with \eqref{eq:proxyupd}, we continue with the bound
\begin{equation}\label{eq:sumproxineq}
   \begin{aligned}
        \tau_s&\left(G_s(x) - G_s(y_{k+1}^s) + \inner{\opA_{k+1}^s, x - x_{k+1}^s} +\inner{\opV_s(w^s), x_{k+1}^s- y^s_{k+1}}\right) \\
        &\geq  D(x,x_{k+1}^s) + D(x_{k+1}^s,y_{k+1}^s)+\alpha \left(D(y_{k+1}^s,x_k^s) - D(x,x_k^s)\right)\\
        &+(1-\alpha) \left(D(y_{k+1}^s, \bar{w}^s) - D(x,\bar{w}^s)\right).
   \end{aligned}
\end{equation}
By the definition of $ \nabla \distance(\bar{w}^s)$, we have for all $u,v\in\dom(\distance)$
\begin{equation}\label{eq:dualgrad}
   \begin{aligned}
        D(u,\bar{w}^s) - D(v,\bar{w}^s) &= \distance(u) - \distance(v) + \inner{\nabla \distance (\bar{w}^s), v-u}\\
        &= \distance(u) - \distance(v) + \inner{\frac{1}{K}\sum_{j=1}^{K} \nabla \distance(x_j^{s-1}),v-u}\\
        &= \frac{1}{K}\sum_{j=1}^{K} \left[\distance(u) - \distance(v) + \inner{ \nabla \distance(x_j^{s-1}),v-u}\right]\\
        &= \frac{1}{K}\sum_{j=1}^{K} \left[D(u, x_j^{s-1}) - D(v,x_j^{s-1})\right].
   \end{aligned}
\end{equation}
Plugging \eqref{eq:dualgrad} into \eqref{eq:sumproxineq}, and adding a zero in the inner product terms, we obtain
\begin{equation}\label{eq:Bregindermetiade}
\begin{aligned}
            &\tau_s\left(G_s(x) - G_s(y_{k+1}^s) + \inner{\opA_{k+1}^s, x - y_{k+1}^s} +\inner{\opV_{s}^{\xi_k^s}(y_{k+1}^s)-V_s^{\xi_k^s}(w^s), y^s_{k+1}-x_{k+1}^s}\right) \\
        & \geq  D(x,x_{k+1}^s) + D(x_{k+1}^s,y_{k+1}^s)+\alpha \left(D(y_{k+1}^s,x_k^s) - D(x,x_k^s)\right)+\frac{1-\alpha}{K}\sum_{j=1}^{K} \left[D(y_{k+1}^s, x_j^{s-1}) - D(x,x_j^{s-1})\right].
   \end{aligned}\end{equation}
We now use the strong-convexity of the Bregman divergence and Jensen's inequality, to estimate
\begin{align}
        &\frac{1-\alpha}{K}\sum_{j=1}^{K} D(y_{k+1}^s, x_j^{s-1}) \geq \frac{1-\alpha}{K}\sum_{j=1}^{K} \frac{1}{2} \norm{y_{k+1}^s-x_j^{s-1}}^2 \geq \frac{1-\alpha}{2} \norm{y_{k+1}^s - w^s}^2,\label{eq:Dstronglyconvex1}\\
        &D(x_{k+1}^s,y_{k+1}^s) \geq \frac{1}{2}\norm{x_{k+1}^s - y_{k+1}^s}^2.\label{eq:Dstronglyconvex2}
   \end{align}
Injecting \eqref{eq:Dstronglyconvex1} and \eqref{eq:Dstronglyconvex2} into \eqref{eq:Bregindermetiade} and using the definitions \eqref{eq:Psi-Breg}, \eqref{eq:M1} and \eqref{eq:M2}, we obtain
\begin{equation}
   \begin{aligned}
        &\tau_s \Psi^s_k(x) \leq \tau_{s}\Psi^{s}_{k}(x)+ \alpha D(y_{k+1}^s,x_k^s)  \\
        & \leq \tau_{s} M_1(x,s,k)+ M_2(s,k)  + \alpha D(x,x_k^s) - D(x,x_{k+1}^s) +\frac{1-\alpha}{K} \sum_{j=1}^{K}D(x,x_j^{s-1})\\
        &=\tau_{s} M_1(x,s,k)+ M_2(s,k)  + \alpha (D(x,x_k^s) - D(x,x_{k+1}^s))-(1-\alpha)D(x,x^{s}_{k+1})+ \frac{1-\alpha}{K} \sum_{j=1}^{K}D(x,x_j^{s-1}).
   \end{aligned}
\end{equation}
Summing over $k=0,1,\ldots,K-1$, using $x^{s+1}_0=x^s_K$ (and $x^{-1}_j=x^0_0$ for $s=0$) and the definition \eqref{eq:E-Breg}, we arrive at the claimed energy inequality \eqref{eq:togetherbound_1}.
\end{proof}
We now establish two one-step energy bounds in terms of the conditional
expectation, with and without the use of the dual function $h_{x^{*},p^{*}}$.
\begin{lemma}
\label{lem:Exp-E-Breg}
    Let Assumptions \ref{ass:standing}, \ref{ass:CQ}, \ref{ass:Oracle_Bregman}, and \ref{ass:BregmanCompatible} hold. Consider Algorithm \ref{alg:MirrorProx}, run with deterministic step sizes $0<\tau_s\leq \frac{\sqrt{1-\alpha}}{L_{s}}\gamma$, where $\gamma\in(0,1/\sqrt{2}).$ 
   Let $x^*\in\scrS_1$ with associated multiplier $p^*$. Let $s_0\in\N_0$, and set
 $c\eqdef\tfrac12-\gamma^2,\; \chi_s\eqdef\frac{\tau_s\beta_s\|p^*\|_*}{1-\alpha}$, as well as $\varepsilon_s\eqdef K\tau_s\,h_{x^{*},p^{*}}(\beta_s), e_s\eqdef\frac{(1-\alpha)K}{2}\Big(\chi_s+\frac{\chi_s^2}{c}\Big)$, and 
 $R_s\eqdef(1-\alpha)c\sum_{k=0}^{K-1}\|y_{k+1}^s-w^s\|^2 +\frac14\sum_{k=0}^{K-1}\|x_{k+1}^s-y_{k+1}^s\|^2.$ Then, for $s\geq 0$
\begin{eqnarray}
\Ex\big[\scrE^{s+1}(x^*)+R_s\,\big|\,\mathcal F_s\big]&\le&\scrE^s(x^*)+\varepsilon_s,\label{eq:onestep_AC}\\
\Ex\big[\scrE^{s+1}(x^*)+\tfrac12R_s\,\big|\,\mathcal F_s\big]&\le&\Big(1+\chi_s\Big)\scrE^s(x^*)+e_s,\label{eq:onestep_burnin}
\end{eqnarray}
\end{lemma}
\begin{proof}{Proof.}
Fix $s\ge0$ and $0\le k\le K-1$. Young's inequality,
Assumption~\ref{ass:Oracle_Bregman} and $\tau_s^2L_s^2\le(1-\alpha)\gamma^2$
give
\begin{align}
\Ex[M_2(s,k)\vert\scrH_{s,k}] &\leq \tau_s^2\Ex[\norm{\opV_s^{\xi_k^s}(w^s)-\opV_s^{\xi_k^s}(y_{k+1}^s)}_*^2\vert\scrH_{s,k}]\nonumber\\
&-\frac14\Ex[\norm{y_{k+1}^s-x_{k+1}^s}^2\vert\scrH_{s,k}]-\frac{1-\alpha}{2}\norm{y_{k+1}^s-w^s}^2  \nonumber \\
&\leq -\frac14\Ex[\norm{y_{k+1}^s-x_{k+1}^s}^2\vert\scrH_{s,k}]-(1-\alpha)\left(\frac12-\gamma^2\right)\norm{y_{k+1}^s-w^s}^2.\label{eq:boundM2}
\end{align}

We continue by bounding $-\Psi^s_k(x^*)$. By definition, $\Psi^{s}_{k}(x)=-\beta_{s}H^{(\opF_{1},g_{1})}(x,y^{s}_{k+1})-H^{(\opF_{2},g_{2})}(x,y^{s}_{k+1}).$
Using the monotonicity of $\opF_1$, the subgradient inequality, and the definition of $p^*$ results in
\begin{eqnarray*}
-H^{(\opF_{1},g_{1})}(x^{*},y^{s}_{k+1})&+&\inner{p^{*},y^{s}_{k+1}-x^{*}}
=\inner{\opF_{1}(y^{s}_{k+1}),y^{s}_{k+1}-x^{*}}+g_{1}(y^{s}_{k+1})-g_{1}(x^{*})+\inner{p^{*},y^{s}_{k+1}-x^{*}}\\
&\geq& \inner{\opF_{1}(x^{*}),y^{s}_{k+1}-x^{*}}+g_{1}(y^{s}_{k+1})
-g_{1}(x^{*})+\inner{p^{*},y^{s}_{k+1}-x^{*}}\geq 0.
\end{eqnarray*}
Thus, using the decomposition of $\Psi_{k}(x^{*})$, we obtain
\begin{equation}\label{eq:bound_minusPsi_1}
-\Psi_{k}^s(x^*)\le H^{(\opF_{2},g_{2})}(x^{*},y^{s}_{k+1})
+\beta_{s}\inner{p^{*},y^{s}_{k+1}-x^{*}}.
\end{equation}
Next, we bound the right-hand side of \eqref{eq:bound_minusPsi_1} in two ways.\\
First, we immediately see from the definition 
\begin{equation}
-\Psi_{k}^s(x^*)\leq \varphi^{(\opF_{2},g_{2})}(x^{*},\beta_{s}p^{*})
-\supp(\beta_{s}p^{*}\vert\scrS_{2})
= h_{x^{*},p^{*}}(\beta_s).\label{eq:bound_minusPsi}
\end{equation}
%
Second, since $x^*\in\scrS_2$, i.e., $-\opF_2(x^*)\in\partial g_2(x^*)$, the subgradient
inequality and the monotonicity of $\opF_2$ give
\[
H^{(\opF_2,g_2)}(x^*,y^s_{k+1})
\le\inner{\opF_2(y^s_{k+1})-\opF_2(x^*),x^*-y^s_{k+1}}\le0 .
\]
Hence, by \eqref{eq:bound_minusPsi_1} and Young's inequality applied to each
summand,
\begin{eqnarray*}
&-\tau_s&\Psi^s_k(x^*)\le\tau_s\beta_s\|p^*\|_*\big(\|y^s_{k+1}-w^s\|+\|w^s-x^*\|\big)\\
&\le&\left(\frac{\tau_s^2\beta_s^2\|p^*\|_*^2}{2(1-\alpha)c}+\frac{(1-\alpha)c}{2}\|y^s_{k+1}-w^s\|^2\right)+\left(\frac{\tau_s\beta_s\|p^*\|_*}{2}+\frac{\tau_s\beta_s\|p^*\|_*}{2}\|w^s-x^*\|^2\right).
\end{eqnarray*}
Since $w^s=\frac1K\sum_{j=1}^{K-1}x^{s-1}_j$ (with $x^{-1}_j=x^0_0$), Jensen's
inequality, and the $1$-strong convexity of the Bregman divergence, gives 
$$
\frac{1}{2}\norm{x^{*}-w^{s}}^{2}=\frac{1}{2}\norm{\frac{1}{K}\sum_{j=1}^{K}(x^{*}-x^{s-1}_{j})}^{2}\leq\frac{1}{2K}\sum_{j=1}^{K}\norm{x^{*}-x^{s-1}_{j}}^{2}\leq \frac{1}{K}\sum_{j=1}^{K-1}D(x^{*},x^{s-1}_{j}).
$$
Consequently, $\frac{(1-\alpha)K}{2}\norm{x^{*}-w^{s}}^{2}\leq\alpha D(x^{*},x^{s}_{0})+(1-\alpha)\sum_{j=1}^{K-1}D(x^{*},x^{s-1}_{j})=\scrE^{s}(x^{*}).$
Altogether, using the notation $c\eqdef\tfrac12-\gamma^2,\; \chi_s\eqdef\frac{\tau_s\beta_s\|p^*\|_*}{1-\alpha},\; e_s\eqdef\frac{(1-\alpha)K}{2}\Big(\chi_s+\frac{\chi_s^2}{c}\Big)$, we are left with 
\begin{equation}\label{eq:bound_minusPsi_burnin}
-\tau_s\Psi^s_k(x^*)\le\frac{(1-\alpha)c}{2}\|y^s_{k+1}-w^s\|^2
+\frac{\chi_s}{K}\scrE^s(x^*)+\frac{e_s}{K} .
\end{equation}
%
Using the notation $\varepsilon_s \eqdef K\tau_s\,h_{x^{*},p^{*}}(\beta_s)$, we sum \eqref{eq:bound_minusPsi}, respectively
\eqref{eq:bound_minusPsi_burnin}, over $k$ and inserting the result into
\eqref{eq:togetherbound_1} gives
\begin{eqnarray*}
&\scrE^{s+1}(x^{*})\le\scrE^{s}(x^{*})+\eps_s+\sum_{k=0}^{K-1}\big(\tau_sM_1(x^*,s,k)+M_2(s,k)\big), \text{ and }\\
&\scrE^{s+1}(x^{*})\le(1+\chi_s)\,\scrE^{s}(x^{*})+e_s
+\tfrac{(1-\alpha)c}{2}\sum_{k=0}^{K-1}\norm{y^s_{k+1}-w^s}^2+\sum_{k}\big(\tau_sM_1(x^*,s,k)+M_2(s,k)\big).
\end{eqnarray*}
We take $\Ex[\cdot\mid\scrF_s]$. Since
$\scrF_s\subseteq\scrH_{s,k}$, the tower property together with
$\Ex[M_1(x^*,s,k)\mid\scrH_{s,k}]=0$ and \eqref{eq:boundM2} gives
$\Ex[\sum_k(\tau_sM_1(x^*,s,k)+M_2(s,k))\mid\scrF_s]\le-\Ex[R_s\mid\scrF_s]$,
and $\scrE\textit{}^s(x^*)$ is $\scrF_s$-measurable. This proves \eqref{eq:onestep_AC}. Since
$\frac{(1-\alpha)c}{2}\sum_k\|y^s_{k+1}-w^s\|^2\le\frac12R_s$, the second inequality yields \eqref{eq:onestep_burnin}.
\end{proof}
\begin{lemma}
\label{lem:bounded_Bregman}
Let Assumptions \ref{ass:standing}, \ref{ass:CQ}, \ref{ass:Oracle_Bregman} and \ref{ass:BregmanCompatible} hold. Let $x^*\in \scrS_1$ with associated multiplier $p^*$. Under the same parameter conditions as
stated in Lemma~\ref{lem:Exp-E-Breg}, for every $S\ge1$ and $s_0\in \mathbb{N}_0$, with
$$
\tilde{A}_S\eqdef\exp\Big(\sum_{s=0}^{S-1}\chi_s\Big)\Big(\scrE^0(x^*)+\sum_{s=0}^{S-1}e_s\Big),
\quad
A_S\eqdef2\tilde{A}_{\min(S,s_0)}+\sum_{s=s_0}^{S-1}\eps_s,
$$
we have
\begin{equation}\label{eq:exactresidualbudget}
 \Ex[\scrE^S(x^*)]+\sum_{s=0}^{S-1}\Ex[R_s]\le A_S,
 \text{ and }
 \max_{0\leq s\leq S}\Ex[\scrE^s(x^*)]\le A_S,
\end{equation}
where empty sums are defined as zero, and, if $s_0=0$, the term $2\tilde{A}_0$ can
be replaced by $\scrE^0(x^*)$.
In particular,
\begin{eqnarray}
 &\sum_{s=0}^{S-1}\sum_{k=0}^{K-1}\Ex\left[\|y_{k+1}^s-w^s\|^2\right]
 \le\frac{A_S}{(1-\alpha)c},\;\sum_{s=0}^{S-1}\sum_{k=0}^{K-1}\Ex\left[\|x_{k+1}^s-y_{k+1}^s\|^2\right]
 \le4A_S,\label{eq:separateresiduals}\\
 &\sum_{s=0}^{S-1}\sum_{k=0}^{K-1}
 \bigl((1-\alpha)\Ex\left[\|y_{k+1}^s-w^s\|^2\right] +\Ex\left[\|x_{k+1}^s-y_{k+1}^s\|^2\right]\bigr)
 \le\frac{A_S}{\min\{c,1/4\}},
 \label{eq:combinedresiduals}
\end{eqnarray}
and, for all $0\le s\le S-1$,
\begin{equation}\label{eq:boundy}
\Ex[\norm{w^{s}-x^{*}}^{2}]\leq\frac{2A_{S}}{(1-\alpha)K}
\quad\text{and}\quad
\frac{1}{K}\sum_{k=0}^{K-1}\Ex[\norm{y^{s}_{k+1}-x^{*}}]\leq\Big(\sqrt2+\frac1{\sqrt c}\Big)\sqrt{\frac{A_S}{(1-\alpha)K}}.
\end{equation}
\end{lemma}
\begin{proof}{Proof:}
Lemma \ref{lem:Exp-E-Breg} establishes that 
\begin{eqnarray}
    \Ex[\scrE^{s+1}(x^{*})+R_{s}]&\leq&\Ex[\scrE^{s}(x^{*})]+\eps_{s}, \label{eq:Lem5.1}\\
    \Ex[\scrE^{s+1}(x^{*})+\frac{1}{2}R_{s}]&\leq& (1+\chi_{s})\Ex[\scrE^{s}(x^{*})]+e_{s}. \label{eq:Lem5.2}
\end{eqnarray}
Define $a_{s}=\Ex[\scrE^{s}(x^{*})]$ and $b_{s}=\Ex[R_{s}]$, so that \eqref{eq:Lem5.2} reads as $a_{s}+\frac{1}{2}b_{s}\leq (1+\chi_{s})a_{s}+e_{s}.$
Let $B_{s}\eqdef a_{s}+\frac{1}{2}\sum_{t=0}^{s-1}b_{t}$ and $B_{0}=a_{0}=\scrE^{0}(x^{*}).$ We obtain
\[
B_{s+1}\leq(1+\chi_{s})a_{s}+e_{s}+\frac{1}{2}\sum_{t=0}^{s-1}b_{t}.
\]
Because $\chi_{s}\geq 0,b_{s}\geq 0$, we have $\frac{1}{2}\sum_{t=0}^{s-1}b_{t}\leq \frac{1+\chi_{s}}{2}\sum_{t=0}^{s-1}b_{t}.$ Consequently, 
\[
B_{s+1}\leq(1+\chi_{s})(a_{s}+\frac{1}{2}\sum_{t=0}^{s-1}b_{t})+e_{s}=(1+\chi_{s})B_{s}+e_{s}.
\]
Iterating this, and using the simple bound $(1+\chi_{s})\leq \exp(\chi_{s}),$ we arrive at the estimate 
\[
B_{S}\leq \prod_{s=0}^{S-1}(1+\chi_{s})(B_{0}+\sum_{t=0}^{S-1}e_{t})\leq\exp(\sum_{s=0}^{S-1}\chi_{s})(B_{0}+\sum_{t=0}^{S-1}e_{t})=\tilde{A}_{S}.
\]
This yields $\Ex[\scrE^{S}(x^{*})]+\sum_{s=0}^{S-1}\Ex[R_{s}]\leq 2\tilde{A}_{S}.$

For $S>s_{0}$, we use \eqref{eq:Lem5.1}, to obtain $b_{s}\leq a_{s}-a_{s+1}+\eps_{s}$, or in integrated form 
\[
\sum_{s=s_{0}}^{S-1}b_{s}+a_{S}\leq a_{s_{0}}+\sum_{s=s_{0}}^{S-1}\eps_{s}.
\]
This gives 
$$
    a_{S}+\sum_{s=0}^{S-1}b_{s}=a_{S}+\sum_{s=0}^{s_{0}-1}b_{s}+\sum_{s=s_{0}}^{S-1}b_{s}\leq a_{s_0}+\sum_{s=s_{0}}^{S-1}\eps_{s}+\sum_{s=0}^{s_{0}-1}b_{s}\leq 2\tilde{A}_{s_{0}}+\sum_{s=s_{0}}^{S-1}\eps_{s}\leq A_{S}, 
$$
where 
$A_{S}\eqdef \left\{\begin{array}{ll} 2\tilde{A}_{S} & \text{if }S\leq s_{0}\\ 2\tilde{A}_{s_{0}}+\sum_{s=s_{0}}^{S-1}\eps_{s} & \text{ if }S>s_{0}.
\end{array}\right.$ The function $s\mapsto A_{s}$ is non-decreasing, so that the combination of the above two estimates gives us 
$\max_{0\leq s\leq S}\Ex[\scrE^{s}(x^{*})]\leq A_{S}$ for all $S\geq 0$, as well as 
$$
\sum_{t=0}^{S-1}\Ex[(1-\alpha)c\sum_{k=0}^{K-1}\norm{y^{s}_{k+1}-w^{s}}^{2}+\frac{1}{4}\sum_{k=0}^{K-1}\norm{x^{s}_{k+1}-y^{s}_{k+1}}^{2}]\leq A_{S}.
$$
The estimates \eqref{eq:separateresiduals} and \eqref{eq:combinedresiduals} are a simple consequence of this bound. 
\end{proof}
Under Assumption~\ref{ass:ACcondition}, the bounds of Lemma~\ref{lem:bounded_Bregman} become uniform in time, and Doob's martingale convergence theorem yields almost surely bounded sample paths.
\begin{proposition}\label{prop:asymptoticenergy}
Additionally to the Assumptions made in Lemma \ref{lem:bounded_Bregman}, let Assumption \ref{ass:ACcondition} hold. Let $s_0$ be as in
that Assumption for $p=p^*$. Then $A_\infty\eqdef\sup_{S\geq1}A_S<\infty$.
Consequently, the bounds of Lemma~\ref{lem:bounded_Bregman} hold uniformly in time: for all $s\geq0$, $\Ex[\scrE^s(x^*)]\leq A_\infty$ and \eqref{eq:boundy} holds with $A_S$ replaced by $A_\infty$, and $\sum_{s=0}^\infty\Ex[R_s]\leq A_\infty$. Moreover, the sequences $x_k^s$, $y_{k+1}^s$, $w^s$, and
$\bar w^s$ have almost-surely bounded sample paths. 
\end{proposition}
\begin{proof}{Proof:}
\emph{Uniform bounds.} Once $S\geq s_0$, $A_S$ grows only through $\sum_{s=s_0}^{S-1}\eps_s$. Hence
\[
A_\infty=2\tilde{A}_{s_0}+\sum_{s=s_0}^{\infty}\eps_s < \infty
\]
by Assumption~\ref{ass:ACcondition}. As $A_S\leq A_\infty$ for all $S$, the bounds of Lemma~\ref{lem:bounded_Bregman} hold with $A_\infty$ in place of $A_S$, for all times.

\emph{Bounded sample paths.} For $s\geq s_0$ the process
\[
Q_s\eqdef\scrE^s(x^*)+\sum_{t=s_0}^{s-1}R_t+\sum_{t=s}^{\infty}\eps_t,
\]
is a nonnegative supermartingale by \eqref{eq:onestep_AC}. We have by Assumption \ref{ass:ACcondition}, $ \Ex[Q_s] \leq 3A_\infty <\infty$ . By Doob's supermartingale conergence theorem it converges almost surely, so it is almost surely bounded. Therefore, also $\scrE^s(x^*)$ and $R_{s-1}$ are almost surely bounded. Finally, since
\[
\sum_{j=1}^K\|x^{s-1}_j-x^*\|^2\le\frac{2\,\scrE^s(x^*)}{1-\alpha},\qquad
D(x^*,\bar w^s)\le\frac{\scrE^s(x^*)}{(1-\alpha)K},\qquad
\|y^s_{k+1}-w^s\|^2\le\frac{R_s}{(1-\alpha)c},
\]
all iterates have almost surely bounded sample paths.
\end{proof}

\subsection{The main theorem} 
For the optimality estimate, we use the following comparison condition.
\vspace{-0.3cm}
\begin{assumption}\label{ass:BregComparison}
Given $x^*\in \scrS_1$ and a nonempty compact comparator set
$\scrC_1\subseteq \scrS_2\cap\dom(g_1)$, there exist finite
constants $\eta_0,\eta_1\ge0$ such that
\begin{equation}\tag{BD}\label{eq:BD}
 \sup_{x\in \scrC_1}D(x,z)\le\eta_0+\eta_1D(x^*,z)\qquad\forall z\in\dom(\partial d).
\end{equation}
\end{assumption}
Many relevant distance generating kernels enjoy this property. We collect further details on this Assumption in Appendix \ref{app:facts}. 

\begin{theorem}
\label{thm:gaps}
Let Assumptions \ref{ass:standing}, \ref{ass:CQ}, \ref{ass:Oracle_Bregman} and \ref{ass:BregmanCompatible} hold. Let $0<\alpha<1$, $K\ge1$,
$0<\gamma<1/\sqrt2$, and let $(\tau_s)_{s\geq 0}$ and $(\beta_s)_{s\geq 0}$ be positive
deterministic sequences, with $(\beta_s)_{s\geq 0}$ non-increasing and $\tau_s^2L_s^2\le(1-\alpha)\gamma^2.$
Let $\scrU_1\subseteq\dom(g_1)$ and $\scrU_2\subseteq\scrX_g$ be compact, with $\scrU_1\cap\scrS_1\ne \emptyset$ and $\scrU_2\cap \scrS_2\ne\varnothing$. Let
$x^*\in\scrU_1\cap\scrS_1$ with an associated multiplier $p^*$, and let $s_0\in\N_0$ be such that $h_{x^*,p^*}(\beta_s) <\infty$ for all $s\geq s_0$.
Set $\scrC_1\eqdef\scrU_1\cap \scrS_2$, and suppose
 $D_{\scrC_{1}}(x^{0})^{2}\eqdef\sup_{x\in\scrC_1}D(x,x_0)<\infty, 
 D_{\scrU_{2}}(x^{0})^{2}\eqdef \sup_{x\in \scrU_2}D(x,x_0)<\infty$,
\begin{eqnarray}
  \theta_{\scrU_{2}}(x^{*})&\eqdef& \max\left\{0,\sup_{x\in \scrU_2}
 \bigl[g_1(x)-g_1(x^*)+\langle \opF_1(x),x-x^*\rangle\bigr]\right\}<\infty, \\
  B_{\scrU_{2}}&\eqdef&\sup_{x\in\scrU_2}\|\opF_1(x)-\opF_{1}(x^{*})-p^{*}\|_*<\infty.
\end{eqnarray}
Assume \eqref{eq:BD} holds on $\scrC_{1}$. Let $A_S$ be as in
Lemma~\ref{lem:bounded_Bregman}, and define 
\begin{eqnarray}
 &a_K\eqdef\alpha+(1-\alpha)K,\; c\eqdef\tfrac12-\gamma^2,C_{\scrU_2,S}\eqdef\theta_{\scrU_{2}}(x^{*})+B_{\scrU_{2}}\Big(\sqrt2+\frac1{\sqrt c}\Big)\sqrt{\frac{A_S}{(1-\alpha)K}}\label{eq:C2},\\
& \lambda\eqdef\frac{4\gamma^2}{1-2\gamma^2},\; T_S\eqdef\sum_{s=0}^{S-1}\tau_s,\;
 \hat x^S\eqdef\frac1{KT_S}\sum_{s=0}^{S-1}\tau_s\sum_{k=0}^{K-1}y_{k+1}^s.
\end{eqnarray}
For every integer $S\geq 1$,
\begin{eqnarray}
 &0\le\Ex[\Theta_{\mathrm{Feas}}(\hat x ^S\mid \scrU_2)]
 \le W_{\rm Feas}\eqdef
 \frac{(a_K+1)D_{\scrU_{2}}(x^{0})^{2}+\lambda A_{S}}{KT_S}+\frac{C_{\scrU_2,S}\sum_{s=0}^{S-1}\beta_s\tau_s}{T_S},
 \label{eq:feasbound}\\
& -\|p^*\|_*\Ex[\dist(\hat x^S,\scrS_2)]
 \le\Ex[\Theta_{\mathrm{Opt}}(\hat x^S\mid\scrC_1)]
 \le W_{\rm Opt}\eqdef 
 \frac{a_K\eta_0+ D_{\scrC_{1}}(x^{0})^{2}+(\eta_1+\lambda)A_S}{\beta_SKT_S}.
 \label{eq:optbound}
\end{eqnarray}
If $\scrS_2$ is $(\kappa,\rho)$-weakly sharp, then
\begin{eqnarray}
& \Ex[\dist(\hat x^S,\scrS_2)]
 \leq\left(\frac\rho\kappa W_{\rm Feas}\right)^{1/\rho},
 \label{eq:distancebound}\\
 &-\|p^*\|_*\left(\frac\rho\kappa W_{\rm Feas}\right)^{1/\rho}
 \le\Ex[\Theta_{\mathrm{Opt}}(\hat x^S\mid \scrC_1)]
 \le W_{\rm Opt},\label{eq:twosided}\\
 &\Ex\left[\left|\Theta_{\mathrm{Opt}}(\hat x^S\mid \scrC_1)\right|\right]
 \le W_{\rm Opt}
      +2\|p^*\|_*\left(\frac\rho\kappa W_{\rm Feas}\right)^{1/\rho}.
 \label{eq:absolute}
\end{eqnarray}
\end{theorem}
\begin{proof}{Proof.}
We organize the proof in several steps. 

{\paragraph{Step 1: Martingale estimates.}
{In this step we make two technical estimates for the total error due to the variance of the stochastic estimator $\opA^{s}_{k+1}$. These estimates will later be used to establish the part of the convergence rates that follow from $M_1$ in \eqref{eq:togetherbound_1}. }
Set $X^s_k\eqdef\opV_s^{\xi_k^s}(y_{k+1}^s)-\opV^{\xi_k^s}_s(w^s)$ and $Z^{s}_{k+1}\eqdef \tau_{s}(\opA^{s}_{k+1}-\opV_{s}(y^{s}_{k+1}))$. By \eqref{eq:A-Breg} and Assumption~\ref{ass:Oracle_Bregman}, $$\opA^{s}_{k+1}-\opV_{s}(y^{s}_{k+1})=X^s_k-(\opV_s(y^s_{k+1})-\opV_s(w^s))=X^s_k-\Ex[X^s_k\mid\scrH_{s,k}],$$ so $(Z^s_{k+1})$ is a martingale difference sequence with respect to the filtration $\scrH_{s,k}$. For a general norm the conditional Jensen inequality gives 
\[
 \Ex[\|X-\Ex[X\mid\mathcal H]\|_*^2\mid\mathcal H]
 \leq2\Ex[\|X\|_*^2\mid\mathcal H] +2\|\Ex[X\mid\mathcal H]\|_*^2\leq 4\Ex[\|X\|_*^2\mid\mathcal H].
\]
Consequently, applying this with $X=X^s_k$, $\mathcal H=\scrH_{s,k}$, Assumption~\ref{ass:Oracle_Bregman}, {and the stepsize assumption $\tau_s^2L_s^2\le(1-\alpha)\gamma^2$, we get}
\begin{eqnarray*}
         \Ex\left[\norm{Z_{k+1}^s}^{2}_{*}\right] & =&  \tau_s^2 \Ex\left[\norm{(\opV_s^{\xi_k^s}(y_{k+1}^s)-\opV^{\xi_k^s}_s(w^s)) - (\opV_s(y_{k+1}^s)- \opV_s(w^s))}^{2}_{*}\right]\\
         &\leq & 4\tau_s^2\Ex\left[\norm{\opV_s^{\xi_k^s}(y_{k+1}^s)-\opV^{\xi_k^s}_s(w^s)}^{2}_{*}\right]\leq 4\tau_s^2 L_s^2  \Ex \left[\norm{y_{k+1}^s-w^s}^2\right]\\
         &\leq& 4(1-\alpha)\gamma^2  \Ex \left[\norm{y_{k+1}^s-w^s}^2\right].
\end{eqnarray*}
Together with \eqref{eq:separateresiduals}, this yields
\begin{equation}\label{eq:Zsum}
\frac12\sum_{s=0}^{S-1}\sum_{k=0}^{K-1}\Ex\left[\norm{Z_{k+1}^s}^{2}_{*}\right]\le\frac{2\gamma^2 A_S}{c}\equiv\lambda A_S.
\end{equation}
Since $\tau_sM_1(x,s,k)=\inner{Z^s_{k+1},x}-\inner{Z^s_{k+1},y^s_{k+1}}$ and $y^s_{k+1}$ is $\scrH_{s,k}$-measurable with finite second moment (Lemma~\ref{lem:bounded_Bregman}), the martingale difference property
$\Ex[Z^s_{k+1}\mid\scrH_{s,k}]=0$ gives
$\Ex\inner{Z^s_{k+1},y^s_{k+1}}=0$. Applying Lemma~\ref{lem:nemirovski_Bregman} with the filtration $\scrH_{s,k}$ and the process $Z^s_{k+1}$, we obtain
\begin{align}
    \Ex \left[\sup_{x \in \scrU_2}\sum_{s=0}^{S-1}\sum_{k=0}^{K-1} \tau_s  M_1(x,s,k)\right] &= \Ex\left[ \sup_{x \in \scrU_2}\sum_{s=0}^{S-1}\sum_{k=0}^{K-1} \inner{Z^s_{k+1},x}\right] \notag\\
    &\leq D_{\scrU_2}(x^{0})^2+ \frac{1}{2}\sum_{s=0}^{S-1}\sum_{k=0}^{K-1}\Ex[\norm{Z_{k+1}^{s}}^{2}_{*}] \leq D_{\scrU_2}(x^{0})^2+\lambda A_{S}. \label{eq:bound_ExpectedSumM1}
\end{align}
Similarly, applying Lemma~\ref{lem:nemirovski_Bregman} to the process $\beta_{S-1}Z^s_{k+1}/\beta_s$, which is again a martingale difference sequence since $(\beta_s)_{s\geq0}$ is deterministic, and dividing by $\beta_{S-1}$, we obtain
\begin{align}
    \Ex\left[\sup_{x \in \scrC_1}\sum_{s=0}^{S-1}\sum_{k=0}^{K-1} \frac{\tau_s}{\beta_s}  M_1(x,s,k)\right] &\leq \frac{D_{\scrC_{1}}(x^{0})^2}{\beta_{S-1}}+\frac{\beta_{S-1}}{2}\sum_{s=0}^{S-1}\sum_{k=0}^{K-1} \frac{\Ex\norm{Z^s_{k+1}}_*^2}{\beta_s^2} \leq \frac{D_{\scrC_{1}}(x^{0})^2+\lambda A_{S}}{\beta_{S}},\label{eq:bound_ExpectedSumM1scaled}
\end{align}
where we used $\beta_S\le\beta_{S-1}\le\beta_s$ for $s\le S-1$ and \eqref{eq:Zsum}.}

{\paragraph{Step 2: Bounding the feasibility gap}
Combining \eqref{eq:togetherbound_1} and \eqref{eq:psi_H}, we obtain, for any $x\in\scrX_g$,
\begin{equation}
\label{eq:Bregman_rates_proof_1}
   \begin{aligned}
      -\beta_{s}\tau_s \sum_{k=0}^{K-1} H^{(\opF_{1},g_{1})}(x,y^{s}_{k+1})-&\tau_s \sum_{k=0}^{K-1}H^{(\opF_{2},g_{2})}(x,y^{s}_{k+1}) 
      \leq\scrE^{s}(x)-\scrE^{s+1}(x)\\
      &+\sum_{k=0}^{K-1} \tau_s M_1(x,s,k) + \sum_{k=0}^{K-1}M_2(s,k). 
  \end{aligned}
\end{equation}
Since $p^*$ is a multiplier associated with $x^*$, the subgradient inequality
gives $g_1(y^s_{k+1})\ge g_1(x^*)-\inner{\opF_1(x^*)+p^*,y^s_{k+1}-x^*}$.
Together with the monotonicity of $\opF_1$, i.e.\
$H^{(\opF_1,g_1)}(x,y^s_{k+1})\le-H^{(\opF_1,g_1)}(y^s_{k+1},x)$, we obtain for all $x\in\scrU_2$,
\begin{align}
H^{(\opF_{1},g_{1})}(x,y_{k+1}^s)
&\le\inner{\opF_{1}(x),x-x^{*}}+g_{1}(x)-g_{1}(x^{*})
+\inner{\opF_{1}(x^{*})-\opF_{1}(x)+p^{*},y_{k+1}^s-x^{*}}\nonumber\\
&\le\theta_{\scrU_{2}}(x^{*})+B_{\scrU_{2}}\norm{y_{k+1}^s-x^*}.\label{eq:bound_H1}
\end{align}
The monotonicity of $\opF_2$, i.e. $-H^{(\opF_{2},g_{2})}(x,y^{s}_{k+1})\geq H^{(\opF_{2},g_{2})}(y^{s}_{k+1},x)$, and \eqref{eq:bound_H1} allows us to continue from \eqref{eq:Bregman_rates_proof_1} with
\begin{equation}
\label{eq:Bregman_rates_proof_2}
\begin{split}
\tau_s \sum_{k=0}^{K-1}H^{(\opF_{2},g_{2})}(y^{s}_{k+1},x)
&\leq\scrE^{s}(x)-\scrE^{s+1}(x)\\
&+\sum_{k=0}^{K-1}\Big(\beta_{s}\tau_s\big(\theta_{\scrU_{2}}(x^{*})
+B_{\scrU_{2}}\norm{y_{k+1}^s-x^*}\big)+\tau_s M_1(x,s,k)+M_2(s,k)\Big).
\end{split}
\end{equation}
Summing over $s=0,\ldots,S-1$, dropping $-\scrE^S(x)\le0$, dividing by $KT_S$, and using the convexity of $g_{2}$, we arrive at 
\begin{equation}
\label{eq:Bregman_rates_proof_3}
\begin{split}
H^{(\opF_{2},g_{2})}(\hat{x}^S,x)
&\leq\frac{\scrE^{0}(x)}{K T_S}
+\frac{\sum_{s=0}^{S-1}\beta_s\tau_s \Big(\theta_{\scrU_{2}}(x^{*})
+B_{\scrU_{2}}\frac{1}{K}\sum_{k=0}^{K-1}\norm{y_{k+1}^s-x^*}\Big)}{T_S}\\
&+\frac{1}{K T_S}\sum_{s=0}^{S-1}\Big(\sum_{k=0}^{K-1} \tau_s M_1(x,s,k)
+\sum_{k=0}^{K-1}M_2(s,k)\Big).
\end{split}
\end{equation}
Taking the supremum over $x\in\scrU_{2}$ and then expectations, and using
$\scrE^0(x)=a_KD(x,x^0)$, \eqref{eq:boundy} together with \eqref{eq:C2},
$\Ex[M_2(s,k)]\le0$ by \eqref{eq:boundM2} and the tower property, and
\eqref{eq:bound_ExpectedSumM1}, we obtain the upper bound on $\Ex[\Theta_{\mathrm{Feas}}(\hat x ^S\mid \scrU_2)]$ in
\eqref{eq:feasbound}.

For the lower bound, fix $z\in\scrS_2\cap\scrU_2$. Since $z
\in \scrS_2$ and $\hat x^S\in\dom(g_2)$, we get $\Theta_{\rm Feas}(\hat x^S\vert\scrU_2)\ge H^{(\opF_2,g_2)}(\hat x^S,z)\ge0$.}
\paragraph{Step 3: Bounding the optimality gap}
For any realization, all the iterates belong to \(\dom(\partial d)\).
Using the definition \eqref{eq:E-Breg} of $\scrE^s(x)$  
and \eqref{eq:BD} gives, simultaneously for every \(x\in \scrC_1\),
\[
\scrE^s(x)
\le \alpha\bigl[\eta_0+\eta_1D(x^*,x_0^s)\bigr] +(1-\alpha)\sum_{j=1}^K
       \bigl[\eta_0+\eta_1 D(x^*,x_j^{s-1})\bigr]=\underbrace{\bigl[\alpha+(1-\alpha)K\bigr]}_{a_K}\eta_0
  +\eta_1\scrE^s(x^*).
\]
Taking the supremum over $\scrC_1$ and then expectations, we obtain, for every
$s=0,1,\ldots,S$,
\begin{equation}\label{eq:boundE}
\Ex\Big[\sup_{x\in\scrC_{1}}\scrE^{s}(x)\Big]\leq a_{K}\eta_{0}+\eta_{1}\Ex[\scrE^{s}(x^{*})]\leq a_{K}\eta_{0}+\eta_{1}A_{S},
\end{equation}
where the last inequality follows from Lemma~\ref{lem:bounded_Bregman}.
To estimate the optimality gap, we divide \eqref{eq:Bregman_rates_proof_1} by $\beta_s$ and take {$x\in\scrC_1\subseteq\scrS_2$. By monotonicity of $\opF_2$ and since $x$ solves the lower-level problem, $-H^{(\opF_{2},g_{2})}(x,y^{s}_{k+1})\ge H^{(\opF_{2},g_{2})}(y^{s}_{k+1},x)\geq0$} for any $k,s$. By monotonicity of $\opF_1$, we have $-H^{(\opF_{1},g_{1})}(x,y^{s}_{k+1}) \geq H^{(\opF_{1},g_{1})}(y^{s}_{k+1},x)$.  Thus, we get, for all $x\in\scrC_1$,
\begin{equation}
\label{eq:Bregman_rates_proof_5}
      \tau_s \sum_{k=0}^{K-1} H^{(\opF_{1},g_{1})}(y^{s}_{k+1},x)
      \leq\frac{1}{\beta_s}\scrE^{s}(x)-\frac{1}{\beta_s}\scrE^{s+1}(x)+\frac{\tau_s}{\beta_s}\sum_{k=0}^{K-1}  M_1(x,s,k) + \frac{1}{\beta_s}\sum_{k=0}^{K-1}M_2(s,k). 
\end{equation}
Summation by parts, $\scrE^S(x)\ge0$, and $\beta_s^{-1}-\beta_{s-1}^{-1}\ge0$ give
$$
 \sum_{s=0}^{S-1}\frac{\scrE^s(x)-\scrE^{s+1}(x)}{\beta_s}
 =\frac{\scrE^0(x)}{\beta_0}
    +\sum_{s=1}^{S-1}
         (\beta_s^{-1}-\beta_{s-1}^{-1})\scrE^s(x)
    -\frac{\scrE^S(x)}{\beta_{S-1}}\leq \frac{1}{\beta_{0}}
    \scrE^{0}(x)+\sum_{s=1}^{S-1}(\beta_s^{-1}-\beta_{s-1}^{-1})
    \scrE^s(x).
$$
Hence, summing \eqref{eq:Bregman_rates_proof_5} over $s=0,1,\ldots,S-1$, dividing by $KT_S$, and using the convexity of $g_{1}$, we obtain for any $x\in\scrC_1$
\[
H^{(\opF_{1},g_{1})}(\hat{x}^{S},x)\le\frac{1}{KT_S}\Big(\frac{\scrE^0(x)}{\beta_0}
+\sum_{s=1}^{S-1}(\beta_s^{-1}-\beta_{s-1}^{-1})\scrE^s(x)
+\sum_{s=0}^{S-1}\frac{1}{\beta_s}\sum_{k=0}^{K-1}\big(\tau_sM_1(x,s,k)+M_2(s,k)\big)\Big).
\]
Taking the supremum over $x\in\scrC_1$ and then expectations, using \eqref{eq:bound_ExpectedSumM1scaled}, {$\Ex[M_2(s,k)]\le0$ by \eqref{eq:boundM2},} together with \eqref{eq:boundE} and $\beta_{S-1}\geq \beta_{S}$ we obtain
the upper bound in \eqref{eq:optbound}.

For $y\in\dom(g_1)$, choose the nearest point $\bar y\in {\scrS_2}$ in the primal norm. For $x^{*}\in\scrS_{1}$, there exists a multiplier $p^{*}$ such that $-\opF_{1}(x^{*})-p^{*}\in\partial g_{1}(x^{*})$. The subgradient inequality gives 
$\inner{\opF_{1}(x^{*},y-x^{*}}+g_{1}(y)-g_{1}(x^{*})\geq \inner{-p^{*},y-x^{*}},$ and the definition of the orthogonal projection yields
\[
 H^{(\opF_{1},g_{1})}(y,x^*)\ge-\langle p^*,y-x^*\rangle
 \ge\langle p^*,\bar y-y\rangle
 \ge-\|p^*\|_*\dist(y,\scrS_2).
\]
Since $x^*\in \scrC_1$, {taking $y=\hat x^S\in\dom(g_1)$ gives $\Theta_{\rm Opt}(\hat x^S\vert\scrC_1)\ge H^{(\opF_1,g_1)}(\hat x^S,x^*)\ge-\|p^*\|_*\dist(\hat x^S,\scrS_2)$.} This proves the pointwise optimality lower bound
and, after taking expectations, the lower bound in \eqref{eq:optbound}.

Finally, eq. \eqref{eq:WS} gives $\Theta_{\rm Feas}(x\vert\scrU_{2}){\geq\Theta_{\rm Feas}(x\vert\scrU_2\cap\scrS_2)}\geq \frac{\kappa}{\rho}\dist(x,\scrS_{2})^{\rho}$ {for $x\in\dom(g_2)$}. Taking expectations and applying Jensen's inequality proves
\eqref{eq:distancebound} and \eqref{eq:twosided}.

To bound the expectation of the signless optimality gap $\abs{\Theta_{\rm Opt}}$, we observe that the previous pointwise lower bounds control their negative parts, and the upper bounds control their positive part{, in particular, $\Theta_{\rm Opt}(\hat x^S\vert\scrC_1)$ is integrable}. Since $\Ex[\abs{X}]=\Ex[X]+2\Ex[X^{-}]$ and
$\Theta_{\rm Opt}(\hat{x}^{S}\vert\scrC_{1})^{-}\leq\norm{p^{*}}_{\ast}\dist(\hat{x}^{S},\scrS_{2})$,
\eqref{eq:absolute} follows.
\end{proof}

\subsection{Complexity Statements}
We can now establish concrete rate statements from the upper bounds reported in Theorem \ref{thm:gaps}.

\begin{theorem}\label{thm:complexity} 
In the setting of Theorem~\ref{thm:gaps}, assume that $\scrS_2$ is
$(\kappa,\rho)$-weakly sharp with $\rho\geq1$, and let $\rho^*=\rho/(\rho-1)$,
with the convention $1/\rho^*=0$ if $\rho=1$. Let $K\geq2$ and choose
\[
1-\alpha=\frac1K,\quad \gamma=\frac12,\quad \tau_s=\frac{1}{2L_0\sqrt K},\quad
\beta_s=\frac{1}{K^{\delta/2}(s+1)^{\delta}},\quad
\delta=\max\Big\{\frac12,\frac1{\rho^*}\Big\}.
\]
Then, for every $S\geq1$,
\begin{equation}
   W_{\rm Feas} \leq \frac{c_1(S)}{S\sqrt{K}} + \frac{c_2(S)}{S^\delta K^{\delta/2}},\quad W_{\rm Opt} \leq \frac{c_3(S)}{S^{1-\delta}K^{(1-\delta)/2}},
\end{equation}
where, for $i\in\{1,2,3\}$, $c_i(S)\eqdef c_i$ if $\rho\in[1,2)$ and $c_i(S)\eqdef(1+\ln S)\,c_i$ if $\rho\geq2$, with constants $c_1,c_2,c_3$ independent of $S$ and $K$.
\end{theorem}

\begin{proof}{Proof:}
Recall the following integration bound 
      \begin{equation}
\sum_{s=0}^{S-1}\frac1{(s+1)^{q}}\leq 
\begin{cases}
 \frac{q}{q-1}, & \text{if } q> 1,\\
1+\ln S, & \text{if } q= 1,\\
\frac{S^{1-q}}{1-q}, & \text{if } 0 \leq q< 1.
\end{cases} \label{eq:rates_simplified_proof_6}
\end{equation}
Under the specific choice of our parameters specified in the text of the Theorem, we can bound the quantities appearing in Theorem \ref{thm:gaps} as $a_K\le2,\ c=\tfrac14,\ \lambda=2,\ C_{\scrU_2,S}\le\theta_{\scrU_2}(x^*)+4B_{\scrU_2}\sqrt{A_S},\dfrac1{KT_S}=\dfrac{2L_0}{S\sqrt K}$, and 
$$
\dfrac1{T_S}\sum_{s=0}^{S-1}\beta_s\tau_s\le\dfrac1{(1-\delta)K^{\delta/2}S^\delta},\quad\dfrac1{\beta_SKT_S}\le\dfrac{4L_0}{K^{(1-\delta)/2}S^{1-\delta}}.
$$
Plugging this into the bound from theorem \ref{thm:gaps}, we have
$$
   W_{\rm Feas}\le\frac{2L_0(3D_{U_2}^2+2A_S)}{S\sqrt K}+\frac{\theta_{U_2}+4B_{U_2}\sqrt{A_S}}{(1-\delta)K^{\delta/2}S^\delta},\quad W_{\rm Opt}\le\frac{4L_0\big(2\eta_0+D_{C_1}^2+(\eta_1+2)A_S\big)}{K^{(1-\delta)/2}S^{1-\delta}}.
$$
We now show that there is a constant $\bar A$, independent of $S$ and $K$, such that $A_S\leq\bar A$ for all $S\in\mathbb{N}$ if $\rho\in[1,2)$, and $A_S\leq(1+\ln S)\,\bar A$ if $\rho\geq2$.

\textbf{Case $ \rho>1$:} Take $ s_0 = 0$. From Remark \ref{rem:Tikhonov} we deduce the bound $h_{x^*,p^*}(\beta_s)\leq \frac{\kappa^{1-\rho^*}}{\rho^*}\beta_s^{\rho^*}\norm{p^*}^{\rho^*}_* $. By definition, we have $\delta\rho^{*}=\max\{1,\rho^{*}/2\}$. Hence, since $K\tau_s=\frac{\sqrt{K}}{2L_0}$ and $\beta_s = \frac{1}{K^{\delta/2}(s+1)^{\delta}}$,
$$
   A_S \leq 2D(x^*,x^0) + \frac{\sqrt{K}\,\kappa^{1-\rho^*}}{2L_0\rho^*}\norm{p^*}^{\rho^*}_* \sum_{s=0}^{S-1}\beta_s^{\rho^*},\text{ with } \sum_{s=0}^{S-1}\beta_s^{\rho^*} \leq \begin{cases} K^{-\delta\rho^*/2}
      \frac{\delta\rho^*}{\delta \rho^\ast -1},\quad & \delta \rho^* > 1,\rho \in (1,2)\\
      K^{-\delta\rho^*/2}(1 + \ln S),\quad   &\delta \rho^* = 1, \rho \geq 2.
   \end{cases}
$$
Since $\delta\rho^*\geq1$ and $K\geq1$, $\sqrt{K}\,K^{-\delta\rho^*/2}=K^{(1-\delta\rho^*)/2}\leq1$. Hence $A_S\leq\bar A$ if $\rho\in(1,2)$ and $A_S\leq(1+\ln S)\,\bar A$ if $\rho\geq2$, where
\[
\bar A\eqdef2D(x^*,x^0)+\frac{\kappa^{1-\rho^*}\norm{p^*}^{\rho^*}_*}{2L_0\rho^*}\cdot\begin{cases}\frac{\delta\rho^*}{\delta\rho^*-1}, & \rho\in(1,2),\\ 1, & \rho\geq2.\end{cases}
\]

\textbf{Case $ \rho =1$:} Here $\delta=\tfrac12$, so $\beta_s=\frac{1}{K^{1/4}\sqrt{s+1}}$. Let
$s_0\eqdef\min\{s\in\N_0:\beta_s\norm{p^*}_*\leq\kappa\}$. Since $\beta_s\norm{p^*}_*\leq\kappa$ if and only if $s+1\geq\frac{\norm{p^*}_*^2}{\kappa^2\sqrt{K}}$, we have $s_0\leq\frac{\norm{p^*}_*^2}{\kappa^2\sqrt{K}}$. As $\beta_s$ is decreasing in $s$, Remark \ref{rem:Tikhonov} gives $h_{x^*,p^*}(\beta_s)=0$, i.e.\ $\varepsilon_s=0$, for all $s\geq s_0$. With $(1-\alpha)K=1$ and $c=\tfrac14$, Lemma \ref{lem:Exp-E-Breg} implies
$\chi_s=\frac{\norm{p^*}_*K^{1/4}}{2L_0\sqrt{s+1}},\; e_s=\frac12\big(\chi_s+4\chi_s^2\big).$ By \eqref{eq:rates_simplified_proof_6} with $q=\tfrac12$ and the bound on $s_0$,
\[
\sum_{s<s_0}\chi_s\leq\frac{\norm{p^*}_*K^{1/4}}{L_0}\sqrt{s_0}\leq\frac{\norm{p^*}_*^2}{\kappa L_0}\eqdef\bar\chi,
\quad
\sum_{s<s_0}\chi_s^2\leq\Big(\sum_{s<s_0}\chi_s\Big)^2\leq\bar\chi^2 .
\]
Since $\varepsilon_s=0$ for $s\geq s_0$, $\tilde A_S$ is nondecreasing in $S$, and $\scrE^0(x^*)=a_KD(x^*,x^0)\leq2D(x^*,x^0)$, the quantity $A_S$ from Lemma \ref{lem:bounded_Bregman} satisfies, for all $S\geq1$ and $K\geq2$,
\[
A_S=2\tilde A_{\min(S,s_0)}\leq2\tilde A_{s_0}\leq2e^{\bar\chi}\Big(2D(x^*,x^0)+\frac{\bar\chi}{2}+2\bar\chi^2\Big)\eqdef\bar A .
\]
In particular, $\bar A$ is independent of $S$ and $K$.\\
We observe that in each case, with the respective $\bar A$, set
$$
   c_1 \eqdef 2L_0\big(3D_{\scrU_2}(x^0)^2 + 2\bar A\big),\; c_2 \eqdef \frac{\theta_{\scrU_2}(x^*) + 4B_{\scrU_2}\sqrt{\bar A}}{1-\delta},\; c_3 \eqdef4L_0\big(2\eta_0 + D_{\scrC_1}(x^0)^2 + (\eta_1+2)\bar A\big).
$$
These constants are independent of $S$ and $K$. If $\rho\in[1,2)$, then $A_S\leq\bar A$, so they give the claim with $c_i(S)=c_i$. If $\rho\geq2$, then $A_S\leq(1+\ln S)\,\bar A$ and they give the claim with $c_i(S)=(1+\ln S)\,c_i$.
\end{proof}
Imposing the Attouch-Czarnecki condition (Assumption~\ref{ass:ACcondition}) yields a cleaner complexity statements, in which also the choice of algorithmic parameters is much simplified.
\begin{corollary}\label{cor:ACrates}
In the setting of Theorem~\ref{thm:gaps}, choose $K$, $\alpha$, $\gamma$, $\tau_s$ and $\beta_s$ as in Theorem~\ref{thm:complexity}, but with an arbitrary $\delta\in(0,1)$, and suppose that Assumption~\ref{ass:ACcondition} holds for these parameters. Then, for every $S\geq1$,
\[
W_{\rm Feas}\le\frac{c_1}{S\sqrt K}+\frac{c_2}{S^\delta K^{\delta/2}},\qquad
W_{\rm Opt}\le\frac{c_3}{S^{1-\delta}K^{(1-\delta)/2}},
\]
with $c_1=2L_0\big(3D_{\scrU_2}(x^0)^2+2A_\infty\big)$, $c_2=\frac{\theta_{\scrU_2}(x^*)+4B_{\scrU_2}\sqrt{A_\infty}}{1-\delta}$ and $c_3=4L_0\big(2\eta_0+D_{\scrC_1}(x^0)^2+(\eta_1+2)A_\infty\big)$, which do not depend on $S$.
\end{corollary}
\begin{proof}{Proof}
The first part of the proof of Theorem~\ref{thm:complexity}, which bounds $W_{\rm Feas}$ and $W_{\rm Opt}$ in terms of $A_S$, uses neither weak sharpness nor a specific $\delta\in(0,1)$. Inserting $A_S\le A_\infty$ from Proposition~\ref{prop:asymptoticenergy} gives the claim.
\end{proof}

\begin{corollary}\label{cor:samplecomplexity}
In the setting of Theorem \ref{thm:complexity}, we obtain the following oracle complexity for Algorithm \HMPVR:
\begin{table}[H]
\centering
\renewcommand{\arraystretch}{1.4}
\begin{tabular}{|c|c|c|c|}
\hline
$\rho$ & $\rho^*$ & $\delta$  & oracle complexity \\
\hline
$[1,2)$ & $(2,\infty]$ & $\frac12$ 
  & $O\big(\abs{\scrA}+\sqrt{\abs{\scrA}}\,\varepsilon^{-2}\big)$ \\
\hline
$[2,\infty)$ & $(1,2]$ & $\frac{1}{\rho^*}$
  & $O\big(\abs{\scrA}+\sqrt{\abs{\scrA}}\,\varepsilon^{-\rho}\ln^{\rho}(1/\varepsilon)\big)$ \\
\hline
\end{tabular}
\label{tab:complexity}
\end{table}
\end{corollary}
\begin{proof}{Proof: } We treat the cases $\rho\in[1,2)$ and $\rho\geq2$ separately.\\
\textbf{Case $\rho\in[1,2)$.} Here $c_i(S)=c_i$ does not depend on $S$. Since $\frac{1}{S\sqrt{K}}\leq\frac{1}{S^\delta K^{\delta/2}}$, Theorem~\ref{thm:complexity} gives
\begin{equation}\label{eq:gapepsilon}
W_{\rm Feas}\leq\varepsilon\ \text{if}\ S\geq\frac{1}{\sqrt{K}}\left(\frac{c_1+c_2}{\varepsilon}\right)^{1/\delta},\text{ and }W_{\rm Opt}\leq\varepsilon\ \text{if}\ S\geq\frac{1}{\sqrt{K}}\left(\frac{c_3}{\varepsilon}\right)^{1/(1-\delta)}.
\end{equation}
Hence both bounds hold for $S=S_\varepsilon\eqdef\lceil m_\varepsilon/\sqrt{K}\rceil$, where
$m_\varepsilon\eqdef\max\left\{\left(\frac{c_1+c_2}{\varepsilon}\right)^{1/\delta},\left(\frac{c_3}{\varepsilon}\right)^{1/(1-\delta)}\right\}.$\\
\textbf{Case $\rho\geq2$.} Here $c_i(S)=(1+\ln S)\,c_i$. Since $K\geq1$, we have $\ln S\leq\ln(S\sqrt{K})$. Together with $\frac{1}{S\sqrt{K}} \leq \frac{1}{S^{\delta}K^{\delta/2}}$, Theorem~\ref{thm:complexity} gives
\[
W_{\rm Feas}\leq\frac{(c_1+c_2)\big(1+\ln(S\sqrt{K})\big)}{(S\sqrt{K})^{\delta}},\qquad
W_{\rm Opt}\leq\frac{c_3\big(1+\ln(S\sqrt{K})\big)}{(S\sqrt{K})^{1-\delta}}.
\]
For $S\sqrt{K}$ of order $C\big(\varepsilon^{-1}\ln(1/\varepsilon)\big)^{1/(1-\delta)}$ we have $\ln(S\sqrt{K})=O(\ln(1/\varepsilon))$, so the bound on $W_{\rm Opt}$ is at most $\varepsilon$ once the constant $C$ is large enough, and it only decreases for larger $S$. The bound on $W_{\rm Feas}$ needs only the smaller exponent $1/\delta\leq1/(1-\delta)$, since $\delta\geq\frac12$. Hence, for small $\varepsilon$, both bounds hold for $S=S_\varepsilon\eqdef\lceil m_\varepsilon/\sqrt{K}\rceil$ with
$m_\varepsilon\eqdef C\left(\frac{\ln(1/\varepsilon)}{\varepsilon}\right)^{1/(1-\delta)},$ where $C$ depends only on $c_1,c_2,c_3$ and $\delta$.

In both cases, each outer iteration $ s$ costs $ \abs{\mathcal{A}} + 2K$ evaluations of one summand $ V^\ca$.
Then the number of oracle calls is
\begin{equation}\label{eq:numoracles}
   \begin{aligned}
           N(\varepsilon) = (\abs{\mathcal{A}} + 2K)S_{\varepsilon} \leq (\abs{\mathcal{A}} + 2K) + \frac{\abs{\mathcal{A}} + 2K}{\sqrt{K}}m_{\varepsilon}
   \end{aligned}
\end{equation}

The factor $ \frac{\abs{\mathcal{A}} + 2K}{\sqrt{K}}$ is minimized at $ K = \abs{\mathcal{A}}/2$, so the optimal epoch length is $ K = \abs{\mathcal{A}}/2$. We plug in $ K=\abs{\mathcal{A}}/2 $ in \eqref{eq:numoracles} to get simultaneous complexity results for $ W_{\rm Feas}$ and $ W_{\rm Opt}$.
\end{proof}

\section{Numerical Tests}
\label{sec:numerics} 
%

We illustrate the behavior of algorithm \HMPVR on several instances of an equilibrium selection problem. The lower level problem is the simplex constrained min-max problem 
\begin{equation}\label{eq:LLnumerics} 
\min_{x_{1}\in\Delta_{n}}\max_{x_{2}\in\Delta_{m}}\inner{x_{1},Mx_{2}},\quad M\in\R^{n\times m}.
\end{equation} 
In terms of variational inequalities, we can express the set of saddle-points as $\scrS_{2}=\zer(\opF_{2}+\partial g_{2})$, where $\opF_{2}:\scrX\eqdef \R^{n}\times\R^{m}\to\R^{n}\times\R^{m}$ is given by $\opF_{2}(x_{1},x_{2})\eqdef [M x_{2},-M^{\top}x_{1}]$, and $g_{2}\eqdef \indicator_{\Delta_{n}}+\indicator_{\Delta_{m}}$. We denote $x=(x_{1},x_{2})$ for a generic point in the product set $\scrX$. For $x=(x_{1},x_{2})\in\scrX$, we write $x_{1}^{(i)},i\in\{1,\ldots,n\}\eqdef n$ and $x_{2}^{(j)},j\in\{1,\ldots,m\}\eqdef[m]$. The canonical standard basis of $\R^{n}$ is denoted as $(e_{1},\ldots,e_{n})$. For the matrix $M=(M_{ij})_{i\in[n],j\in[m]}$, we let $M^{j}$ denote the $j$-th column, and $M_{i}$ the $i$-th row of $M$.  

The upper level problem is designed to select among the set of saddle points a targeted equilibrium point. The selection function we consider is 
\begin{equation}\label{eq:ULnumerics}
\min_{x\in\scrS_{2}} \{f_{1}(x)+g_{1}(x)\}\equiv  \{\frac{1}{2}\norm{x}^{2}_{L^{2}(\scrX)}+\lambda\norm{x-q}_{L^{1}(\scrX)}\}.
\end{equation}
Hence, $\opF_{1}(x)\eqdef \nabla f_{1}(x)=x$, and $g_{1}(x)\eqdef \lambda\norm{x-q}_{L^{1}(\scrX)}$. Examples 1 and 2 are based on \cite{nemirovski2009robust}. More background information on the computation of the equilibrium sets, and the numerical implementation can be found in Appendix \ref{app:numerics}.\\
\textbf{Example 1}: $m = n+1$ and $M_{ij}=\frac{i+j-1}{2n-1}$ for $1\le i,j\le n$, augmented by the duplicated column $M^{n+1}=M^{n}$. We take the reference point $q = (e_1, \theta e_n + (1-\theta) e_{n+1})$ with $\theta = \tfrac{1}{3}$ and the weight $\lambda =0.1$. Thus, the equilibria are given by $\scrS_2=\{e_1\}\times \operatorname{conv}(e_n,e_{n+1})$, and
the selector singles out $\scrS_1=\{(e_1, t^\ast e_n + (1-t^\ast)e_{n+1})\}$, with $t^\ast = \tfrac{1}{2}+\operatorname{clip}_{[-\lambda,\lambda]}(\theta -\tfrac{1}{2})$. For our particular choice of $q$ and $\lambda$ this gives $t^\ast = 0.4$.\\
\textbf{Example 2:}
$m=n$,
$M_{ij}=\frac{\abs{i-j}+1}{2n-1}$, $q=\left(\tfrac{1}{2}(e_1 + e_n), \tfrac{1}{2}(e_1 + e_n)\right)$, and $\lambda = 0.1$. The equilibrium set is $\scrS_2=\{(x_{1},\frac12 e_1+\frac12 e_n):x_{1}\in \Delta_n,\sum_{i=1}^n i\,x_{1}^{(i)}=\frac{n+1}{2}\}$, and the selector singles
out $\scrS_1=\{(\frac{1-4\lambda}{n} \1 + 2 \lambda (e_1 + e_n),\frac12 e_1+\frac12 e_n)\}$, where $\1=\sum_{i=1}^{n}e_{i}$.\\
\textbf{Example 3}: Let $\tilde M\in\R^{n\times n}$ have i.i.d.\ $\Uniform[0,1]$ entries and let $(\tilde x_1, \tilde x_2)$ be the (generically, \cite{bohnenblust1950solutions}) unique solution of \eqref{eq:LLnumerics} with $M=\tilde M$. After reordering the columns so that $c\eqdef\tilde x_{2}^{(n)}=\max_j\tilde x_{2}^{(j)}$, we duplicate the
last column and define $M\eqdef [\tilde M,\,\tilde M^n]\in\R^{n\times(n+1)}$. As in Example 1, $m=n+1$. Denote $\tilde x_2^- \eqdef (\tilde x_2^{(1)},...,\tilde x_2^{(n-1)},0,0) \in \R^{n+1}$ and set $q = (q_1,q_2) = (\tilde x_1, \tilde x_2^- + \theta ce_n + (1-\theta)ce_{n+1})$ and $\theta = \tfrac{1}{3},\ \lambda = 0.1$. In the example we have $c \approx 0.0136$. The equilibrium set is
$\scrS_2=\{\tilde x_{1}\}\times\operatorname{conv}(\tilde x_{2}^-+ce_n,\ \tilde x_{2}^-+ce_{n+1})$. The selector singles out
$\scrS_1=\{(\tilde x_{1},\ \tilde x_{2}^-+ c(t^\ast e_n+(1-t^\ast)e_{n+1}))\}$ with $t^\ast = \tfrac{1}{2} + \operatorname{clip}_{[-\lambda/c, \lambda/c]}(\theta - \tfrac{1}{2})$. Here $\lambda/c \approx 7.4 \geq |\theta - \tfrac{1}{2}|$ and $t^\ast = \theta$, so the reference itself is selected.\\
\textbf{Example 4}: $m=n+1$ and we construct $M$ with a parameter $\mu>0$ such that $\scrS_2$ is $(\mu/\sqrt{2},1)$-weak sharp. The first row
satisfies $M_{1,n}=M_{1,n+1}=0$ and $M_{1,j}=-(\mu+s_{j})$ for $j\le n-1$, the
last two columns satisfy $M_{i,n}=M_{i,n+1}=\mu+r_{i}$ for $i\ge 2$ with
$s_{j},r_{i}\sim\Uniform[0,1]$ i.i.d., and the remaining entries are i.i.d.\
$\Uniform[-1,1]$. We choose $q, \theta$ and $\lambda$ as in Example 1 and $\mu = 1$. The game has $\scrS_{2}=\{e_{1}\}\times \operatorname{conv}(e_{n},e_{n+1})$, and the selector singles out the same point as in Example 1,
$\scrS_1=\{(e_1, t^\ast e_n + (1-t^\ast)e_{n+1})\}$, with $t^\ast = \tfrac{1}{2}+\operatorname{clip}_{[-\lambda,\lambda]}(\theta -\tfrac{1}{2})$.
\begin{remark}
In all four examples the solution of the hierarchical problem \eqref{eq:P} is known, which facilitates the evaluation of the optimality gap. Each evaluation of the full operator $\beta\opF_1 + \opF_2$ costs $O(nm)$ and each evaluation of one sample $\beta\opF_1^\xi + \opF_2^\xi$ costs $O(n + m)$. 
\end{remark}
\subsection{Experiment Setup and Results}
\begin{figure}[htbp]
\begin{minipage}{0.49\linewidth}\centering\includegraphics[width=\linewidth]{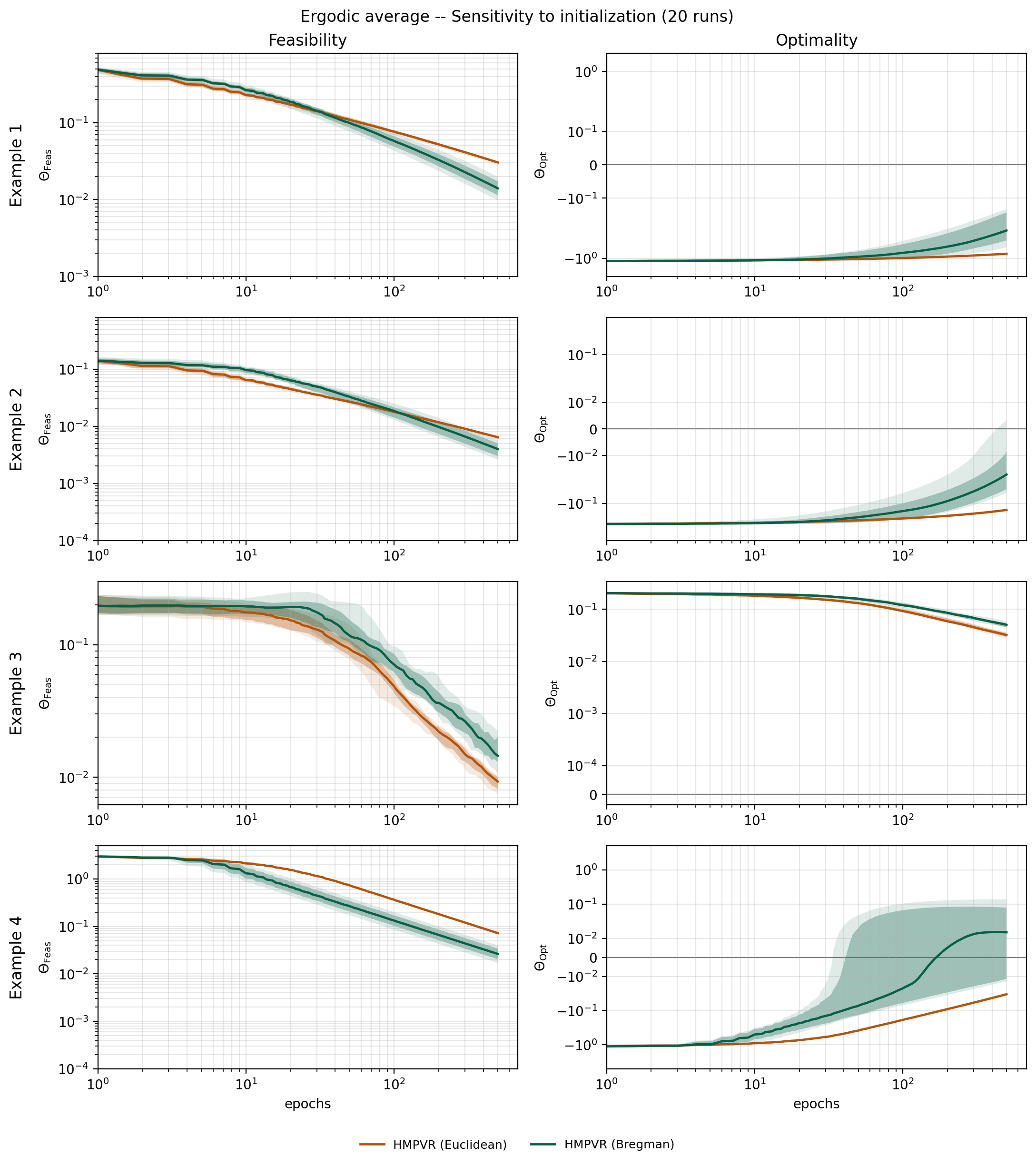}\caption{Trajectory of ergodic average $\hat x^S$ for randomly drawn initial points $x^0$. Median, 10-90\%-percentile and min-max.}\label{fig:robustness}\end{minipage}\hfill
\begin{minipage}{0.49\linewidth}\centering\includegraphics[width=\linewidth]{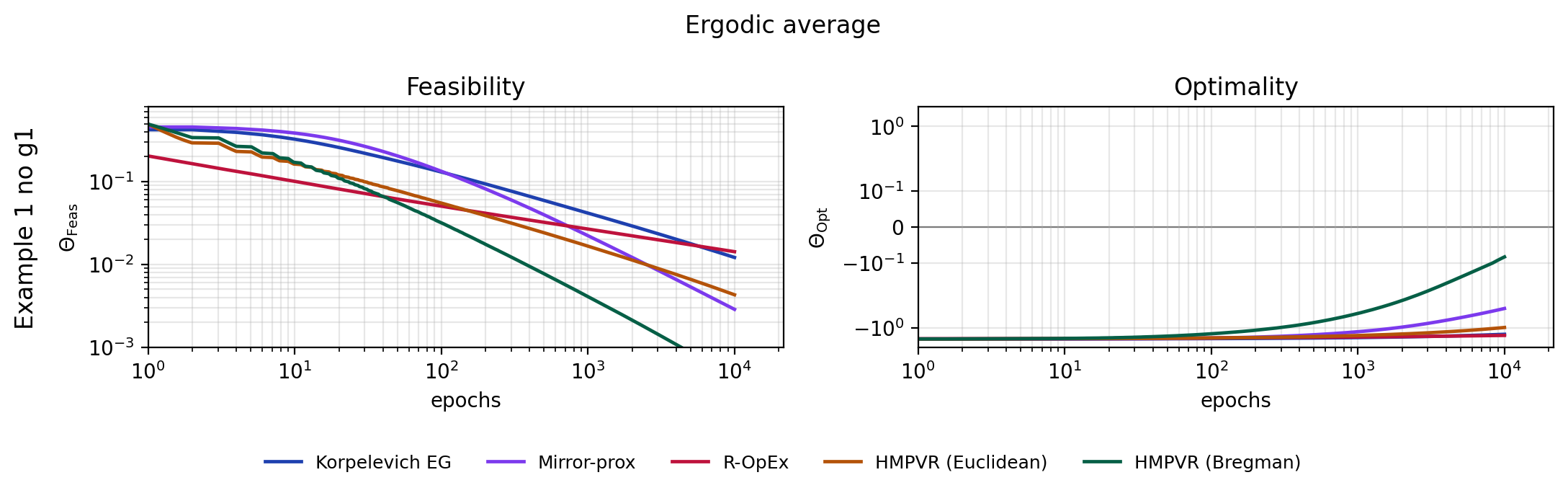}\caption{Comparison to R-OpEx \cite{khalafi2025regularized} on Ex. 1 without the $\norm{\cdot -q}_1$-term}\label{fig:ropexcompare}\end{minipage}
\end{figure}

With $g_2(x)=\indicator_{\Delta_n}(x_1)+\indicator_{\Delta_m}(x_2)$ and $g_1(x) = \lambda \norm{x-q}_1$, the problem data read as
$$
  \opF_2(x)
  =\sum_{j\in[m]}\begin{bmatrix}M^jx_2^{(j)}\\\boldsymbol 0_m\end{bmatrix}
   +\sum_{i\in[n]}\begin{bmatrix}\boldsymbol 0_n\\-M_i^\top x_1^{(i)}\end{bmatrix},
  \;
  \opF_1(x)
  =\sum_{j\in[m]}\begin{bmatrix}\boldsymbol 0_n\\x_2^{(j)}e_j\end{bmatrix}
   + \sum_{i\in[n]}\begin{bmatrix}x_1^{(i)}e_i\\\boldsymbol 0_m\end{bmatrix}
   .
$$
We use these finite sum representation to construct a stochastic oracle satisfying Assumption \ref{ass:Oracle_Bregman}. Let $\xi$ be the random variable taking values in $[n]\times [m]$, following the distribution $Q((i,j))=c_ir_j$, $(c_i)_{i\in[n]}\in\Delta_n$, $(r_j)_{j\in[m]}\in\Delta_m$,
and sample the combined operator $V_s=\opF_2+\beta_s\opF_1$ with a single pair,
$$
  \opF_2^\xi(x)=\begin{pmatrix}\frac{1}{r_j}M^jx_2^{(j)}\\- \frac{1}{c_i}M_i^\top x_1^{(i)}\end{pmatrix},
  \quad
  \opF_1^\xi(x)=\begin{pmatrix}\frac{1}{c_i}x_1^{(i)}e_i\\ \frac{1}{r_j}x_2^{(j)}e_j\end{pmatrix},
  \quad
  V_s^\xi(x)=\opF_2^\xi(x)+\beta_s\opF_1^\xi(x),
$$
One evaluation of $V_s$ costs $O(nm)$ and one of $V_s^\xi$ costs $O(n+m)$. Building on these oracles, we study the following Bregman settings:\\
\textbf{The $\ell^{2}$ setting.} 
In the $\ell^{2}$-setting, we equip the space $\scrX$ with the norm $\norm{x}_{2}=\sqrt{\norm{x_{1}}^{2}_{L^{2}(\R^{n})}+\norm{x_{2}}^{2}_{L^{2}(\R^{m})}}$ and the distance-generating kernel $\distance(x)=\frac{1}{2}\norm{x}^{2}_{2}$. This Bregman geometry is self-dual, meaning that $\norm{\cdot}_{\ast}=\norm{\cdot}_{2}$. The induced Bregman divergence is $D(x,y)=\frac{1}{2}\norm{x-y}^{2}_{2}$.\\
\textbf{The $\ell^{1}$ setting.} 
In the $\ell^{1}$-setting we equip the space $\scrX$ with the norm $\norm{x}_{1}=\sqrt{\norm{x_{1}}^{2}_{L^{1}(\R^{n})}+\norm{x_{2}}^{2}_{L^{1}(\R^{m})}}$ and the distance-generating kernel $\distance(x)=\sum_{i=1}^{n}x_{1}^{(i)}\log(x_{1}^{(i)})+\sum_{j=1}^{m}x_{2}^{(j)}\log(x_{2}^{(j)})$. The corresponding dual norm is the uniform norm $\norm{p}_{\ast}=\sqrt{\norm{p_{1}}^{2}_{L^{\infty}(\R^{n})}+\norm{p_{2}}^{2}_{L^{\infty}(\R^{m})}}$.\\
The choice of the underlying Bregman geometries affects the construction of the stochastic oracles. Our constructions follow \cite{carmon2019variance,alacaoglu2022stochastic}, and are described in detail in Appendix \ref{app:numerics}.\\
In our experiments, we set $n =500$. 
\begin{figure}[htbp]
\begin{minipage}{0.49\linewidth}\centering\includegraphics[width=\linewidth]{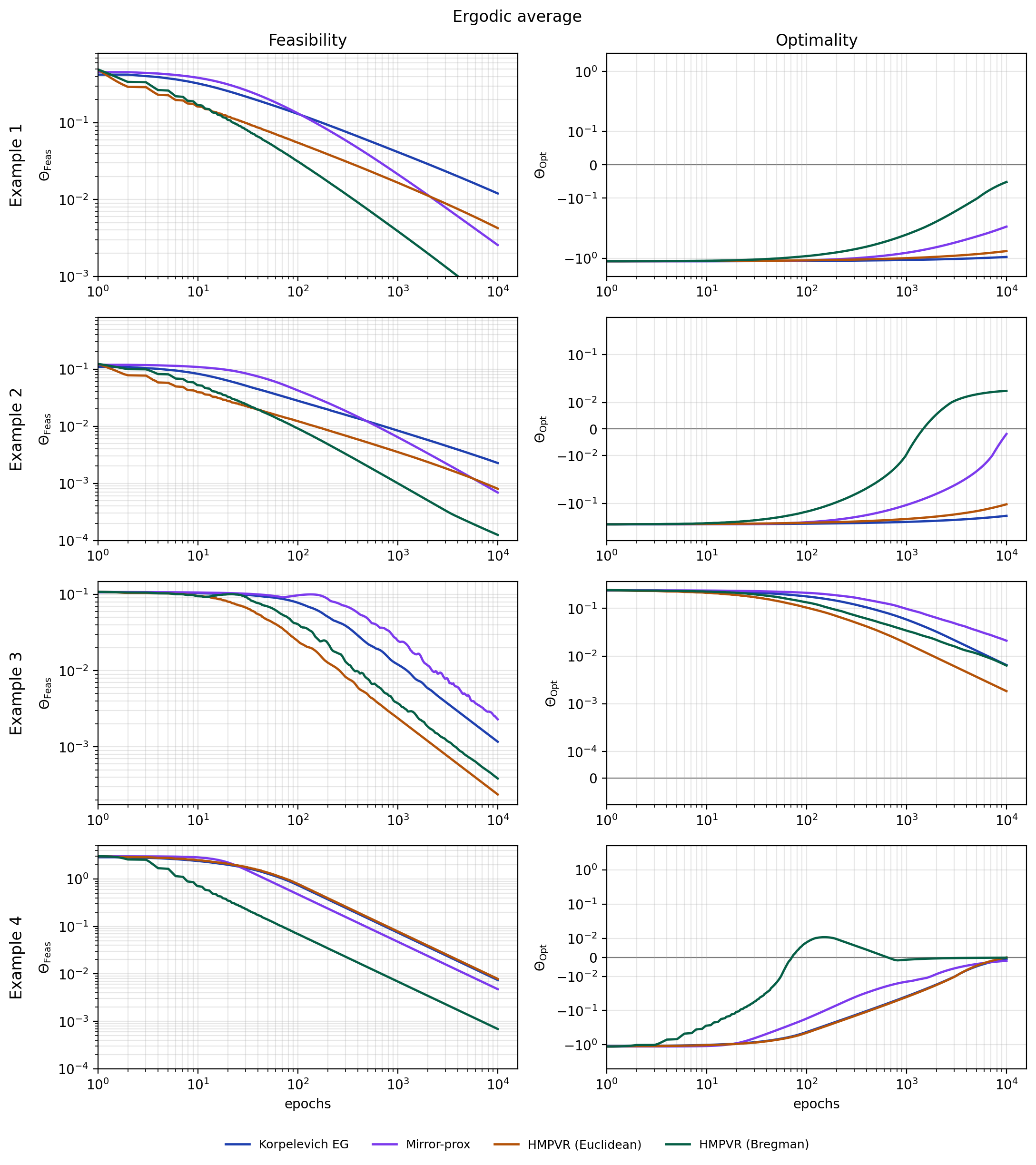}\caption{Equilibrium selection Ex. 1-4}\label{fig:eq_select}\end{minipage}\hfill
\begin{minipage}{0.49\linewidth}\centering\includegraphics[width=\linewidth]{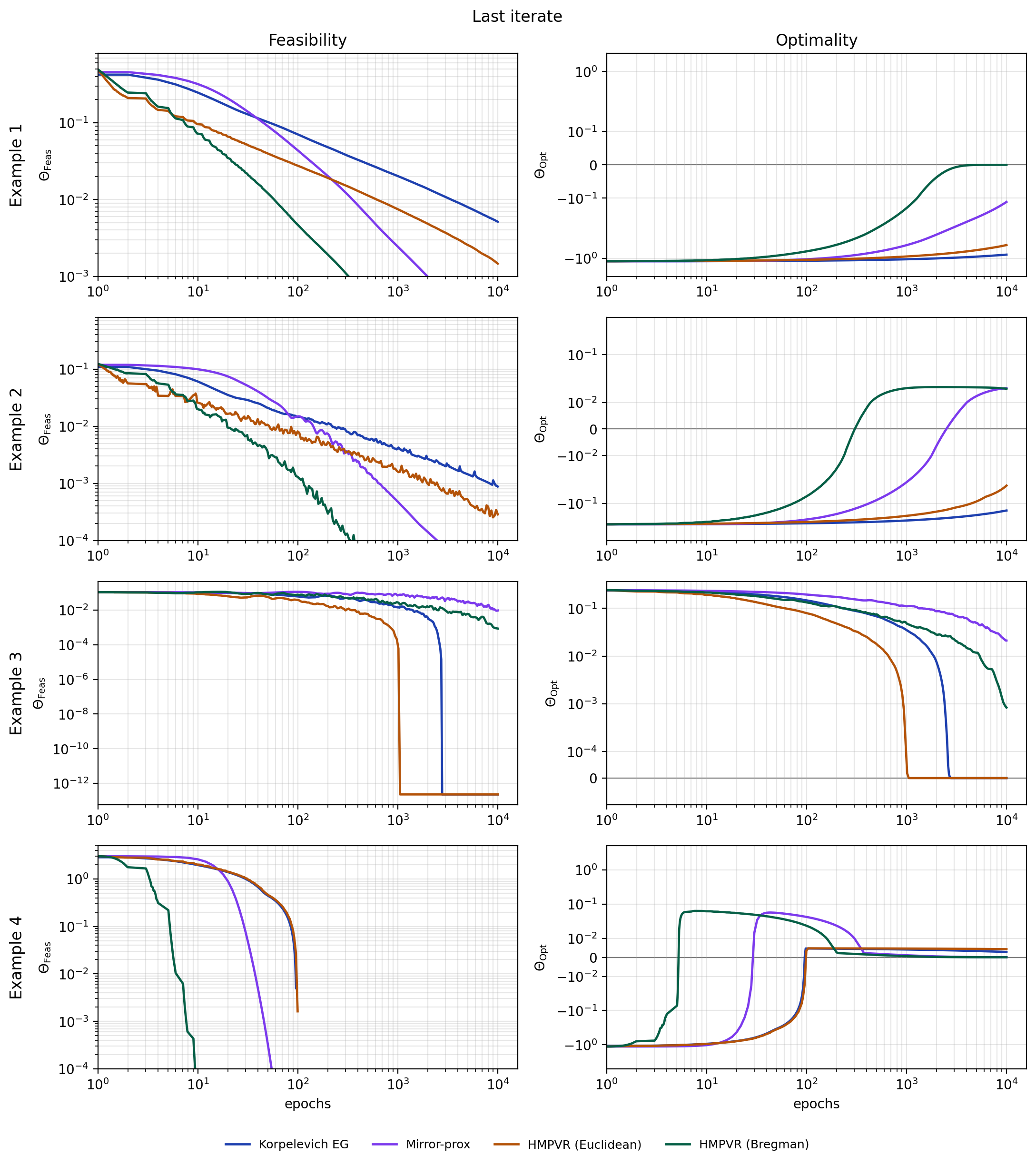}\caption{Last iterates $y_k^{s}$ of equilibrium selection Ex. 1-4}\label{fig:eq_select_last}\end{minipage}
\end{figure}
Figure~\ref{fig:eq_select} displays the performance measures along the ergodic sequence, while Figure \ref{fig:eq_select_last} displays the time evolution of the last iterates $y^{s}_{k}$ over the epochs. Figure \ref{fig:robustness} shows that the convergence pattern illustrated in Figure \ref{fig:eq_select} and Figure \ref{fig:eq_select_last} is robust over various realizations. 

We compare $\HMPVR$ in the $\ell^{1}$ and the $\ell^{2}$-settings against two deterministic versions of \HMPVR, which are Extragradient (EG) and Mirror-prox on the hierarchical VI. We state the parameters of the algorithms in Appendix~\ref{app:algoparam}.  To establish a stochastic baseline, we compare against the R-OpEx method \cite{khalafi2025regularized}. 
To compare the methods on a common axis, we follow \citep[Appendix~E]{malitsky2020golden} and measure progress against the
number of \emph{epochs}, where one epoch equals the computational cost of one
full evaluation of $\beta\opF_1(x)+\opF_2(x)$. Denote $p$ the cost ratio between one stochastic and
one full operator evaluation. Each deterministic EG iteration
costs two epochs, each outer iteration $s$ of \HMPVR costs $Kp+1$ epochs. 
The feasibility and optimality gaps highlight the benefit of variance reduction over the deterministic variants. In Figure \ref{fig:ropexcompare} we compare \HMPVR with its deterministic counterparts and R-OpEx from \cite{khalafi2025regularized} on a variant of Example 1 where $g_1 = 0$, since convergence theory for R-OpEx is only provided for $g_1 = 0$ and $g_2$ an indicator of a closed convex set. In Example 4, EG and Euclidean \HMPVR exhibit finite identification of the active face, a phenomenon associated with weak sharpness \citep{burke1993weak}, which may explain why Euclidean \HMPVR does not visibly improve over EG. Notably, even in Examples 2 and 3, where weak sharpness fails and therefore our theoretical analysis does not apply, both \HMPVR variants outperform the deterministic algorithms.

\paragraph{Acknowledgements.} {This research benefited from the support of the FMJH Program PGMO. MST's research is supported by the Deutsche Forschungsgemeinschaft (DFG) - Projektnummer 556222748 "non-stationary hierarchical minimization". PD's research is supported by the Deutsche Forschungsgemeinschaft (DFG, German Research Foundation) under Germany's Excellence Strategy – The Berlin Mathematics Research Center MATH+ (EXC-2046/1, project ID: 390685689). }

\appendix
\section*{Appendix}

 \section{Additional facts, background information and technical results}
 \label{app:facts}
%
\subsection{Classical results}
The first Lemma is standard in the literature on Bregman methods.
\begin{lemma}\label{lem:3point}
   Let $\distance$ be a distance generating function, inducing the Bregman divergence $D$. We have
    \begin{equation}
       \begin{aligned}
            \inner{\nabla \distance(x) - \nabla \distance(y),z-x} = D(z,y) - D(z,x) - D(x,y)\quad \forall x,y,z \in \dom(\partial \distance) \label{eq:three-point}
       \end{aligned}
    \end{equation}
\end{lemma}
Also we have for the update steps in the algorithm the following prox-like inequality:
\begin{lemma}\label{lem:bregmanproxineq}
    Let $ g$ be a proper convex and lower semi-continuous function and 
  $$     
   x^+ = \argmin_z \left\{g(z) + \inner{v,z} + \alpha D(z,x_1)+ (1-\alpha) D(z,x_2)\right\}.
    $$   
    Then, for any $x \in\scrX$, we have
$$       
 g(x) - g(x^+) + \inner{v,x-x^+} \geq  D(x,x^+) + \alpha (D(x^+,x_1) - D(x,x_1))+(1-\alpha)(D(x^+,x_2) - D(x,x_2)).
    $$
    \end{lemma}
\begin{proof}{Proof} The optimality condition for $ x^+$ gives
$$
        0 \in \partial g(x^+) + v + \alpha (\nabla \distance(x^+) - \nabla \distance(x_1)) + (1-\alpha) (\nabla \distance(x^+) - \nabla \distance(x_2)).
$$
From the subgradient inequality for $ g$, we get
\begin{align*}
    g(x) - g(x^+) \geq \inner{v + \alpha(\nabla \distance(x^+) - \nabla \distance(x_1)) + (1-\alpha)(\nabla \distance(x^+) - \nabla \distance(x_2)), x^+ - x}.
\end{align*}
The result follows from applying the three-point identity Lemma \ref{lem:3point} twice to the gradient terms.
\end{proof}

We use the following lemma to estimate supremums of linear stochastic processes. 
\begin{lemma}
\label{lem:nemirovski_Bregman}
Let $\filterF=(\scrF_{k}^{s})_{s\geq 0, k\in[0,K]}$ be a filtration with $\scrF^s_K=\scrF^{s+1}_0$, and $(Z_{k+1}^{s})_{s\geq 0, k\in[0,K-1]}$ a stochastic process with values in $\scrX^*$ such that $Z^s_{k+1}$ is $\scrF^s_{k+1}$-measurable, $\Ex\norm{Z^s_{k+1}}_*^2<\infty$, and $\Ex[Z_{k+1}^{s}\vert\scrF_{k}^{s}]=0$. Let $(a_s)_{s\ge0}$ be a deterministic nondecreasing sequence of positive numbers. Then, for any $S\geq 1$, anchor point $x^{0}\in\dom(\partial\distance)=\scrC$, and any compact set $\scrU\subset\dom(\distance)$,
$$
\Ex\left[\max_{x\in\scrU}\sum_{s=0}^{S-1}\sum_{k=0}^{K-1}\inner{Z_{k+1}^{s},x}\right]\leq a_{S-1}D_{\scrU}(x^{0})^2+ \sum_{s=0}^{S-1}\sum_{k=0}^{K-1}\frac{1}{2a_s}\Ex[\norm{Z_{k+1}^{s}}^{2}_{*}],
$$
where $D_{\scrU}(x^{0})^{2}\eqdef \sup_{x\in\scrU}D(x,x^{0})<\infty $.
\end{lemma}

\begin{proof}{Proof}
For $a>0$ and $q\in\scrX^*$ define
\[
\Phi_a(q)\eqdef\sup_{z\in\dom(\distance)}\big\{\inner{q,z-x^0}-aD(z,x^0)\big\}.
\]
It is easy to see that this is equivalent to
\begin{eqnarray*}
\Phi_a(q)&=&\sup_{z\in\dom(\distance)}\big\{\inner{q+a\nabla\distance(x^0),z}-a\,\distance(z)\big\}-\inner{q,x^0}+a\,\distance(x^0)-a\inner{\nabla\distance(x^0),x^0}\\
&=&a\,\distance^*\big(\nabla\distance(x^0)+q/a\big)-\inner{q,x^0}-a\,\distance^*\big(\nabla\distance(x^0)\big),
\end{eqnarray*}
Since $\distance$ is $1$-strongly convex, $\distance^*$ is finite and differentiable on $\scrX^*$ with $1$-Lipschitz gradient from $\norm{\cdot}_*$ to $\norm{\cdot}$ \cite{rockafellar1998variational}. Hence $\Phi_a$ is finite and differentiable with
$\nabla\Phi_a(q)=\nabla\distance^*\big(\nabla\distance(x^0)+q/a\big)-x^0,$ which is $\frac1a$-Lipschitz. Moreover, $\Phi_a(0)=0$, and $\nabla\Phi_a(0)=\nabla\distance^*(\nabla\distance(x^0))-x^0=0$ since $\nabla\distance^*(\nabla\distance(x^0))=x^0$. Thus,  $\norm{\nabla\Phi_a(q)}\le\norm{q}_*/a$. Finally, $a\mapsto\Phi_a(q)$ is non-increasing because the Bregman divergence is non-negative.\\
Define the partial sums $L^0_0\eqdef0$, $L^s_{k+1}\eqdef L^s_k+Z^s_{k+1}$ and $L^{s+1}_0\eqdef L^s_K$. Then $L^s_k$ is $\scrF^s_k$-measurable. The descent inequality for the $\frac1{a_s}$-smooth function $\Phi_{a_s}$ gives
\[
\Phi_{a_s}(L^s_{k+1})\le\Phi_{a_s}(L^s_k)+\inner{Z^s_{k+1},\nabla\Phi_{a_s}(L^s_k)}+\frac{\norm{Z^s_{k+1}}_*^2}{2a_s},
\]
and, since $a_s\ge a_{s-1}$, $\Phi_{a_s}(L^s_0)\le\Phi_{a_{s-1}}(L^{s-1}_K)$ for $s\ge1$. Chaining these inequalities over $k=0,\dots,K-1$ and $s=0,\dots,S-1$, and using $\Phi_{a_0}(L^0_0)=0$, yields
\[
\Phi_{a_{S-1}}(L^{S-1}_K)\le\sum_{s=0}^{S-1}\sum_{k=0}^{K-1}\Big(\inner{Z^s_{k+1},\nabla\Phi_{a_s}(L^s_k)}+\frac{\norm{Z^s_{k+1}}_*^2}{2a_s}\Big).
\]
%
By the tower property and $\Ex[Z^s_{k+1}\vert\scrF^s_k]=0$, it follows
\[
\Ex\big[\Phi_{a_{S-1}}(L^{S-1}_K)\big]\le\sum_{s=0}^{S-1}\sum_{k=0}^{K-1}\frac{1}{2a_s}\Ex\norm{Z^s_{k+1}}_*^2.
\]
Finally, $L^{S-1}_K=\sum_{s=0}^{S-1}\sum_{k=0}^{K-1}Z^s_{k+1}$, and by the definition of $\Phi_{a_{S-1}}$, for every $x\in\scrU$,
\[
\inner{L^{S-1}_K,x}\le\inner{L^{S-1}_K,x^0}+a_{S-1}D(x,x^0)+\Phi_{a_{S-1}}(L^{S-1}_K)\le\inner{L^{S-1}_K,x^0}+a_{S-1}D_{\scrU}(x^0)^2+\Phi_{a_{S-1}}(L^{S-1}_K).
\]
Taking the supremum over $x\in\scrU$ and then expectations, and using $\Ex\inner{L^{S-1}_K,x^0}=0$, proves the claim.
\end{proof}

\subsection{Weak sharpness and the Attouch-Czarnecki condition} 
\label{app:AC}
Weak sharpness (Definition \ref{def:WSMain}) is well aligned with the Attouch-Czarnecki condition (Assumption \ref{ass:ACcondition}). However, they are logically distinct conditions imposed on the variational problem. 
In this appendix we construct an operator in $\R^{3}$ whose solution set is not weak-sharp, but the Attouch-Czarnecki condition holds.\\
Take $\scrX=\R^3$ with generic element $z=(x,\lambda,t)$. Let $\mu,\nu>0$ and $a\neq0$. Define

\begin{equation}\label{eq:r}
 r(t)\eqdef t-\textnormal{proj}_{[-1,1]}(t)
 =\begin{cases}
   t+1,&t<-1,\\
   0,&-1\leq t\leq 1,\\
   t-1,&t>1.
  \end{cases}
\end{equation}
Consider the variational inequality with data $(\opF,g)$, defined by 
\begin{equation}\label{eq:Fsecond}
\opF(x,\lambda,t)
 =\begin{pmatrix}
     \mu x+a\lambda\\
     \nu\lambda-ax\\
     r(t)
   \end{pmatrix},\qquad
 g(x,\lambda,t)=0.
\end{equation}
We are thus concerned with the solution of the root finding problem $\opF(z)=0$. The solution set is easily seen to be $\scrS=\{(0,0,t):-1\leq t\leq1\}.$ We note that the operator $\opF$ can be given a saddle-point interpretation. Treat $(x,t)$ as primal coordinates and $\lambda$ as a dual
coordinate. The convex--concave saddle function
\begin{equation}\label{eq:L}
 \mathcal L(x,t;\lambda)
 =\frac{\mu}{2}x^2
 +\frac12\dist(t,[-1,1])^2
 +ax\lambda-\frac{\nu}{2}\lambda^2
\end{equation}
has the saddle-point operator
\begin{equation}\label{eq:saddle-operator}
 \begin{pmatrix}
    \partial_x\mathcal L\\
    -\partial_\lambda\mathcal L\\
    \partial_t\mathcal L
 \end{pmatrix}(x,t;\lambda)
 =\begin{pmatrix}
    \mu x+a\lambda\\
    \nu\lambda-ax\\
    r(t)
 \end{pmatrix}=\opF_2(x,\lambda,t).
\end{equation}
Here we use
$\frac{\dif}{\dif t}\frac12\dist(t,[-1,1])^2=r(t)$. It can also easily verified that the operator $\opF$ is Lipschitz and monotone. 
%

A simple computation shows that the solution set $\scrS$ is not weak sharp. Indeed, every $z^*=(0,0,t^*)\in \scrS$ satisfies $\opF(z^*)=0$.
Consequently,
\begin{equation}\label{eq:Hzero2}
 H^{(\opF,0)}(z,z^*)
 =\langle \opF(z^*),z-z^*\rangle=0
 \quad \forall z\in\mathbb R^3,\ z^*\in \scrS.
\end{equation}
Taking $z=(1,0,0)$ yields $\dist(z,\scrS)=1$.
Therefore the right-hand side of \eqref{eq:WS} is strictly
positive for every $\kappa>0$, $\rho\geq1$, whereas the left-hand
side is zero. This proves failure of $(\kappa,\rho)$-weak sharpness
for \emph{all} such parameters. However, the Attouch-Czarnecki condition can be verified. Fix $z^*=(0,0,t^*)\in\scrS_2$ and $u=(u_x,u_\lambda,u_t)\in X^*$.
Using \eqref{eq:Fsecond} gives
\begin{align}
 H^{(\opF,0)}\big((0,0,t^*),(x,\lambda,t)\big)&=-(\mu x+a\lambda)x-(\nu\lambda-ax)\lambda-r(t)(t-t^*)\nonumber\\
 &=-\mu x^2-\nu\lambda^2-r(t)(t-t^*).
 \label{eq:Hsecondreverse}
\end{align}
Therefore, for $u=(u_{x},u_{\lambda},u_{t})$, we obtain
\begin{eqnarray}
 \varphi^{(\opF,0)}\big((0,0,t^*),u\big)&=&\sup_{x,\lambda,t\in\mathbb R}
 \big\{-\mu x^2-\nu\lambda^2-r(t)(t-t^*)
       +u_xx+u_\lambda\lambda+u_tt\big\}\nonumber\\
 &=&\frac{u_x^2}{4\mu}
        +\frac{u_\lambda^2}{4\nu}
        +\sup_{t\in\mathbb R}\{-r(t)(t-t^*)+u_tt\}.
 \label{eq:phi-second}
\end{eqnarray}
By the properties of the reflected projection, we have $r(t)(t-t^{*})\geq r(t)^{2}$ for all $t\in\R$ and $t^{*}\in[-1,1]$. Consequently, 
\begin{eqnarray*}
-r(t)(t-t^{*})+u_{t}\cdot t&\leq&-r(t)^{2}+u\cdot t=-r(t)^{2}+u_{t}r(t)+u_{t}\textnormal{proj}_{[-1,1]}(t)\\
&\leq&-r(t)^{2}+u_{t}\cdot r(t)+\abs{u_{t}}\\
&\leq& -(r(t)-\frac{u_{t}}{2})^{2}+\frac{u_{t}^{2}}{4}+\abs{u_{t}}\leq \frac{u_{t}^{2}}{4}+\abs{u_{t}}. 
\end{eqnarray*}
Since $\supp(u\vert\scrS_{2})=|u_t|$, we are left with the bound
\begin{equation}\label{eq:upper-second}
\varphi^{(\opF,0)}(z^*,u)
 \leq\supp(u\vert\scrS)
 +\frac{u_x^2}{4\mu}
 +\frac{u_\lambda^2}{4\nu}
 +\frac{u_t^2}{4}.
\end{equation}
Hence, 
$$
h_{z^{*},p^{*}}(\alpha)=\varphi^{(\opF,0)}(z^{*},\alpha p^{*})-\supp(\alpha p^{*}\vert\scrS)\leq \frac{\alpha^{2}}{4}\left(\frac{p_x^2}{\mu}+\frac{p_\lambda^2}{\nu}+p_t^2\right).
$$
The normal cone associated with the solution set is characterized by
\begin{equation}\label{eq:normal-second}
 \NC_{\scrS}(0,0,t^*)
 =\begin{cases}
   \mathbb R^2\times\{0\},&-1<t^*<1,\\
   \mathbb R^2\times[0,\infty),&t^*=1,\\
   \mathbb R^2\times(-\infty,0],&t^*=-1.
  \end{cases}
\end{equation}
Hence, picking a pair of positive sequences $(\tau_{s})_{s}$ and $(\beta_{s})_{s}$ such that $\sum_{s}\tau_{s}\beta^{2}_{s}<\infty$, we see that
for every $p=(p_x,p_\lambda,p_t)\in\NC_{\scrS}(z^{*})$,
$$
 \sum_{s=0}^\infty\tau_s h(\beta_s p)\leq \frac{1}{4}
   \left(\frac{p_x^2}{\mu}
       +\frac{p_\lambda^2}{\nu}+p_t^2\right)
   \sum_{s=0}^{\infty}\tau_{s}\beta_{s}^{2}<\infty.
$$
This shows that the operator satisfies Assumption \ref{ass:ACcondition}, but not Definition \ref{def:WSMain} .

\subsection{A sufficient condition for Assumption \ref{ass:BregComparison}}
\label{app:BregComparison}
We close this appendix in giving a sufficient condition for Assumption \ref{ass:BregComparison} to hold. 
\begin{lemma}[A sufficient condition for Bregman comparison]
\label{lem:comparison}
Let $x^{*}\in\scrX_{g}\cap\dom(\distance)$ be given. Suppose $\scrC_1$ is compact,
$P_1:=\sup_{x\in \scrC_1}D(x,x_0)<\infty$, and there exists $t>0$ such that
\[
 u_x:=x^*-t(x-x^*)\in\dom(\distance)\quad(x\in \scrC_1),
 \qquad \sup_{x\in \scrC_1}\distance(u_x)<\infty.
\]
Then \eqref{eq:BD} holds with
$ \eta_1=1+t^{-1},\;\eta_0=\max\left\{0,\sup_{x\in \scrC_1}
 \left[\distance(x)-\distance(x^*)+t^{-1}(\distance(u_x)-\distance(x^*))\right]\right\}.
$
In particular, these conditions hold if
$x^*\in\operatorname{int}(\dom(\distance))$ and $P_1<\infty$.
\end{lemma}

\begin{proof}{Proof}
For $z\in\dom(\partial\distance)$, the inequality $D(u_x,z)\ge0$ yields
\[
 -\langle\nabla \distance(z),x-x^*\rangle
 \le t^{-1}\bigl(D(x^*,z)+d(u_x)-\distance(x^*)\bigr).
\]
Combining this with $D(x,z)=D(x^*,z)+\distance(x)-\distance(x^*)
                     -\langle\nabla \distance(z),x-x^*\rangle$ proves \eqref{eq:BD}. The constants are finite because $P_1<\infty$
and compactness of $\scrC_1$ imply $\sup_{x\in \scrC_1}\distance(x)<\infty$.
If $x^*$ lies in the interior of $\dom(\distance)$, choose $t$ sufficiently
small that the reflected compact set lies in a closed ball contained
in that interior. Continuity of $\distance$ on the interior gives the required
bound on $\distance(u_x)$.
\end{proof}
We next provide some examples illustrating the restrictiveness of the assumption, and how the condition can be adapted to deal with situations in which the solution lies at the boundary of the domain of the distance-generating kernel $\distance.$

\begin{example}[Quadratic geometry.]
For $\distance(z)=\frac12\|z\|_H^2$, where $H$ is positive definite,
$D(x,z)=\frac12\|x-z\|_H^2$. For every $\delta>0$, Young's inequality
gives
\[
 D(x,z)\le(1+\delta)D(x^*,z)
              +(1+\delta^{-1})D(x,x^*).
\]
Thus \eqref{eq:BD} holds for any compact $\scrK$, with
$\eta_1=1+\delta$ and
$\eta_0=(1+\delta^{-1})\sup_{x\in \scrK}D(x,x^*)$.
In particular, taking $\delta=1$ gives a direct analogue of the
squared-distance triangle estimate.
\end{example}

\begin{example}[Interior anchors and bounded gradients.]
Lemma~\ref{lem:comparison} applies to any interior anchor point $x^*$, even if the iterates approach
the boundary of the domain of the distance-generating kernel. No bound on $\nabla \distance$ along the iterates is
then needed. Alternatively, if a deterministic set $\scrK$
contains all iterates and
$G:=\sup_{z\in\scrK}\|\nabla \distance(z)\|_*<\infty$, the preceding identity
gives \eqref{eq:BD} on $\scrK$ with $\eta_1=1$ and
$\eta_0\eqdef\max\left\{0,\sup_{x\in \scrC_1}
          \bigl(\distance(x)-\distance(x^*)+G\|x-x^*\|\bigr)\right\}.$ This constant is finite when $P_1<\infty$. A compact set $\scrK$
contained in $\scrC$ provides such a gradient bound. We point out that almost-sure
boundedness of sample paths alone does not provide this deterministic
bound, since bounded paths may approach the boundary of $\scrC$.
\end{example}

\begin{example}[Entropy geometry and compatible boundary faces.]
An interior anchor is sufficient but not necessary, as we show in this example. Consider the
$1$-strongly convex kernel
\[
 \distance(z)=\frac12\|z\|_2^2+
        \sum_{i=1}^m(z_i\log z_i-z_i),\qquad z\in\mathbb R_+^m,
\]
with $0\log0=0$ and $\distance=+\infty$ outside the nonnegative orthant. Here $\scrC=\mathbb R_{++}^m$. Suppose the compact comparator set is included in the face spanned by the support of $x^{*}$, i.e.
$x_i=0\text{ for all }x\in \scrC_1\text{ whenever }x_i^*=0.$ For each coordinate with $x_i^*>0$, compactness
bounds $x_i/x_i^*$ uniformly over $\scrC_1$. A sufficiently small common
$t>0$ ensures $u_x=(1+t)x^*-tx\in\mathbb R_+^m$ for every $x\in\scrC_1$.
The reflected set is compact, and $\distance$ is continuous on
$\mathbb R_+^m$, so both the reflected kernel values and the initial
comparator radius are finite. Lemma~\ref{lem:comparison} proves
\eqref{eq:BD}, even when $x^*$ lies on the kernel boundary.

The support restriction matters if \eqref{eq:BD} is required for
all $z\in \scrC$. If $x_i^*=0$ but some comparator has $x_i>0$, sending
$z_i\downarrow0$ while keeping the other coordinates fixed makes
$D(x,z)$ diverge while $D(x^*,z)$ remains bounded. For example, in
one dimension with the same kernel, $x^*=0$ and $C_1=\{0,1\}$,
\[
 D(0,z)=z+\tfrac12z^2\longrightarrow0,
 \qquad
 D(1,z)=-\log z-\tfrac12+\tfrac12z^2\longrightarrow\infty.
\]
Hence compactness, finite initial Bregman radii, and finite kernel
values at all comparators do not by themselves imply
\eqref{eq:BD}. The condition captures compatibility between the
anchor and the comparator directions near the boundary of the domain of the distance-generating kernel.
\end{example}

\subsection{On the role of condition (\ref{eq:BD})}
\label{app:BD}
Condition \eqref{eq:BD} compares the energy of a compact family of
comparators with the energy of one hierarchical solution. Its role is
specific to the optimality estimate with a decreasing regularization
parameter. Dividing the epoch inequality by $\beta_s$ and summing
produces the additional terms
\[
 \sum_{s=1}^{S-1}(\beta_s^{-1}-\beta_{s-1}^{-1})\scrE^s(x).
\]
These coefficients are nonnegative. The energy estimate controls
$\Ex[\scrE^s(x^*)]$, whereas the gap takes a supremum over $x\in \scrC_1$.
Condition \eqref{eq:BD} bridges these two quantities by giving
\[
 \sup_{x\in\scrC_1}\scrE^s(x)
 \le\bigl(\alpha+(1-\alpha)K\bigr)\eta_0
       +\eta_1\scrE^s(x^*).
\]
It is therefore a sufficient condition for the uniform optimality
bound, rather than a condition needed for the prox updates or the
feasibility estimate. If $\beta_s$ is constant, the additional energy
terms vanish and this particular use of \eqref{eq:BD} is unnecessary.

The order of the arguments in \eqref{eq:BD} is important. Compactness
of $\scrC_1$ controls the first argument, but the second argument is an
iterate and may approach a boundary where the kernel gradient diverges.
The identity
\[
 D(x,z)-D(x^*,z)
 =\distance(x)-\distance(x^*)-\langle\nabla \distance(z),x-x^*\rangle
\]
shows that the issue is the gradient in comparator directions.
Lemma \ref{lem:comparison} controls those directions by extending a short distance past $x^*$ inside the kernel domain.

\section{Well-posedness of the Algorithm} 
\label{app:welldefined}
%

Recall the notation $\scrX_{g}\eqdef\dom(g_{1})\cap\dom(g_{2}).$
\begin{lemma}
\label{lem:welldefined}
Let $g_1,g_2$ be proper lower semicontinuous convex functions,
let $\distance\in\mathcal \setK(\scrC)$, and suppose Assumption \ref{ass:BregmanCompatible} holds.
Initialize Algorithm \ref{alg:MirrorProx} at $x_0\in \scrX_g\cap\scrC$, and take
$0<\alpha<1$, $K\ge1$, and positive finite deterministic
parameters $\tau_s,\beta_s$. Suppose that the sampled
oracle values used by the algorithm are finite on $\scrX_g\cap \scrC$. Then every prox update has a unique minimizer, and
\[
 x_k^s,y_{k+1}^s\in \scrX_g\cap \scrC,
 \qquad w^s\in \scrX_g\cap \scrC,\qquad \bar w^s\in \scrC.
\]
In particular, every distance generating kernel gradient evaluation and every Bregman
centre $\bar{w}^{s}$ in Algorithm \ref{alg:MirrorProx} is well defined.
\end{lemma}

\begin{proof}{Proof}
Fix $s$, and put $q_s:=\tau_s(\beta_sg_1+g_2)$.
This is a proper lower semicontinuous convex function with
$\dom(q_s)=\scrX_g$.  For given $z_1,z_2\in\scrC$ and dual vector $v$, each step of Algorithm \ref{alg:MirrorProx} requires the minimization of the convex function
\[
z\mapsto q_s(z)+\inner{v,z}+\alpha D(z,z_1)+(1-\alpha)D(z,z_2).
\]
This objective differs by a constant from
\[
 f_b(z):=q_s(z)+d(z)-\langle b,z\rangle,
 \qquad
 b:=\alpha\nabla d(z_1)+(1-\alpha)\nabla d(z_2)-v.
\]
The function $f_b$ is proper, lower semicontinuous, and
$1$-strongly convex. To verify existence explicitly, choose an affine
minorant $q_s(z)\ge\langle a,z\rangle+\ell$.
Strong convexity of $d$ at $x_0\in \scrC$ gives
\[
 f_b(z)\ge d(x_0)+\ell+\langle a-b,z\rangle
       +\langle\nabla \distance(x_0),z-x_0\rangle
       +\tfrac12\|z-x_0\|^2.
\]
Thus $f_b$ is coercive, so it attains its minimum. Strong convexity makes the minimizer $u$ unique.

Since $\distance$ is continuous at $x_0\in\dom(q_s)$, the convex
subdifferential sum rule applies. Fermat's rule therefore gives
\[
 0\in\partial f_b(u)
   =\partial q_s(u)+\partial \distance(u)-b.
\]
Consequently $u\in\dom(\partial\distance)=\scrC$, and finiteness of its
objective value gives $u\in \scrX_g$.
Both prox updates of Algorithm \ref{alg:MirrorProx} have this form, with
$v=\tau_s\opV^s(w^s)$ and $v=\tau_s\opA_{k+1}^s$, respectively.

It remains to check the epoch averages. Strong convexity of $\distance$
implies that, for every dual vector $a$, the function
$\distance(z)-\langle a,z\rangle$ has a unique minimizer $z_a$.
Optimality yields $a\in\partial \distance(z_a)$, so $z_a\in\scrC$ and
$\nabla \distance(z_a)=a$. Equivalently, $z_a=\nabla \distance^*(a)$.
Hence the dual Bregman average
\[
 \bar w^s=\nabla\distance^{*}\left(\frac1K\sum_{j=1}^K\nabla d(x_j^{s-1})\right)
\]
is well defined and belongs to $\scrC$. Convexity of $\scrX_g$ and $\scrC$
also gives $w^s=K^{-1}\sum_{j}x_j^{s-1}\in \scrX_g\cap\scrC$.
Starting with the virtual iterates $x_j^{-1}=x_0$, induction over
epochs and inner iterations proves the stated inclusions.
\end{proof}

\section{Tools from Variational analysis}
\label{app:variational}
%
\subsection{The Br\'{e}zis-Haraux and Fitzpatrick function}
Let $\scrX\neq\{0\}$ be a reflexive Banach space with $\scrX^{*}$ its topological dual and $\inner{\cdot,\cdot}$ its canonical duality pairing. Let $\opM:\scrX\to 2^{\scrX^{*}}$ a set-valued operator. We denote by 
$\gr(\opM)\eqdef \{(x,x^{*})\in\scrX\times\scrX^{*}\vert x^{*}\in\opM(x)\}$ its graph, $\dom(\opM)\eqdef \{x\in\scrX\vert \opM(x)\neq\emptyset\}$ ts domain, and $\range(\opM)\eqdef \bigcup_{x\in\dom\opM}\opM(x)$ its range.
The Br\'{e}zis-Haraux function associated with the operator $\opM$ is 
\begin{equation}
\scrB_{\opM}(x,u)\eqdef \sup_{(y,v)\in\gr(\opM)}\inner{x-y,v-u}.
\end{equation}
The Fitzpatrick function \citep{fitzpatrick1988representing,BauCom16} $\scrF_{\opM}:\scrX\times\scrX^{*}\to(-\infty,+\infty]$, associated with the operator $\opM$, is defined as 
$$
\scrF_{\opM}(x,u)\eqdef \sup_{(y,v)\in\gr(\opM)}\{\inner{x,v}+\inner{y,u}-\inner{y,v}\}.
$$
The connection to the Br\'{e}zis-Haraux function becomes apparent from the relation 
\[
\scrF_{\opM}(x,u)=\sup_{(y,v)\in\gr(\opM)}\{\inner{x,v}+\inner{y,u}-\inner{y,v}\}=\scrB_{\opM}(x,u)+\inner{x,u} 
\]
Let us assume that $\opM$ is maximally monotone. In this case, it is well-known, recent results by \cite{COMBETTESHaraux} show the following lower bounds on the Br\'{e}zis-Haraux function: 
\[
\scrB_{\opM}(x,x^*)\geq \frac{1}{t}\norm{x-z}^{2}\quad \text{ for }z\in R_{t(\opM-x^{*})}(x)
\]
where $R_{\opA}$ is the metric resolvent of an operator $\opA$ (cf. Definition 3.1 in \cite{COMBETTESHaraux}). This implies the lower bound on the Fitzpatrick function 
$$
\scrF_{\opM}(x,x^{*})\geq\inner{x^{*},x}\qquad\forall (x,x^{*})\in\scrX\times\scrX^{*}, 
$$
with equality if and only if $(x,x^{*})\in\gr(\opM)$. 

Following \cite{Borwein:2016aa}, we define the gap function $\gap_{\opM}(x)\eqdef \scrF_{\opM}(x,0)$. $\gap_{\opM}$ is convex, and in fact the smallest translation invariant gap function associated with the monotone operator $\opM$ \cite[Theorem 3.1]{Borwein:2016aa}. Importantly, this gives the properties $\gap_{\opM}(x)\geq 0$ and $\gap_{\opM}(x)=0$ if and only if $x\in\zer(\opM)$. To make this concept concrete, observe that if $\opM=\opF+\NC_{\scrC}$, then the above definition of the gap function reduces to the well-known Auslender dual gap function \citep{FacPan03,auslender1976optimisation}
$$
\gap_{\opF+\NC_{\scrC}}(x)=\sup_{y\in\scrC}\inner{\opF(y),x-y}.
$$
If $\opM=\opF+\partial g$ for a function $g\in\Gamma_{0}(\scrX)$, we easily obtain 
$$
\gap_{\opF+\partial g}(x)\leq\sup_{y\in\dom(g)}[\inner{\opF(y),x-y}+g(x)-g(y)]. 
$$
To the data $(\opF,g)$, we thus associate the bifunction $H^{(\opF,g)}:\scrX\times\scrX\to[-\infty,\infty]$ defined as 
\begin{equation}\label{eq:HFG}
H^{(\opF,g)}(x,y)\eqdef \inner{\opF(y),x-y}+g(x)-g(y).
\end{equation}
If $\opF:\scrX\to\scrX^{*}$ is monotone and continuous on $\dom(g)$, it is easy to verify that $H^{(\opF,g)}(x,y)\leq -H^{(\opF,g)}(y,x)$ for all $(x,y)\in \dom(g)\times\dom(g)$ (i.e. $H^{(\opF,g)}$ is a monotone bifunction \cite{iusem2011maximal}). In the structured setting $\HVI(\opF,g)$, we obtain the following bounds on the Fitzpatrick function, showing its close connection to the bifunction $H^{(\opF,g)}$ and the Auslender dual gap function. First, the convex subgradient inequality yields the relation
\begin{align*}
\scrF_{\opF+\partial g}(x,u)&=\sup_{y\in\dom(\partial g),\xi\in\partial g(y)}\{\inner{x-y,\opF(y)}+\inner{\xi,x-y}+\inner{y,u}\}\\
&\leq \sup_{y\in\dom(g)}\{\inner{\opF(y),x-y}+g(x)-g(y)+\inner{y,u}\}\\
&=\sup_{y\in\dom(g)} \{H^{(\opF,g)}(x,y)+\inner{y,u}\} \eqdef\varphi^{(\opF,g)}(x,u).
\end{align*}
The function $\varphi^{(\opF,g)}(x,u)$ is thus seen as the Fitzpatrick transform of $H^{(\opF,g)}$. Second, since the function $x\mapsto H^{(\opF,g)}(x,y)$ is convex, we see 
\begin{equation}\label{eq:dualphi}
\varphi^{(\opF,g)}(x,u)\leq\sup_{y\in\dom(g)}\{\inner{y,u}-H^{(\opF,g)}(y,x)\}=\left(H^{(\opF,g)}(\bullet,x)\right)^{\ast}(u). 
    \end{equation}
In particular, $\varphi^{(\opF,g)}(x,u) \geq \scrF_{\opF+\partial g}(x,u)\geq \inner{x,u}$ for all $x\in\dom(g)$, and $\scrF_{\opF+\partial g}(x,0)\leq \sup_{y\in\dom(g)}H^{(\opF,g)}(x,y)=\varphi^{(\opF,g)}(x,0).$

Following the discussion of the previous section, we define for a given a subset $\scrC\subseteq\scrX$, the restricted dual gap function as 
\begin{equation}\label{eq:gap_Def}
    \Theta(x\vert\opF,g,\scrC)\eqdef \sup_{y\in\scrC}H^{(\opF,g)}(x,y).
\end{equation}
The role of such localized gap functions is made clear in the next lemma, whose proof can be found in \cite{dvurechensky2025extragradient}.
\begin{lemma}\label{lem:gap}
    Let $\scrC\subset\dom(g)$  be a nonempty compact convex set. Consider problem $\HVI(\opF,g)$ with $\opF:\scrX\to\scrX^{*}$ monotone and Lipschitz continuous. The function $x\mapsto \Theta(x\vert\opF,g,\scrC)$ is well-defined and convex on $\scrX$. For any $x\in\scrC$ we have $\Theta(x\vert \opF,g,\scrC)\geq 0.$ Moreover, if $x\in\scrC$ is a solution to $\HVI(\opF,g)$, then $\Theta(x\vert\opF,g,\scrC)=0$. Conversely, if $\Theta(x\vert\opF,g,\scrC)=0$ for some $x\in\scrC$ for which there exists an $\eps>0$ such that $\ball(x,\eps)\cap\scrC=\ball(x,\eps)\cap\dom(g)$, then $x$ is a solution of $\HVI(\opF,g)$.   
\end{lemma}

\subsection{Sharpness and error-bound property of hierarchical VI's}
Our geometric framework is phrased in terms of weak-sharpness of the lower-level solution set $\scrS_{2}$. Originally formulated for optimization problems in \cite{burke1993weak}, weak-sharpness in the context of variational inequalities has been defined in \cite{patriksson1993unified}. Subsequently, implications in terms of error bounds of primal and dual gap functions have been stated in \cite{marcotte1998weak,liu2016characterization}. The following definition of weak sharpness is from \cite{Huang:2018aa}. 
\begin{definition}
Let $\opF:\scrX\to\scrX^{*}$ be continuous and monotone over $\dom(g)\subset\scrX$. Assume $\dom(g)$ is closed. The solution set $\scrS$ of $\HVI(\opF,g)$ is \emph{weakly sharp} if there exists $\tau>0$ such that 
\[
(\forall z^{\ast}\in\scrS):\quad \tau\ball(0,1)\subseteq\opF(z^{\ast})+\partial g(z^{\ast})+[\TC_{\dom(g)}(z^{\ast})\cap\NC_{\scrS}(z^{\ast})]^{\circ} 
\]
\end{definition}
Based on \cite{Huang:2018aa}, we can give the following characterization of weak sharpness in terms of an error bound involving the dual gap function of $\HVI(\opF,g)$. A proof can be found in \cite{dvurechensky2025extragradient}.
\begin{proposition}\label{prop:EB1}
Consider problem $\HVI(\opF,g)$ with $\dom(g)$ a closed, convex, and nonempty subset of $\scrX$. If $\scrS=\zer(\opF+\partial g)$ is weakly sharp, then 
$$
(\forall z\in\dom(g)):\quad \Theta(z\vert\opF,g,\dom(g))\geq \tau\dist(z,\scrS).
$$
\end{proposition}
This Proposition shows that weak sharpness implies that the gap function satisfies an error bound property \cite{pang1997error}. Motivated by this fact, we propose the following definition:
\begin{definition}[Weak Sharpness]
\label{def:WS}
Let $\scrS$ be the nonempty solution set of $\HVI(\opF,g)$. We say $\scrS$ is $(\kappa,\rho)$-weak sharp with $\kappa>0$ and $\rho\geq 1$ if
\begin{equation}\label{eq:WSDefAppendix}
(\forall x^{\ast}\in\scrS)(\forall x\in \dom(g)):\quad H^{(\opF,g)}(x,x^{\ast})\geq\kappa\rho^{-1}\dist(x,\scrS)^{\rho}.
\end{equation}
\end{definition}
\begin{remark}
     An important class of examples arises when $\rho=1$, notably in monotone linear complementarity problems in finite dimensions under nondegeneracy conditions \citep{burke1993weak,pang1997error}. In the case where the $\HVI(\opF,g)$ reduces to a convex optimization problem, weak-sharpness implies an Hölderian errror bound, an assumption already imposed by \cite{Cabot2005} and \cite{boct2025accelerating}, in the context of hierarchical minimization. Specifically, let us assume that $\opF=\nabla f$ for a smooth convex function $f:\scrX\to\R$ and $g\in\Gamma_{0}(\scrX)$. Then $\scrS=\argmin(f+g)$, and accordingly, 
$$
H^{(\nabla f,g)}(x,y)=\inner{\nabla f(y),x-y}+g(x)-g(y) \leq (f(x)+g(x))-(f(y)+g(y))
$$   
for all $(x,y)\in\dom(g)\times\dom(g).$ Hence, \eqref{eq:WSDefAppendix} implies 
\[\
    \frac{\kappa}{\rho}\dist(x,\argmin(f+g))^{\rho}\leq (f+g)(x)-\min(f+g)\qquad \forall x\in\dom(g).
    \]
    This is the geometric setting used in \cite{boct2025accelerating} for developing an enriched complexity analysis for gradient and accelerated gradient methods for solving the simple bilevel optimization problems. If $\rho=1$, this is the weak-sharpness condition of \cite{burke1993weak}. The case $\rho=2$ corresponds to the "quadratic growth" condition of \cite{drusvyatskiy2018error}.
\end{remark}

Weak sharpness is a useful condition for obtaining a priori bounds on the optimality and feasibility gap associated with the hierarchical VI \eqref{eq:P}, as it allows us to sign the a-priori signless optimality gap $\Theta_{\rm Opt}$, as formulated in Lemma \ref{lem:LB}. 
\begin{proof}{Proof}[Proof of Lemma \ref{lem:LB}]
Let $x^{*}\in\scrS_{1}=\zer(\opF_{1}+\partial g_{1}+\NC_{\scrS_{2}})\subset\scrS_{2}$. Then, there exists $p^{*}\in\NC_{\scrS_{2}}(x^{*})$ such that $-\opF_{1}(x^{*})-p^{*}\in\partial g_{1}(x^{*})$. By the convex subgradient inequality, this implies 
\begin{equation}\label{eq:b1}
\inner{\opF_{1}(x^{*}),x-x^{*}}+g_{1}(x)-g_{1}(x^{*})\geq \inner{-p^{*},x-x^{*}}\qquad\forall x\in\scrX.
\end{equation}
Take $x\in \scrX$ and let $\hat{x}=\Pi_{\scrS_{2}}(x)$ be the orthogonal projector of $x$ onto $\scrS_{2}$. Thus, $\inner{p^{*},\hat{x}-x^*}\leq 0$, resulting in
\begin{equation*}
\inner{p^{*},\hat{x}-x}\leq\inner{p^{*},x^{*}-x}, 
\end{equation*}
which implies when combined with \eqref{eq:b1} 
\begin{align*}
\inner{\opF_{1}(x^{*}),x-x^{*}}+&g_{1}(x)-g_{1}(x^{*})\geq \inner{p^{*},\hat{x}-x}\geq -\norm{p^{*}}_{*}\cdot\norm{\hat{x}-x}=-\norm{p^{*}}_{*}\dist(x,\scrS_{2}).
\end{align*}
Hence, for all compact $\scrU_1\subset\dom(g_{1})$ with $x^*\in\scrU_1\cap\scrS_{1}\neq\emptyset$, we conclude 
$\Theta_{\rm Opt}(x\vert\scrU_1\cap\scrS_1)\geq-B_{\scrU_1}\dist(x,\scrS_{2})$, where $B_{\scrU_1}=\norm{p^{*}}_{*}$. 

We can directly use Definition \ref{def:WS}, to conclude
\begin{align*}
\Theta_{\rm Feas}(x\vert\scrU_2\cap\scrS_2)=\sup_{x^{*}\in\scrU_2\cap\scrS_2}H^{(\opF_{2},g_{2})}(x,x^{*})\geq \frac{\kappa}{\rho}\dist(x,\scrS_{2})^{\rho}.
\end{align*}
 \end{proof}
\section{Further details on the numerical experiments} 
\label{app:numerics} 

\subsection{Geometric properties of the equilibrium sets}
In this appendix we quantify the weak sharpness of the lower-level solutions of the game instances described in Section \ref{sec:numerics}. In Examples~1 and~4 (where $m=n+1$) the equilibrium set is
$\scrS_{2}=\{e_{1}\}\times\operatorname{conv}(e_n,e_{n+1})$. The following elementary estimate, which is essentially a Hoffman bound \cite{hoffman2003approximate} with explicitly computed error bound constant, helps us to show weak sharpness in these examples.

\begin{lemma}\label{lem:dist}
Let $m=n+1$, $\scrS=\{e_{1}\}\times\operatorname{conv}(e_n,e_{n+1})$, and for
$x=(x_{1},x_{2}) \in \scrC$ set $a =1-x_{1}^{(1)}$ and
$b=\sum_{j=1}^{n-1}x_{2}^{(j)}$. Then
$\operatorname{dist}(x,\scrS)\leq\sqrt{2}\,(a+b)$.
\end{lemma}

\begin{proof}{Proof}
First, $$\norm{x_{1}-e_{1}}^{2}=a^{2}+\sum_{i=2}^{n}(x_{1}^{(i)})^{2}
\leq a^{2}+\bigl(\sum_{i=2}^{n}x_{1}^{(i)}\bigr)^{2}=2a^{2},$$
where the inequality follows from $x_{1}\geq 0$, and the equality follows from $x_{1}\in \Delta_n$. For the $x_2$-component, we pick from $\operatorname{conv}(e_n,e_{n+1})$ the element
$\hat x_{2}$, which we obtain from $x_{2}$ by setting the first
$n-1$ entries to zero and adding their total mass $b$ to the $n$-th entry.
We get directly $$\norm{x_{2}-\hat x_{2}}^{2}=\sum_{j=1}^{n-1}(x_{2}^{(j)})^{2}+b^{2}\leq 2b^{2}.$$
Hence $\dist(x,\scrS)^{2}\leq 2a^{2}+2b^{2}\leq 2(a+b)^{2}$.
\end{proof}
The weak sharpness of the lower level solution set $\scrS_{2}$ means that the inequality $H^{(\opF_{2},g_{2})}(x,x^{\ast})\geq\kappa\rho^{-1}\dist(x,\scrS_{2})^{\rho}$ holds true for all $x^{*}\in\scrS_{2}$ with $\kappa>0$ and $\rho\geq 1.$ For the min-max game, the skew-symmetry of the linear operator $\opF_{2}$ gives for $x=(x_{1},x_{2})\in\Delta_{n}\times\Delta_{m}$ and $y=(y_{1},y_{2})\in\Delta_{n}\times\Delta_{m}$
\begin{equation}\label{eq:H-bilinear}
H^{(\opF_{2},g_{2})}(x,y)=\inner{M y_{2},x_{1}}-\inner{M^{\top}y_{1},x_{2}}.
\end{equation}

The equilibrium sets are identified by the following standard
characterization of matrix-game saddle points. We omit the straightforward proof.
\begin{lemma}\label{lem:saddle}
Let $v\in\R$ and define
\begin{equation*}
X^{\ast}_1=\{x_{1}\in\Delta_{n}:M^{\top}x_{1}\leq v\mathbf{1}\},\qquad
X^{\ast}_2=\{x_{2}\in\Delta_{m}:Mx_{2}\geq v\mathbf{1}\}.
\end{equation*}
If $X_1^{\ast}$ and $X_2^{\ast}$ are both non-empty, then the game \eqref{eq:LLnumerics} has value
$v$ and $\scrS_{2}=X_1^{\ast}\times X_2^{\ast}$.
\end{lemma}
\noindent
\textbf{Example 1:}\\
\emph{Data.} Following \citep[Section~4.5]{nemirovski2009robust}, let
$m=n+1$, $M_{ij}=\frac{i+j-1}{2n-1}$ for $1\leq i,j\leq n$, and $M^{n+1}=M^{n}$. We choose as a reference point $q = (e_1, \frac{1}{3}e_n + \frac{2}{3}e_{n+1})$ and weight parameter $\lambda = 0.1$.\\
\emph{Equilibrium set.}
The entries in the matrix $\tilde M = M^{\setminus{n+1}}$ without duplicated last column are monotonically increasing in the rows and columns. Therefore the solution of the zero-sum game with matrix $\tilde M$ is $\tilde x_{1} = e_1,\ \tilde x_{2} = e_n$. By duplicating the last column the solution set becomes
$\scrS_{2}=\{e_{1}\}\times\operatorname{conv}(e_n,e_{n+1})$.\\
\emph{Hierarchical solution.}
Parametrizing $\scrS_2$ by $t\in [0,1]$, the upper level problem reads 
$$
\min_{t\in[0,1]} \tfrac{1}{2}\left(t^2 + (1-t)^2\right) + 2\lambda |t-\tfrac{1}{3}|, \quad \Longrightarrow
\quad t^\ast = 0.4,$$
hence $\scrS_1 = \{(e_1, 0.4 e_n + 0.6 e_{n+1})\}$.\\
\emph{Weak sharpness.} Let $\bar x=(e_{1},\bar x_{2})\in\scrS_{2}$ with
$\bar x_{2}\in\operatorname{conv}(e_n,e_{n+1})$, and let $v=M_{1n}=\frac{n}{2n-1}$
be the value of the game. Since the last two columns of $M$ coincide,
$M\bar x_{2}=M e_{n}\equiv M^{n}$. Using $\sum_{i}x_{1}^{(i)}=\sum_{j}x_{2}^{(j)}=1$ on $\scrC$ and adding
and subtracting $v$, \eqref{eq:H-bilinear} becomes
\begin{equation*}
H^{(\opF_{2},g_{2})}(x,\bar x)
= \bigl(x_{1}^{\top}M e_{n}-v\bigr) + \bigl(v-e_{1}^{\top}Mx_{2}\bigr)
= \sum_{i=1}^{n}x_{1}^{(i)}\bigl(M_{in}-M_{1n}\bigr)
+ \sum_{j=1}^{n+1}x_{2}^{(j)}\bigl(M_{1n}-M_{1j}\bigr).
\end{equation*}
By the definition of $M$, the summands in the first sum are $M_{in} - M_{1n} \geq \frac{1}{2n-1}$ for $i \geq 2$ and in the second sum $M_{1n} - M_{1j} \geq \frac{1}{2n-1}$ for $j \leq n-1$ and vanish for $i=1$ and $j \in \{n,n+1\}$. Hence, with $a,b$ from Lemma~\ref{lem:dist},
\begin{equation*}
H^{(\opF_{2},g_{2})}(x,\bar x)\ \geq\ \frac{a+b}{2n-1}
\ \geq\ \frac{1}{\sqrt{2}\,(2n-1)}\operatorname{dist}(x,\scrS_{2}),
\end{equation*}
where the last step is
Lemma~\ref{lem:dist}. Thus $\scrS_{2}$ is $(\kappa,1)$-weak sharp with
$\kappa=\bigl(\sqrt{2}\,(2n-1)\bigr)^{-1}$.\\
\noindent
\textbf{Example 2:}\\
\emph{Data.} Following \citep[Section~4.5]{nemirovski2009robust}, let $m=n$
and $M_{ij}=\frac{\abs{i-j}+1}{2n-1}$ for $1\leq i,j\leq n$. We choose the reference point $q = \frac{1}{2}(e_1 + e_n, e_1 + e_n)$ and weight $\lambda = 0.1$.\\
\emph{Equilibrium set.} 
Set $v_{2}=\frac{n+1}{2(2n-1)}$ and write
$(M^{\top}x_{1})_{j}=\frac{1+\varphi_{x_{1}}(j)}{2n-1}$ with
$\varphi_{x_{1}}(j) \eqdef \sum_{i=1}^{n}x_{1}^{(i)}\abs{i-j}$. The function
$\varphi_{x_{1}}$ attains its maximum over
$j\in\{1,\ldots,n\}$ at an endpoint. Note that
$\varphi_{x_{1}}(1)=\sum_{i}ix_{1}^{(i)}-1$ and
$\varphi_{x_{1}}(n)=n-\sum_{i}ix_{1}^{(i)}$.
Hence $M^{\top}x_{1}\leq v_{2}\mathbf{1}$ if and only if
$\max\{\sum_{i}ix_{1}^{(i)}-1,\,n-\sum_{i}ix_{1}^{(i)}\}\leq\frac{n-1}{2}$, i.e.\
\begin{equation*}
X_1^{\ast}=\Bigl\{x_{1}\in\Delta_{n}:\sum_{i=1}^{n}ix_{1}^{(i)}=\tfrac{n+1}{2}\Bigr\}.
\end{equation*}
For the $x_{2}$-block, write $(Mx_{2})_{i}=\frac{1+\psi_{x_{2}}(i)}{2n-1}$ with
$\psi_{x_{2}}(i) \eqdef\sum_{j=1}^{n}x_{2}^{(j)}\abs{i-j}$. The
requirement $Mx_{2}\geq v_{2}\mathbf{1}$ reads $\psi_{x_{2}}(i) \geq \frac{n-1}{2}$ at $i=1$ and $i=n$ forces
$\psi_{x_{2}}(1)=\psi_{x_{2}}(n)=\frac{n-1}{2}$ and thus $\sum_{j}jx_{2}^{(j)}=\frac{n+1}{2}$. Note that
$\psi_{x_{2}}(i)\leq\frac{n-1}{2}$ for all $1\leq i\leq n$, so the requirement
$\psi_{x_{2}}(i)\geq\frac{n-1}{2}$ forces $\psi_{x_{2}}$ to be constant on
$\{1,\ldots,n\}$. Since
$\psi_{x_{2}}(i+1)-\psi_{x_{2}}(i)=2\sum_{j\leq i}x_{2}^{(j)}-1$, this holds if and only
if $\sum_{j\leq i}x_{2}^{(j)}=\frac12$ for all $1\leq i\leq n-1$, i.e.\
$x_{2}=\frac12(e_{1}+e_n)$. One checks directly that this $x_{2}$ indeed
satisfies $\psi_{x_{2}}\equiv\frac{n-1}{2}$. Hence
$X_2^{\ast}=\{\frac{1}{2}(e_{1}+e_n)\}$, and by Lemma~\ref{lem:saddle} the
value is $v_{2}$ and
$\scrS_{2}=X_1^{\ast}\times\{\frac12(e_{1}+e_n)\}$. Unlike in
Examples~1 and~4, $\scrS_{2}$ is not contained in a proper face of
$\Delta_{n}\times\Delta_{m}$: the $x_{1}$-component ranges over a hyperplane
slice through the relative interior of $\Delta_{n}$.\\
\emph{Hierarchical solution.} Via a standard lifting trick we reformulate $\min_{x \in \scrS_2} \frac{1}{2} \norm{x}_2^2 + \lambda \norm{x-q}_1$ as a QP, which we then solve numerically with OSQP (\cite{osqp}) with tolerance $10^{-10}$.\\ 
\emph{Weak sharpness.} $\scrS_{2}$ fails to satisfy the weak-sharpness condition for every admissible order $\rho$. Since
$(M\bar{x}_{2})_{i}=\frac{1}{2}\cdot\frac{(i-1+1)+(n-i+1)}{2n-1}=v_{2}$ for
every $i$, $x_{1}^\top M\bar x_{2}=v_{2}$ for all $x_{1}\in\Delta_{n}$ and all
$\bar x\in\scrS_{2}$, and \eqref{eq:H-bilinear} reduces to
\begin{equation*}
H^{(\opF_{2},g_{2})}(x,\bar x)=v_{2}-\inner{M^{\top}\bar x_{1},x_{2}},
\end{equation*}
which is independent of $x_{1}$. Since $(M^{\top}\bar x_{1})_{1}=v_{2}$ for every
$\bar x_{1}\in X^{\ast}$, the choice $x_{2}=e_{1}$ yields
$H^{(\opF_{2},g_{2})}((x_{1},e_{1}),\bar x)=0$ for every $x_{1}\in\Delta_{n}$ and
every $\bar x\in\scrS_{2}$, while $(x_{1},e_{1})\notin\scrS_{2}$.\\
\textbf{Example 3:}\\
\emph{Data.} Let $\tilde M\in\R^{n\times n}$ have i.i.d.\ $\Uniform[0,1]$ entries. Since
$0<\tilde M_{ij}<1$ almost surely, the value $\tilde v$ of the game
$\min_{x_{1}\in\Delta_{n}}\max_{x_{2}\in\Delta_{n}}x_{1}^{\top}\tilde Mx_{2}$ lies in
$(0,1)$, and for almost every realization there is a unique saddle point
$(\tilde x_{1},\tilde x_{2})\in\Delta_{n}\times\Delta_{n}$ \citep{bohnenblust1950solutions}. We compute it once by using the linear program formulation of zero-sum games. Next, we reorder the columns of $\tilde M$ so that
$c\eqdef\tilde x_{2}^{(n)}=\max_{j}\tilde x_{2}^{(j)}>0$, set $m=n+1$ and duplicate the
last column, $M=[\tilde M,\, \tilde M^{n}]\in\R^{n\times(n+1)}$. Denote $\tilde x_2^- := (\tilde x_2^{(1)},\ldots,\tilde x_2^{(n-1)},0,0) \in \R^{n+1}$ and set $q = (q_1,q_2) = (\tilde x_1, \tilde x_2^- + \frac{1}{3}ce_n + \frac{2}{3}ce_{n+1})$ and $\lambda = 0.1$.\\
\emph{Equilibrium set.}
We have $X_1^{\ast}=\{\tilde x_{1}\}$, $X_2^{\ast}=\operatorname{conv}\bigl(\tilde x_{2}^{-}+ce_{n},\ \tilde x_{2}^{-}+ce_{n+1}\bigr)$, and consequently $\scrS_{2}=\{\tilde x_{1}\}\times X_2^{\ast}.$ 
\\
\emph{Hierarchical solution.} As in Ex. 1 and 4, we can parametrize $X^\ast_2$ by $u \in [0,c]$, then the problem reads
$$
\min_{u \in [0,c]} \tfrac{1}{2}\left(u^2 + (c-u)^2 \right) + 2\lambda |u-\tfrac{c}{3}|, \quad \Longrightarrow
\quad u^\ast = \frac{c}{3}. 
$$
Hence, $\scrS_1 = \{q\}$.\\
\emph{Weak sharpness.} Since the optimal solution pair $(\tilde x_1, \tilde x_2)$ for $\tilde M$ is unique, strict complementarity gives
$(\tilde M\tilde x_{2})_{i}=\tilde v$ if and only if $i\in\operatorname{supp}(\tilde x_{1})\equiv\{i\vert \tilde{x}_{1}^{(i)}>0\}$. Let
$\bar x\in\scrS_{2}$ be arbitrary and take $x=(x_{1},x_{2})$ with
$x_{1}\in\Delta_{\operatorname{supp}\tilde x_{1}}$ and $x_{2}\in X_2^{\ast}$. We have $M\bar x_{2}=Mx_{2}=\tilde M\tilde x_{2}$, so that
$H^{(\opF_{2},g_{2})}(x,\bar x)=0$ for all $\bar x\in\scrS_{2}$, while $\dist(x,\scrS_{2})=\norm{x_{1}-\tilde x_{1}}>0$ whenever $x_{1}\neq\tilde x_{1}$. In contrast to Examples~1 and~4, $X^{\ast}$ is a single point in the relative interior of the face $\Delta_{\operatorname{supp}\tilde x_{1}}$, which is nonempty.\\
\textbf{Example 4:}\\
\emph{Data.} Let $m=n+1$ and fix a parameter $\mu>0$. The matrix
$M\in\R^{n\times m}$ is constructed as
\[
M = \begin{pmatrix}
  -(\mu\mathbf{1}_{n-1} + s)^\top & \0^{\top}_{n-1} & \0^{\top}_{n-1} \\
  W & \mu\mathbf{1}_{n-1} + r & \mu\mathbf{1}_{n-1} + r
\end{pmatrix} \in \mathbb{R}^{n \times (n+1)},
\]
where $s, r \in \mathbb{R}^{n-1}$ and $W \in \mathbb{R}^{(n-1)\times(n-1)}$ have independent entries
$s_j, r_i \sim \Uniform[0,1]$ and $W_{ij} \sim \Uniform[-1,1]$. We have $\mu+s_{j}\geq\mu>0$ and
$\mu+r_{i}\geq\mu>0$ for every realization. We set $\mu = 1$. We choose the same upper level parameters as in Ex.1, $q = (e_1, \frac{1}{3}e_n + \frac{2}{3}e_{n+1}),\ \lambda =0.1$.\\
\emph{Equilibrium set.} For $x_{1}\in\Delta_{n}$,
$(M^{\top}x_{1})_{n}=\sum_{i=2}^{n}(\mu+r_{i})x_{1}^{(i)}\geq 0$ with equality if and
only if $x_{1}=e_{1}$. Hence $M^{\top}x_{1}\leq 0$ forces $x_{1}=e_{1}$, and conversely
$(M^{\top}e_{1})_{j}=M_{1,j}\leq 0$ for all $j$. Thus $X_1^{\ast}=\{e_{1}\}$.
For $x_{2}\in\Delta_{m}$,
$(Mx_{2})_{1}=-\sum_{j=1}^{n-1}(\mu+s_{j})x_{2}^{(j)}\leq 0$ with equality if and
only if $x_{2}\in\operatorname{conv}(e_n,e_{n+1})$. Hence $Mx_{2}\geq 0$ forces
$x_{2}\in\operatorname{conv}(e_n,e_{n+1})$, and conversely for such $x_{2}$ one has
$(Mx_{2})_{1}=0$ and $(Mx_{2})_{i}=(\mu+r_{i})(x_{2}^{(n)}+x_{2}^{(n+1)})=\mu+r_{i}>0$ for
$i\geq 2$. Thus $X_2^{\ast}=\operatorname{conv}(e_n,e_{n+1})$, and by
Lemma~\ref{lem:saddle} the value is $0$ and
$\scrS_{2}=\{e_{1}\}\times\operatorname{conv}(e_n,e_{n+1})$.\\
\emph{Hierarchical solution.} As in Ex.~1, $\scrS_1 = \{(e_1, 0.4 e_n + 0.6 e_{n+1})\}$.\\
\emph{Weak sharpness.} Let
$\bar x=(e_{1},te_n+(1-t)e_{n+1})\in\scrS_{2}$ be arbitrary. Since
$(M\bar x_{2})_{1}=0$ and $(M\bar x_{2})_{i}=\mu+r_{i}$ for $i\geq 2$, \eqref{eq:H-bilinear} evaluates to
\begin{equation*}
H^{(\opF_{2},g_{2})}(x,\bar x)
=\sum_{i=2}^{n}(\mu+r_{i})x_{1}^{(i)}+\sum_{j=1}^{n-1}(\mu+s_{j})x_{2}^{(j)}
\geq\mu(a+b),
\end{equation*}
independently of $t$, with $a,b$ as in Lemma~\ref{lem:dist}. Hence
\begin{equation*}
H^{(\opF_{2},g_{2})}(x,\bar x)
\geq\frac{\mu}{\sqrt{2}}\operatorname{dist}(x,\scrS_{2}),
\end{equation*}
i.e.\ $\scrS_{2}$ is $(\frac{\mu}{\sqrt{2}},1)$-weak sharp. 

\subsection{Operator sampling and Update-step}
With $g_2(x)=\indicator_{\Delta_n}(x_1)+\indicator_{\Delta_m}(x_2)$ and $g_1(x) = \lambda \norm{x-q}_1$ the problem data read as
$$
  \opF_2(x)=\sum_{j\in[m]}\begin{bmatrix}M^jx_2^{(j)}\\\boldsymbol 0_m\end{bmatrix}
   +\sum_{i\in[n]}\begin{bmatrix}\boldsymbol 0_n\\-M_i^\top x_1^{(i)}\end{bmatrix},
  \quad
  \opF_1(x)= x
  =\sum_{j\in[m]}\begin{bmatrix}\boldsymbol 0_n\\x_2^{(j)}e_j\end{bmatrix}
   + \sum_{i\in[n]}\begin{bmatrix}x_1^{(i)}e_i\\\boldsymbol 0_m\end{bmatrix}
   .
$$
Both operators are finite sums of $n+m$ components, so we let $\xi=(i,j)$ with
probability $Q((i,j))=c_ir_j$, $(c_i)_{i\in[n]}\in\Delta_n$, $(r_j)_{j\in[m]}\in\Delta_m$,
and sample the combined operator $V_s=\opF_2+\beta_s\opF_1$ with a single pair,
$$
  \opF_2^\xi(x)=\begin{pmatrix}\frac{1}{r_j}M^jx_2^{(j)}\\- \frac{1}{c_i}M_i^\top x_1^{(i)}\end{pmatrix},
  \quad
  \opF_1^\xi(x)=\begin{pmatrix}\frac{1}{c_i}x_1^{(i)}e_i\\ \frac{1}{r_j}x_2^{(j)}e_j\end{pmatrix},
  \quad
  V_s^\xi(x)=\opF_2^\xi(x)+\beta_s\opF_1^\xi(x).
$$
One evaluation of $V_s$ costs $O(nm)$ and one of $V_s^\xi$
costs $O(n+m)$.

\subsubsection{Sampling and Lipschitz constants in the $\ell^{2}$-setting}
\label{app:oracleL2}
We match the sampling marginals to the column/row weight of the combined operator $\opV_{s}=\beta_s\opF_1+\opF_2$,
\begin{equation}\label{eq:cr_euclid_combined}
  c_i=\frac{\beta_s^2+\norm{M_i}_2^2}{\beta_s^2n+\norm{M}_F^2},
  \quad
  r_j=\frac{\beta_s^2+\norm{M^j}_2^2}{\beta_s^2m+\norm{M}_F^2},
\end{equation}
We obtain a Lipschitz constant $L_{s}$ satisfying
Assumption~\ref{ass:Oracle_Bregman} via
\begin{eqnarray*}
  &&\Ex_{\xi\sim Q}\bigl[\norm{\opV_s^\xi(x)}_2^2\bigr]
  \le 2\beta_s^2\,\Ex\norm{\opF_1^\xi(x)}_2^2+2\,\Ex\norm{\opF_2^\xi(x)}_2^2\\
  &=&2\beta_s^2\Bigl(\sum_{i\in[n]}\frac{1}{c_i}(x_1^{(i)})^2
        +\sum_{j\in[m]}\frac{1}{r_j}(x_2^{(j)})^2\Bigr)
     +2\Bigl(\sum_{j\in[m]}\frac{1}{r_j}\norm{M^j}_2^2(x_2^{(j)})^2
        +\sum_{i\in[n]}\frac{1}{c_i}\norm{M_i}_2^2(x_1^{(i)})^2\Bigr)\\
  &=&2\sum_{i\in[n]}\frac{\beta_s^2+\norm{M_i}_2^2}{c_i}\,(x_1^{(i)})^2
    +2\sum_{j\in[m]}\frac{\beta_s^2+\norm{M^j}^2_2}{r_j}\,(x_2^{(j)})^2\\
  &=&2\bigl(\beta_s^2n+\norm{M}_F^2\bigr)\norm{x_1}_2^2
    +2\bigl(\beta_s^2m+\norm{M}_F^2\bigr)\norm{x_2}_2^2\\
  &\le& 2\bigl(\beta_s^2 \max\{m,n\}+\norm{M}_F^2\bigr)\norm{x}_2^2,
\end{eqnarray*}
where the last equality is exactly the choice~\eqref{eq:cr_euclid_combined}. By linearity of $\opV_s^\xi$ and Jensen's inequality,
 $$
  \Ex\bigl[\norm{\opV_s^\xi(u)-\opV_s^\xi(u')}_2\bigr]
  \le\sqrt{\Ex\bigl[\norm{V_s^\xi(u-u')}_2^2\bigr]}\le L_{s}\norm{u-u'}_2,
  \quad
  L_{s}\eqdef\sqrt{2\bigl(\beta_s^2\max\{m,n\}+\norm{M}_F^2\bigr)}.
$$
The Tikhonov sequence $\beta_s\le\beta_0$ gives the
uniform bound $\sup_s L_s\le L_0$ required by Assumption~\ref{ass:Oracle_Bregman}.

\subsubsection{Sampling and Lipschitz constants in the $\ell^{1}$-setting}
\label{app:oracleL1}
For $x=(x_1,x_2)\in\R^{n} \times \R^m$ we use the norm
$\norm{x}=\sqrt{\norm{x_1}_1^2+\norm{x_2}_1^2}$, with dual norm $\norm{\zeta}_\ast=\sqrt{\norm{\zeta_1}_\infty^2+\norm{\zeta_2}_\infty^2}$ for
$\zeta=(\zeta_1,\zeta_2)\in\R^{n} \times \R^m$. The sampling distribution is iteration-dependent and given by 
$$
  c_i=\frac{\abs{u_1^{(i)}-u_1'^{(i)}}}{\norm{u_1-u_1'}_1},\quad
  r_j=\frac{\abs{u_2^{(j)}-u_2'^{(j)}}}{\norm{u_2-u_2'}_1},\quad Q_{u,u'}(i,j)=c_ir_j .
$$
Since Assumption~\ref{ass:Oracle_Bregman} only requires unbiased differences, the
iterate-dependent law $Q_{u,u'}$ is admissible: coordinates with $c_i=0$ (resp.\ $r_j=0$)
are never sampled and their difference vanishes, so we set these terms to zero; if
$u_1=u_1'$ (resp.\ $u_2=u_2'$), any fixed law may be used for that block. Using $\norm{M^j}_\infty,\norm{M_i}_\infty\le\norm{M}_{\max}=\max_{i,j}\abs{M_{ij}}$, Assumption~\ref{ass:Oracle_Bregman} is verified via
\begin{eqnarray*}
  &&\Ex_{\xi\sim Q_{u,u'}}\bigl[\norm{V_s^\xi(u)-V_s^\xi(u')}_\ast^2\bigr]
  \le 2\beta_s^2\,\Ex\norm{\opF_1^\xi(u)-\opF_1^\xi(u')}_\ast^2
       +2\,\Ex\norm{\opF_2^\xi(u)-\opF_2^\xi(u')}_\ast^2\\
  &=& 2\beta_s^2\Bigl(\sum_{i\in[n]}\frac{1}{c_i}(u_1^{(i)}-u_1'^{(i)})^2
        +\sum_{j\in[m]}\frac{1}{r_j}(u_2^{(j)}-u_2'^{(j)})^2\Bigr)\\
  &+&2\Bigl(\sum_{j\in[m]}\frac{1}{r_j} \norm{M^j}^2_\infty(u_2^{(j)}-u_2'^{(j)})^2
        +\sum_{i\in[n]}\frac{1}{c_i}\norm{M_i}^2_\infty(u_1^{(i)}-u_1'^{(i)})^2\Bigr)\\
  &\le& 2\bigl(\beta_s^2+\norm{M}_{\max}^2\bigr)
     \Bigl(\sum_{i\in[n]}\frac{1}{c_i}(u_1^{(i)}-u_1'^{(i)})^2
        +\sum_{j\in[m]}\frac{1}{r_j}(u_2^{(j)}-u_2'^{(j)})^2\Bigr)\\
  &=& 2\bigl(\beta_s^2 +\norm{M}_{\max}^2\bigr)\norm{u-u'}^2,
\end{eqnarray*}
where the last equality is due to
$\sum_{i}(u_1^{(i)}-u_1'^{(i)})^2/c_i=\norm{u_1-u_1'}_1\sum_i\abs{u_1^{(i)}-u_1'^{(i)}}=\norm{u_1-u_1'}_1^2$
and $\sum_{j}(u_2^{(j)}-u_2'^{(j)})^2/r_j=\norm{u_2-u_2'}_1^2$.
Hence $L_s=\sqrt{2\bigl(\beta_s^2+\norm{M}_{\max}^2\bigr)}$, and again $\sup_s L_s\le L_0$.
\subsubsection{Computing the prox}
Both steps (3.1) and (3.2) require
$$
T(g,v,w) = \argmin_{z\in\Delta_n\times\Delta_m}\left\{ \langle u^{*},z\rangle + \tilde{\lambda} \|z-q\|_1 + \alpha D(z,v) + (1-\alpha)D(z,w)\right\},
$$
with the specifications in epoch $s$ and iteration $k$ being $g\in\{\tau_s V_s(w^s),\tau_s A^s_{k+1}\}$, $\tilde{\lambda}\eqdef \tau_s\beta_s\lambda$ and $q\in\Delta_n\times\Delta_m$. We require $v,w \in \operatorname{int}\dom \distance.$
Assume the distance generating function is separable coordinate-wise, $\distance(x) = \sum_{i=1}^{n} \varphi_{1}(x_{1}^{(i)})+\sum_{j=1}^{m} \varphi_{2}(x_{2}^{(j)})$,
for strictly convex functions $\varphi_{b}:\dom(\varphi_{b})\to\R,\ b\in\{1,2\}$, that are differentiable on $\operatorname{int} \dom \varphi_b$. We have $d_1 =n,\ d_2 = m$.
In our examples, $\varphi_b(t) = \tfrac{1}{2}t^2$ in the $\ell^{2}$ and $\varphi(t) = t \log t$ in the $\ell^{1}$-setting respectively.
In both cases $\varphi'_b$ is continuous and strictly increasing with $\varphi'_b(\operatorname{int}\dom\varphi_b) = \R$, so $(\varphi_b')^{-1}\colon\R\to \operatorname{int}\dom\varphi_b$
is well defined and strictly increasing. With
$$
s^{(i)}_{b} \eqdef \alpha \varphi'_{b}(v_b^{(i)}) + (1-\alpha) \varphi'_{b}(w_b^{(i)}) - g^{(i)}\qquad b\in\{1,2\},
$$
the problem defining $T$ is, up to a constant,
$$
\min_{z=(z_{1},z_{2}) \in \Delta_n \times \Delta_m} \sum_{i=1}^{n}\left\{ \varphi_{1}(z_{1}^{(i)}) - s^{(i)}_{1}z_{1}^{(i)} + \tilde\lambda \abs{z_{1}^{(i)} - q^{(i)}_{1}}\right\}+\sum_{j=1}^{m}\left\{ \varphi_{2}(z_{2}^{(j)}) - s^{(j)}_{2}z_{2}^{(j)} + \tilde\lambda\abs{z_{2}^{(j)} - q^{(j)}_{2}}\right\}.
$$
The objective is separable and the feasible set is a product of simplices, so the two blocks decouple. Each block has the form
$$
\min_{u \in \R^{d_b}_+} \sum_{i=1}^{d_b}f_{b,i}(u^{(i)})\quad \text{s.t. } \sum_{i=1}^{d_b} u^{(i)} = 1,
\qquad f_{b,i}(t)=\varphi_b(t) - s_b^{(i)} t + \tilde \lambda|t - q_b^{(i)}|.
$$
Dualizing the equality constraint with a multiplier $\mu_b$ leaves $d_b$ independent one-dimensional problems with the closed-form solution $u^{(i)}_b(\mu_b) = \max\Big\{0,\ \operatorname{clip}_{[\ell_{b,i}(\mu_b),\,r_{b,i}(\mu_b)]}\big(q_b^{(i)}\big)\Big\}$, where
$$ 
\ell_{b,i}(\mu_b)=(\varphi_b')^{-1}(s^{(i)}_b-\mu_b-\tilde \lambda),\; r_{b,i}(\mu_b)=(\varphi'_b)^{-1}(s_b^{(i)}-\mu_b+\tilde \lambda).
$$
It remains to find $\mu_b$ with $h_b(\mu_b)\eqdef\sum_{i=1}^{d_b} u_b^{(i)}(\mu_b)=1$ separately for $b=1,2$. The function $h_b$ is continuous and nonincreasing. In both of our Bremgan settings it is
piecewise linear (in $\mu_b$ resp.\ in $e^{-\mu_b}$) with at most $d_b+2|\operatorname{supp}q_b|$ breakpoints. Sorting the
breakpoints and interpolating linearly on the piece where $h_b$ crosses $1$ gives the exact multiplier in $O(d_b\log d_b)$
operations i.e. in total $O(n\log n + m \log m)$, cf.\ \cite[Sec.~3.1.1]{patriksson2008survey}.

\subsection{Gap-functions}
We briefly explain how to compute the upper- and lower level gap function defined in Definition \ref{def:gaps} to measure convergence.
All iterates of $\HMPVR$ lie in $\scrC$, and the feasibility gap function evaluated at a point $x \in \scrC$ reduces to the classical Nikaido-Isoda function
\begin{equation}\label{eq:feasibility_gap_main}
  \Theta_{\rm Feas}(x\vert \scrC)=\max_{j\in[m]}\,(M^\top x_1)_j-\min_{i\in[n]}\,(Mx_2)_i.
\end{equation}
In all four examples, $\scrS_2$ separates into $\scrS_2 = X_1^\ast \times X_2^\ast$ with $x_1 \in X_1^\ast,\ x_2 \in X_2^\ast$. Therefore 
\begin{eqnarray*}
    \Theta_{\rm Opt}(x \vert \scrS_2) &=& \sup_{y \in \scrS_2} \inner{y, x- y} + \lambda \norm{x-q}_1 - \lambda \norm{y-q}_1\\
    &=& \sup_{y_1 \in X_1^\ast} \inner{y_1, x_1 - y_1} +\lambda \norm{x_1-q_1}_1 - \lambda\norm{y_1-q_1}_1 \\ 
    &+& \sup_{y_2 \in X_2^\ast} \inner{y_2, x_2 - y_2} +\lambda \norm{x_2 -q_2}_1 - \lambda \norm{y_2 - q_2}_1.
\end{eqnarray*}

\subsection{Algorithmic Parameters}\label{app:algoparam}
We choose $\delta=1/2$. For the deterministic Benchmarks we use the regularization sequence $\beta_k \eqdef 0.1/(k+1)^{\delta}$ and constant step size $\tau_k \equiv \tau \eqdef 0.99/L$, where $L = \norm{M}_2 + 0.1$ for Extragradient and $L = \norm{M}_{\max} + 0.1$ for Mirror-prox are the Lipschitz constants of $V_0$ in the respective geometry. In algorithm \HMPVR, we use interpolation parameter  $\alpha=1-\theta$ and number of inner iterations $K=1/\theta$ (rounded to the nearest integer), where $\theta=2/(n +m)$, as well as regularization sequence $\beta_s \eqdef 0.1/(K^\sigma(s+1)^{\delta})$ with $ \sigma = 1/4$, and constant step size $\tau_s \equiv \tau \eqdef \gamma\sqrt{1-\alpha}/L_0$ with $\gamma = 0.99/\sqrt{2}$, where $L_0$ is the constant of Assumption~\ref{ass:Oracle_Bregman} computed in \ref{app:oracleL2} and \ref{app:oracleL1}, respectively.

%
%

\bibliographystyle{plain}
\bibliography{PenaltyDynamics}
\end{document}